\documentclass[11pt]{amsart}
\usepackage[a4paper,margin=2.5cm]{geometry}
\usepackage{amssymb,amsmath,amsthm}
\usepackage{mathrsfs}
\usepackage{enumitem}
\usepackage[colorlinks,linkcolor=blue,citecolor=blue,urlcolor=blue]{hyperref}

\newtheorem{theorem}{Theorem}[section]
\newtheorem{proposition}[theorem]{Proposition}
\newtheorem{lemma}[theorem]{Lemma}
\newtheorem{corollary}[theorem]{Corollary}
\newtheorem{fact}[theorem]{Fact}
\newtheorem*{theoremA}{Theorem A}
\newtheorem*{theorem*}{Theorem}
\theoremstyle{definition}
\newtheorem{definition}[theorem]{Definition}
\newtheorem{remark}[theorem]{Remark}
\newtheorem{example}[theorem]{Example}
\numberwithin{equation}{section}
\newcommand{\T}{\mathbb{T}}
\newcommand{\Fp}{\mathbb{F}_p}
\newcommand{\Z}{\mathbb{Z}}
\newcommand{\R}{\mathbb{R}}
\newcommand{\C}{\mathbb{C}}
\newcommand{\E}{\mathbb{E}}
\newcommand{\fr}{\mathfrak{F}}
\newcommand{\cI}{\mathcal{I}}
\newcommand{\cQ}{\mathcal{Q}}
\newcommand{\cA}{\mathcal{A}}
\newcommand{\cB}{\mathcal{B}}
\newcommand{\cM}{\mathcal{M}}
\newcommand{\cY}{\mathcal{Y}}
\newcommand{\cN}{\mathcal{N}}
\newcommand{\cZ}{\mathcal{Z}}
\newcommand{\cH}{\mathcal{H}}

\newcommand{\cS}{\mathcal{S}}
\newcommand{\cT}{\mathcal{T}}

\newcommand{\fB}{\mathfrak{B}}
\newcommand{\fR}{\mathfrak{R}}
\newcommand{\fU}{\mathfrak{U}}
\newcommand{\bil}{\mathscr{B}}
\newcommand{\Zt}{\widetilde{Z}}
\newcommand{\Isom}{\mathrm{Isom}}
\newcommand{\Alt}{\mathrm{Alt}}
\newcommand{\QH}{\mathrm{QH}}
\newcommand{\Typ}{\mathrm{Typ}}
\newcommand{\Lift}{\mathrm{Lift}}
\newcommand{\Hm}{H_{\mathrm m}}
\newcommand{\eps}{\varepsilon}
\newcommand{\sm}{\setminus}
\newcommand{\ov}{\overline}
\newcommand{\tn}[1]{|||#1|||}
\newcommand{\bz}{\mathbf{z}}
\newcommand{\bw}{\mathbf{w}}
\newcommand{\bx}{\mathbf{x}}
\newcommand{\bu}{\mathbf{u}}
\newcommand{\bk}{\mathbf{k}}
\newcommand{\br}{\mathbf{r}}
\newcommand{\bff}{\mathbf{f}}
\newcommand{\dS}{d}
\newcommand{\ob}{o}
\newcommand{\cj}{\mathsf{C}}

\title[Box factors along frames, and three dependent directions]{Box factors along frames of
subgroups,\\ and an inverse theorem for three dependent directions}
\author{Tamar Ziegler}
\address{Einstein Institute of Mathematics, The Hebrew University of Jerusalem, Jerusalem, Israel}
\email{tamar.ziegler@mail.huji.ac.il}
\address{Institute for Theoretical Studies, ETH Zurich, Zurich, Switzerland}
\email{tamar.ziegler@eth-its.ethz.ch}
\thanks{The author was supported by ERC grant DyAddAlg (101199203).}
\date{November 2026}

\begin{document}

\begin{abstract}
Let $\Gamma$ be a countable abelian group acting ergodically on a probability space, and let
$\fr=(H_1,\dots,H_d)$ be a frame of subgroups. In the first part we show that, under a
quasirandomness hypothesis, the box factor $Z_\fr$ is an abelian group extension of the join of the
box factors of the frames obtained by omitting one subgroup, and the cocycle of this extension
satisfies a system of type equations, one for each member of the frame. Quasirandom systems arise
naturally from the study of box norms in combinatorics, via a correspondence principle. We call a
function \emph{exact} if it has modulus one and box seminorm one, and a cocycle \emph{exact} if its
alternating sums over the cubes of the subframes vanish. Every bounded function with positive box
seminorm correlates with an exact function if and only if the cocycle is cohomologous to an exact
cocycle, provided this is true for the subframes. The second part treats two commuting actions $T$
and $S$ of a countable abelian group $V$, with the frame formed by the three dependent directions
$T$, $S$, $TS^{-1}$, for pairwise quasirandom systems. The obstruction is a class in the third
measurable cohomology group of the Kronecker group of the system. For countable vector spaces over
$\Fp$ the class vanishes: a bounded function has positive box seminorm if and only if it correlates
with an exact function, and the exact functions are the ergodic counterparts of the phases
$a(x)b(y)c(x+y)e(B(x,y))$ with $B$ bilinear. For $V=\Z$ the classes are those of admissible
quasi-homomorphisms; they need not vanish, for example for a Heisenberg nilsystem. In both cases we
give a structure theorem for the box factor. A companion paper derives the finitary inverse theorem
for the box norm on $\Fp^n\times\Fp^n$ from these results, providing an alternative proof to the one
given by Astra \cite{As26}.
\end{abstract}
\maketitle
\setcounter{tocdepth}{1}
\tableofcontents

\section{Introduction}\label{sec:intro}

\subsection{Multiple ergodic averages and box norms}\label{ssec:intro-boxnorms}
A beautiful theorem of Szemer\'edi from 1975 \cite{Sz75} states that there are arbitrarily long
arithmetic progressions in subsets of the integers of positive density. Shortly after, Furstenberg
gave an ergodic theoretic proof of this theorem \cite{Fu77}. At the core of the work of
Furstenberg is the following multiple recurrence theorem, generalizing the classical
Poincar\'e recurrence theorem: for a measure preserving
transformation $T$ of a probability space $(X,\mu)$, a set $A$ with $\mu(A)>0$ and $k\ge1$,
\[ \liminf_{N\to\infty}\frac1N\sum_{n=0}^{N-1}\mu\bigl(A\cap T^{-n}A\cap\dots\cap T^{-kn}A\bigr)>0 . \]
This theorem was obtained through a structure theorem: one shows that it suffices to understand
the asymptotic behaviour of these averages for systems of a very special form, towers of
isometric extensions. In particular, Furstenberg introduced the notion of a
\emph{characteristic factor}: a factor of the system such that the averages do not change, in
the limit, when the functions involved are replaced by their conditional expectations on it.
Furstenberg's idea of studying measure preserving systems via factor maps to simpler systems
was revolutionary at the time, and can be thought of, together with the subsequent work of
Gowers \cite{Go01}, as the origin of higher order Fourier analysis.

Furstenberg and Katznelson \cite{FK78} proved the same recurrence theorem for commuting
transformations $T_1,\dots,T_k$, with $T_j^{-n}A$ in place of $T^{-jn}A$, and obtained the
multidimensional Szemer\'edi theorem: every subset of $\Z^m$ of positive upper Banach density
contains a homothetic copy of every finite configuration. This led to the study of the multiple
ergodic averages
\[ \frac1N\sum_{n=0}^{N-1}\prod_{j=1}^kf_j\circ T_j^n . \]
For $T_j=T^j$ a finer structure theorem was proved much later by Host and Kra \cite{HK05} and
by the author \cite{Zi07}, building on work of Conze and Lesigne \cite{CL84} and of Furstenberg
and Weiss \cite{FW96}. Quite
remarkably, it revealed a connection between the question of arithmetic progressions in large
subsets and dynamical systems of a special algebraic nature, namely pronilsystems.

Much less is known about the characteristic factors associated with more general
multiple averages, such as those of several commuting transformations. In this paper we study
the box factors defined below, which govern the behaviour of general multiple averages, first for general frames of subgroups and then, in
detail, for three dependent directions, the case which governs the averages over squares
(\S\ref{ssec:intro-squares}).

Let $\Gamma$ be a countable abelian group acting by measure preserving transformations
$w\mapsto\gamma w$ on a standard probability space $(X,\mu)$. For a subgroup $H\le\Gamma$ we write
$\cI(H)=\cI_X(H)$ for the $\sigma$-algebra of $H$-invariant measurable sets, and for $\gamma\in\Gamma$
and a function $f$ on $X$ we write $\Delta_\gamma f:=(f\circ\gamma)\,\ov f$ for the derivative of $f$ in
the direction $\gamma$. A \emph{frame} is a finite sequence $\fr=(H_1,\dots,H_d)$ of subgroups of
$\Gamma$; repetitions are allowed. The \emph{box seminorm} of $f\in L^\infty(\mu)$ along $\fr$ is
defined inductively: $\tn{f}_{H_1}:=\|\E(f\mid\cI(H_1))\|_{L^2(\mu)}$, and
\begin{equation}\label{eq:intro-rec}
\tn{f}_{H_1,\dots,H_d}^{2^d}:=\lim_{n\to\infty}\E_{h\in\Phi_n}\tn{\Delta_hf}_{H_1,\dots,H_{d-1}}^{2^{d-1}}
\qquad(d\ge2),
\end{equation}
where $(\Phi_n)$ is a F\o lner sequence of $H_d$ and $\E_{h\in\Phi}:=|\Phi|^{-1}\sum_{h\in\Phi}$. These seminorms were introduced by Host
\cite{Ho09} for commuting transformations, extending the seminorms of Host and Kra \cite{HK05},
and were studied for arbitrary subgroups of countable abelian groups by Tao and Ziegler
\cite{TZ16}. The limits exist and do not depend on the F\o lner sequences, $\tn{\cdot}_\fr$ is a
seminorm, and there is a factor $Z_\fr(X)$ of $X$, the \emph{box factor} along $\fr$, such that
$\tn{f}_\fr=0$ if and only if $\E(f\mid Z_\fr(X))=0$ \cite{TZ16} (see~\S\ref{sec:prelim}).

The finitary counterpart of these seminorms is the box norm. When $\Gamma$ is finite and acts on
itself by translations, the averages in \eqref{eq:intro-rec} are simply averages over the
subgroups, and we obtain the \emph{box norm} along $\fr$ of a function $f\colon\Gamma\to\C$, with
$\Delta_hf(x)=f(x+h)\,\ov{f(x)}$:
\begin{equation}\label{eq:boxgeneral}
\|f\|_\fr^{2^d}=\|f\|_{H_1,\dots,H_d}^{2^d}=\E_{x\in\Gamma}\,\E_{h_1\in H_1,\dots,h_d\in H_d}\,
\Delta_{h_1}\cdots\Delta_{h_d}f(x).
\end{equation}
Expanding the derivatives,
\[ \Delta_{h_1}\cdots\Delta_{h_d}f(x)=\prod_{\eps\in\{0,1\}^d}\cj^{\,d-|\eps|}f(x+\eps_1h_1+\dots+\eps_dh_d), \]
where $\cj$ is complex conjugation and $|\eps|:=\eps_1+\dots+\eps_d$. Thus \eqref{eq:boxgeneral} is the
average, over all boxes with sides in $H_1,\dots,H_d$, of the product of the values of $f$ at the
$2^d$ vertices, with the values at half of the vertices conjugated. For $H_1=\dots=H_d=\Gamma$
these are the uniformity norms $U^d$ of Gowers \cite{Go01}; for $\Gamma=V\times V$ and the subgroups
$V\times\{0\}$, $\{0\}\times V$ one obtains the classical box norm of a function of two variables,
\[ \|f\|^4=\E_{x,x',y,y'}f(x,y)\,\ov{f(x',y)}\,\ov{f(x,y')}\,f(x',y'). \]

Box seminorms control multiple averages. Let $\Theta$ be a countable abelian group with a
F\o lner sequence $(\Psi_n)$, and let $\varphi_1,\dots,\varphi_k\colon\Theta\to\Gamma$ be homomorphisms.
Repeated application of the van der Corput lemma, as in the proof of \cite[Proposition~1]{Ho09}
for commuting transformations, shows that, for $f_1,\dots,f_k\in L^\infty(\mu)$, the averages
\[ \E_{\theta\in\Psi_n}\prod_{j=1}^kf_j\circ\varphi_j(\theta) \]
tend to zero in $L^2(\mu)$ as soon as $\tn{f_j}_{\fr_j}=0$ for one $j$, where $\fr_j$ is the frame of
the $k$ subgroups $\varphi_j(\Theta)$ and $(\varphi_j-\varphi_i)(\Theta)$, $i\ne j$. For $\Gamma=\Z^k$,
$\Theta=\Z$ and $\varphi_j(n)=ne_j$ these are the averages of Furstenberg and Katznelson for
commuting transformations \cite{FK78}, and for $\Gamma=\Theta=\Z$ and $\varphi_j(n)=jn$ they are
Furstenberg's averages along arithmetic progressions \cite{Fu77}. Thus the box factors are
characteristic factors for these averages, and understanding their structure is the key to
understanding the averages themselves. In the same way, if $\Gamma$ and $\Theta$ are finite,
$\varphi_1,\dots,\varphi_k\colon\Theta\to\Gamma$ are homomorphisms and $\varphi_0:=0$, repeated
application of the Cauchy--Schwarz inequality gives, for functions $f_0,\dots,f_k$ on
$\Gamma$ bounded by one,
\[ \Bigl|\E_{x\in\Gamma}\,\E_{\theta\in\Theta}\prod_{j=0}^kf_j\bigl(x+\varphi_j(\theta)\bigr)\Bigr|\le
\|f_j\|_{(\varphi_j-\varphi_i)(\Theta)\ (i\ne j)}\qquad(0\le j\le k). \]
For the arithmetic progressions $x,x+\theta,\dots,x+k\theta$ in $\Z/N\Z$, $N$ a prime larger than
$k$, all these subgroups are equal to $\Z/N\Z$, and one obtains the Gowers norm $U^k$; for the
corners $(x,y)$, $(x+\theta,y)$, $(x,y+\theta)$ in $V\times V$, each function is controlled by the box
norm along two of the three directions $(1,0)$, $(0,1)$, $(1,-1)$. In other words, averages over a
configuration are controlled by box norms, and counting configurations in a set reduces to
understanding the functions with large box norm.

It is easy to see that the functions of modulus one and box norm one are obstructions. By
\eqref{eq:boxgeneral}, a function $\psi\colon\Gamma\to S^1$ has $\|\psi\|_\fr=1$ if and only if
$\Delta_{h_1}\cdots\Delta_{h_d}\psi=1$ for all $h_i\in H_i$; then $\|f\ov\psi\|_\fr=\|f\|_\fr$ for every
$f$, and therefore
\[ \Bigl|\E_{x\in\Gamma}f(x)\,\ov{\psi(x)}\Bigr|\le\|f\ov\psi\|_{H_1}\le\|f\|_\fr. \]
So a function which correlates with a function of box norm one has large box norm. It is
natural to ask whether the converse holds, namely whether a function bounded by one with box
norm at least $\delta$ must correlate with a function of box norm one, by a constant
depending only on $\delta$ and not on $\Gamma$. For two subgroups $H_1,H_2$ with $H_1\cap H_2=\{0\}$
the answer is yes, and the proof is elementary: the formula
\[ \|f\|_{H_1,H_2}^4=\E_{x\in\Gamma}\,\E_{h_1\in H_1,\,h_2\in H_2}\,f(x)\,\ov{f(x+h_1)}\,\ov{f(x+h_2)}\,f(x+h_1+h_2) \]
shows that $f$ correlates, by at least $\|f\|_{H_1,H_2}^4$, with the product of an $H_1$-invariant
and an $H_2$-invariant function, both bounded by one (on $V\times V$, a function $a(x)\,b(y)$).
Since a function bounded by one is the average of two functions of modulus one which are
invariant under the same subgroup, this product is the mean of four products of invariant
functions of modulus one, and $f$ correlates, by at least $\|f\|_{H_1,H_2}^4$, with one of them;
such a product has box norm one. However, the answer is negative already when all the subgroups are equal. On $\Z/N\Z$, $N$ prime, there
are functions bounded by one whose $U^3$ norms are bounded below, but whose correlations with all
functions of $U^3$ norm one, the quadratic phases $e(q(x)/N)$, tend to zero as $N\to\infty$. The
true obstructions are generalized quadratic phases \cite{GT08}, and for the higher Gowers norms
they are nilsequences \cite{GTZ12}. Over $\Fp^n$, by contrast, the functions of Gowers norm
one, the phase polynomials, are the only obstructions \cite{BTZ10,TZ10,TZ12}. 

When $H_1=\dots=H_d=\Gamma$, the seminorms \eqref{eq:intro-rec} are the Gowers--Host--Kra
seminorms, and the box factors are the universal characteristic factors. Their structure is well
understood. For ergodic $\Z$-actions they are inverse limits of nilsystems \cite{HK05,HK18}, and for
ergodic actions of $\bigoplus\Fp$ they are generated by phase polynomials \cite{BTZ10,TZ12}. The
second factor of an ergodic action of an arbitrary countable abelian group is described in
\cite{JST24}.
The inverse theorem for the Gowers norms over $\Fp^n$ was deduced from the structure of these
factors by a correspondence principle \cite{TZ10,TZ12}. Box factors along several subgroups are
much less understood. The basic difficulty is visible already for two commuting transformations. The invariant factors
$\cI(H_i)$ are contained in $Z_\fr(X)$, and these factors can be arbitrary. Austin showed
\cite{Au10,Au10b,Au15a,Au15b} that, after passing to a suitable extension, the characteristic factors of
multiple ergodic averages for commuting transformations are joins of such invariant
(``isotropy'') factors. For three dependent directions of a $\Z^2$-action he proved a finer
structure theorem: after passing to an extension, the characteristic factors are joins of
isotropy factors and a factor generated by two-step pro-nilsystems \cite{Au15a,Au15b}. 

\subsection{Squares, and three dependent directions}\label{ssec:intro-squares}
We study the simplest case of a box norm along dependent directions whose inverse theory was
open until recently: the norm associated with the squares. Let $p$ be a prime and $V_n:=\Fp^n$. For
$f_1,\dots,f_4\colon V_n\times V_n\to\C$ put
\begin{equation}\label{eq:intro-Sq}
\mathrm{Sq}(f_1,f_2,f_3,f_4):=\E_{x,y,d\in V_n}f_1(x,y)\,f_2(x+d,y)\,f_3(x,y+d)\,f_4(x+d,y+d).
\end{equation}
This is the average over the squares $(x,y)$, $(x+d,y)$, $(x,y+d)$, $(x+d,y+d)$ with side $d$. For
$f_1=\dots=f_4=1_E$ it is the density of squares, degenerate ones included, with all four
vertices in a set $E\subseteq V_n\times V_n$. By the estimate of \S\ref{ssec:intro-boxnorms}, if the
$f_i$ are bounded by one, then
\begin{equation}\label{eq:intro-Sqbound}
|\mathrm{Sq}(f_1,f_2,f_3,f_4)|\le\min\{\|f_2\|_\square,\|f_3\|_\square\},
\end{equation}
where $\|\cdot\|_\square$ is the box norm along the three directions $(1,0)$, $(0,1)$ and $(1,-1)$:
\begin{equation}\label{eq:boxnorm}
\|f\|_\square^8:=\E_{z\in V_n\times V_n}\,\E_{g,h,k\in V_n}\,\Delta_{(g,0)}\Delta_{(0,h)}\Delta_{(k,-k)}f(z).
\end{equation}
The functions $f_1$ and $f_4$ are controlled in the same way by the box norm along $(1,0)$, $(0,1)$,
$(1,1)$, which becomes $\|\cdot\|_\square$ after the substitution $(x,y)\mapsto(x,-y)$; for $p=2$ the two
norms coincide. Thus $\|\cdot\|_\square$ plays for the squares the role that the Gowers norms play for
arithmetic progressions.

The simpler two-dimensional configurations are understood. For the corners $(x,y)$, $(x+d,y)$,
$(x,y+d)$, the controlling norms are box norms along two directions, whose inverse theorem is
elementary (\S\ref{ssec:intro-boxnorms}), and quantitative bounds for sets without corners are known
\cite{Sh06,JLLOS25}. For the L-shaped configurations $(x,y)$, $(x,y+d)$, $(x,y+2d)$, $(x+d,y)$,
three of the four functions are controlled by box norms along two independent directions, one
of them repeated, and Peluse used such directional norms to prove quantitative bounds for
subsets of $\Fp^n\times\Fp^n$ without L-shaped configurations \cite{Pe24a}. For the squares, each of
the four functions is controlled by a box norm along three directions, and these directions are
\emph{dependent}: they span a plane, and any two of them generate $V_n\times V_n$. Until recently no inverse theorem was known for this norm.
Mili\'cevi\'c proved an inverse theorem for a different family of directional norms \cite{Mi23}. A \emph{box phase} is a function
\[ \phi(x,y)=a(x)\,b(y)\,c(x+y)\,e(B(x,y)),\qquad a,b,c\colon V_n\to S^1,\quad B\colon V_n\times V_n\to\Fp\
\text{bilinear}. \]
A box phase has box norm one: the factors $a(x)$, $b(y)$ and $c(x+y)$ are each invariant under
one of the three directions, and the derivative of $e(B(x,y))$ along $(g,0)$ is $e(B(g,y))$,
whose derivative along $(0,h)$ is the constant $e(B(g,h))$. But $e(B(x,y))$ is in general far
from the products of invariant functions: if $B-B^t$ has rank $2m$, its correlation with every
product $a(x)\,b(y)\,c(x+y)$ of functions bounded by one is at most $p^{-m/2}$ \cite[Proposition~3.5]{II}. The
inverse question for $\|\cdot\|_\square$ asks whether the box phases are the only obstructions. The question was answered recently by Astra \cite{As26}, by a finitary
argument:

\begin{theorem*}[Inverse theorem for the box norm; Astra \cite{As26}]
Let $p$ be a prime and $0<\delta\le1$. There is $\eps=\eps(p,\delta)>0$ such that for every $n\ge1$
and every $f\colon\Fp^n\times\Fp^n\to\C$ with $|f|\le1$ and $\|f\|_\square\ge\delta$ there is a box phase
$\phi$ on $\Fp^n\times\Fp^n$ with
\[ \Bigl|\E_{x,y\in\Fp^n}f(x,y)\,\ov{\phi(x,y)}\Bigr|\ge\eps. \]
\end{theorem*}

Conversely, $|\E_{x,y}f\ov\phi|\le\|f\|_\square$ for every $f$ and every box phase $\phi$.

In this paper and its companion \cite{II} we give an alternative proof of this theorem via a
correspondence principle. Here we prove an ergodic inverse theorem for the box seminorm along
three dependent directions (Theorem~\ref{thm:main}), and in \cite{II} we deduce the finitary
theorem from it, in the same way that the inverse conjecture for the Gowers norms over finite
fields was deduced in \cite{TZ10} from its ergodic counterpart \cite{BTZ10}. The deduction is
described in \S\ref{ssec:companion}. Like other proofs based on the correspondence principle, this proof gives
no explicit bound for $\eps(p,\delta)$. An interpretation of Astra's proof is given in a
forthcoming paper of Green, Leng and Peluse \cite{GLP}.

The dynamical counterpart is the following. Let $V$ be a countable abelian group, written
additively, and $G:=V\oplus V$. Let $T=(T_g)_{g\in V}$ and $S=(S_h)_{h\in V}$ be commuting measure
preserving actions of $V$ on a standard probability space $(X,\mu)$, so that $(g,h)\mapsto T_gS_h$
is an action of $G$, and put
\[ R_g:=T_gS_{-g}\qquad(g\in V). \]
We identify $T$, $S$ and $R$ with the subgroups $V\oplus0$, $0\oplus V$ and $\{(g,-g):g\in V\}$ of $G$,
and call them the three \emph{directions}. Any two of them intersect trivially and generate $G$.
The letter $D$ always denotes one of the three directions. For a direction $D$ let $Y_D:=\cI(D)$ be its invariant factor.
Our object of study in Part~II is the box seminorm $\tn{\cdot}_{T,S,R}$ and the box factor
$Z_{T,S,R}(X)$ along the frame $(T,S,R)$. The guiding example is the \emph{finite model}:
$V=V_n$, $X=V_n\times V_n$ with the uniform measure, $T_g(x,y)=(x+g,y)$ and $S_h(x,y)=(x,y+h)$, so
that $R_k(x,y)=(x+k,y-k)$. Here the $Y_S$-, $Y_T$- and $Y_R$-measurable functions are the
functions of $x$, of $y$ and of $x+y$, and $\tn{f}_{T,S,R}=\|f\|_\square$ by \eqref{eq:boxgeneral}. Two
cases are of particular interest: the countable vector spaces $V=\bigoplus\Fp$ over $\Fp$, which
arise as limits of the finite models; and $V=\Z$, for which the three directions are the
subgroups of $\Z^2$ generated by $(1,0)$, $(0,1)$ and $(1,-1)$, the case of three linearly
dependent directions of a $\Z^2$-action mentioned above.

The paper has two parts. In Part~I (\S\S\ref{sec:prelim}--\ref{sec:type}) we prove general facts
about the box factors along an arbitrary frame of subgroups of a countable abelian group
(\S\ref{ssec:intro-partI}). In Part~II (\S\S\ref{sec:results}--\ref{sec:heis}) we specialise to the
three directions $T$, $S$, $TS^{-1}$, and solve the type equations of Part~I for them
(\S\S\ref{ssec:introII}--\ref{ssec:intro-results}).

\subsection{Part I: box factors along frames}\label{ssec:intro-partI}
In Part~I, $\Gamma$ is a countable abelian group acting on a standard probability space
$(X,\mu)$, and $\fr=(H_1,\dots,H_d)$ is a frame of subgroups of $\Gamma$. We do not assume
ergodicity unless we say so. For $i\in[d]:=\{1,\dots,d\}$
we write $\fr\sm i$ for the frame obtained from $\fr$ by omitting its $i$-th entry, and for $d\ge2$
we put
\begin{equation}\label{eq:intro-W}
W=W_\fr(X):=\bigvee_{i=1}^dZ_{\fr\sm i}(X),
\end{equation}
the join of the box factors of the subframes obtained by omitting one entry. The box factors
increase with the frame, so $W\subseteq Z_\fr(X)$; $W$ is the base of Theorem~A below.
For $H_1=\dots=H_d$ all the factors $Z_{\fr\sm i}$ coincide and $W$ is the box factor of one order
less; for distinct subgroups $W$ is in general larger than each $Z_{\fr\sm i}$
(\S\ref{ssec:intro-results}). For one subgroup, $Z_{(H)}(X)=\cI(H)$. For two subgroups,
$Z_{H,H'}(X)$ always contains $\cI(H)\vee\cI(H')$, and we say that $X$ is
\emph{$(H,H')$-quasirandom}, or \emph{$(H,H')$-QR}, if
\[ Z_{H,H'}(X)=\cI(H)\vee\cI(H'), \]
that is, if $\tn{f}_{H,H'}=0$ whenever $\E(f\mid\cI(H)\vee\cI(H'))=0$. This notion is symmetric
in $H$ and $H'$. Host \cite{Ho09} calls such systems \emph{magic}. Our name refers to
the quasirandom groups of Gowers \cite{Go08}, which have no non-trivial representations of small
dimension. Similarly, if $H+H'$ acts ergodically, then $X$ is $(H,H')$-QR if and only if, relative to
$\cI(H)$, the action of $H'$ has no finite-dimensional representations other than those
generated by $H'$-invariant functions (\S\ref{ssec:compact}). More generally, for subgroups
$D_1,\dots,D_m$ we say that $X$ is \emph{$(D_1,\dots,D_m)$-QR} if
$Z_{D_1,\dots,D_m}(X)=\cI(D_1)\vee\dots\vee\cI(D_m)$ (Definition~\ref{def:Q}).
Let
\[ P_\fr(X):=\bigl\{\Psi\colon X\to S^1\ \text{measurable}:\ \Delta_{h_1}\cdots\Delta_{h_d}\Psi=1\ \text{a.e.\ for all }h_i\in H_i\bigr\} \]
be the group of the \emph{exact functions} of $\fr$. These are the functions of modulus one
and $\fr$-seminorm one (Lemma~\ref{lem:one}), and a function which correlates with an exact
function has positive box seminorm. For $H_1=\dots=H_d=\Gamma$ they are the phase polynomials of
degree less than $d$ of Bergelson, Tao and Ziegler \cite{BTZ10}. We say that the \emph{inverse
theorem with exact functions} holds for $\fr$ if, conversely, every $F\in L^\infty(\mu)$ with
$\tn{F}_\fr>0$ satisfies $\int F\,\ov\Psi\,d\mu\ne0$ for some $\Psi\in P_\fr(X)$.

The starting point is that if $\Gamma=H_1+\dots+H_d$, then $Z_\fr(X)$ is a compact extension of $W$.
This holds without ergodicity or any other hypothesis on the system. If moreover $\Gamma$ acts
ergodically, then $Z_\fr(X)$
is a factor $W\times_\sigma K/K_0$ of an ergodic skew product $W\times_\sigma K$ of $W$ by a compact
group $K$ (Theorem~\ref{thm:compact}). The proof is standard, and its sources are described
in \S\ref{ssec:ideas}. The main result of Part~I, Theorem~A below, shows that under a
quasirandomness hypothesis the group $K$ is abelian and $K_0$ is trivial. Thus $Z_\fr(X)$ is an
abelian group extension of $W$, and the cocycle of this extension satisfies the type equations,
which we now define.

Let $W$ be a $\Gamma$-system and $i\in[d]$. The \emph{$i$-cube} of $W$ is the system
$C_i(W):=\bigl(W^{[d-1]},\mu^{[d-1]}_{\fr\sm i}(W)\bigr)$ of the cubes of $W$ along the frame
$\fr\sm i$, with the diagonal action of $H_i$ (\S\ref{ssec:cubes}). For a cocycle
$\sigma\colon\Gamma\times W\to\T$ let
\begin{equation}\label{eq:box}
\square_i\sigma(h;\bw):=\sum_{\eps\in\{0,1\}^{d-1}}(-1)^{|\eps|}\,\sigma(h;w_\eps)\qquad
\bigl(h\in H_i,\ \bw=(w_\eps)_\eps\in W^{[d-1]}\bigr),
\end{equation}
a cocycle of the $H_i$-system $C_i(W)$. We say that $\sigma$ is \emph{of type $\fr$} if for every
$i\in[d]$ there is a measurable $\Phi_i\colon W^{[d-1]}\to\T$ such that
\begin{equation}\label{eq:typeeq}
\sum_{\eps\in\{0,1\}^{d-1}}(-1)^{|\eps|}\,\sigma(h;w_\eps)=\Phi_i(h^\Delta\bw)-\Phi_i(\bw)
\qquad\text{for all }h\in H_i\text{ and a.e.\ }\bw ,
\end{equation}
where $h^\Delta$ is the diagonal action. We call \eqref{eq:typeeq} the \emph{type equations}. We
say that $\sigma$ is \emph{exact} if $\square_i\sigma=0$ for every $i$, that is, if \eqref{eq:typeeq}
holds with $\Phi_i=0$. Equivalently, $e(\sigma(h;\cdot))\in P_{\fr\sm i}(W)$ for all $i$ and all
$h\in H_i$ (Lemma~\ref{lem:exact}). For $H_1=\dots=H_d$ this is the notion of type of
\cite[\S6]{HK05}, \cite[\S4]{BTZ10} and \cite[\S3]{TZ16}.

The hypothesis of Theorem~A says that one can obtain $\Gamma$ from the members of the frame by
repeatedly adding two of the subgroups already obtained, in such a way that the system is
quasirandom for each pair of subgroups which are added. To make this precise, let $Y$ be a
$\Gamma$-system. The \emph{quasirandom closure} $\cQ_Y(\fr)$ of $\fr$ relative to $Y$ is the
smallest set $\cQ$ of subgroups of $\Gamma$ such that
\begin{enumerate}[label=\textup{(\roman*)}]
\item $H_1,\dots,H_d\in\cQ$, and
\item $D+D'\in\cQ$ whenever $D,D'\in\cQ$ and $Y$ is $(D,D')$-QR.
\end{enumerate}
Such a smallest set exists, since the intersection of all sets of subgroups with (i) and (ii)
again has (i) and (ii). We say that \emph{$\Gamma$ is quasirandomly generated by $\fr$ relative to
$Y$} if $\Gamma\in\cQ_Y(\fr)$. Equivalently, there is a finite binary tree whose leaves are labelled
by members of $\fr$ and whose root is labelled by $\Gamma$, such that every internal node is labelled
by the sum $D+D'$ of the labels $D,D'$ of its two children, and $Y$ is $(D,D')$-QR. We call such a
tree a \emph{quasirandom tree}. Every member of $\cQ_Y(\fr)$ is a sum $H_B:=\sum_{i\in B}H_i$ with
$\emptyset\ne B\subseteq[d]$, since the set of these sums has properties (i) and (ii), as
$H_B+H_{B'}=H_{B\cup B'}$ (Lemma~\ref{lem:closure}(a)). In particular, if $\Gamma$ is quasirandomly generated by
$\fr$, then $H_1+\dots+H_d=\Gamma$.

\begin{theoremA}[Abelian extension and type equations]
Let $\Gamma$ be a countable abelian group acting ergodically on $(X,\mu)$, let
$\fr=(H_1,\dots,H_d)$, $d\ge3$, be a frame, and let $W$ be as in \eqref{eq:intro-W}. Suppose that
$\Gamma$ is quasirandomly generated by $\fr$ relative to $X$, or, more generally, relative to $W$.
\begin{enumerate}[label=\textup{(\roman*)}]
\item There are a compact metrizable abelian group $U$ and a cocycle $\rho\colon\Gamma\times W\to U$
such that the skew product $W\times_\rho U$ is ergodic and isomorphic to $Z_\fr(X)$ by an
isomorphism which is the identity on $W$.
\item Let $U$ be any compact metrizable abelian group and $\rho\colon\Gamma\times W\to U$ any cocycle
as in \textup{(i)}. Then for every $\chi\in\widehat U$ the cocycle $\chi\circ\rho$ is of type $\fr$,
that is, $\square_i(\chi\circ\rho)$ is a coboundary of $C_i(W)$ for every $i\in[d]$.
\end{enumerate}
\end{theoremA}

When $H_1=\dots=H_d=\Gamma=\Z$, Theorem~A recovers the result of Host and Kra that the factor of
order $d-1$ is an abelian group extension of the factor of order $d-2$, by a cocycle of type $d-1$
\cite[Propositions~6.3 and~6.4]{HK05}. In that case, and more generally whenever one of the
subgroups equals $\Gamma$, quasirandomness is not needed, since then $\Gamma\in\cQ_X(\fr)$. For $d=2$
there is nothing to prove: if $X$ is $(H_1,H_2)$-QR and $H_1+H_2=\Gamma$, then
$Z_\fr(X)=\cI(H_1)\vee\cI(H_2)=W$. Theorem~A is proved in
\S\S\ref{sec:faces}--\ref{sec:type}. Part~(i) is proved in \S\ref{sec:layer}, along the quasirandom
tree, and part~(ii) in \S\ref{ssec:typeproof}.

Quasirandom systems arise naturally from the study of box norms in combinatorics, through a
correspondence principle. Recall from \S\ref{ssec:intro-boxnorms} that for two subgroups with
trivial intersection the finitary inverse theorem for the box norm is elementary: a function with
large box norm correlates with a product of two invariant functions. If the alphabet of the
correspondence principle of \cite{TZ10} is closed under the formation of these products, then the
limit systems are quasirandom for the corresponding pairs of subgroups. This is carried out in the companion paper \cite[\S4.2 and Lemma~5.6]{II} for the three
pairs of directions of \S\ref{ssec:intro-squares} (see \S\ref{ssec:companion}). The same
argument applies to the pairs of sums of members of a frame of directions in $(\Fp^n)^k$ which
intersect trivially, and more generally to the independent families of such sums. Indeed, the limit
systems satisfy hypothesis (Q) of Definition~\ref{def:Q} \cite[Theorem~7.6]{II}. For a frame in
general position of rank $k$, hypothesis (Q) gives a quasirandom tree for every subframe with at
least $k+1$ members, and Theorem~A applies to these subframes (Corollary~\ref{cor:gp} and
\cite[Corollary~7.7]{II}). For $k+1$ directions in general position in $V^k$ the only such
subframe is the frame itself.

The extension of Theorem~A also describes the exact functions (Theorem~\ref{thm:exact} in
\S\ref{ssec:thmC}). Under the hypotheses of Theorem~A, every exact function is the product of a
$W$-measurable function and a \emph{vertical character} $e(\chi(u))$, $\chi\in\widehat U$, where $u$ is
the fibre coordinate of $W\times_\rho U$. Moreover, once the inverse theorem with exact functions
is known for the frames $\fr\sm i$, it holds for $\fr$ if and only if every cocycle $\chi\circ\rho$
is cohomologous to an exact cocycle. The question is therefore whether the type equations
\eqref{eq:typeeq}, which hold up to coboundaries $\Phi_i$ by Theorem~A(ii), can be solved with
$\Phi_i=0$ after changing the cocycle by a coboundary. Part~II treats this question for the three
directions $T$, $S$, $R$. The author intends to study higher order type equations in forthcoming papers.

\subsection{Part II: pairwise quasirandom systems}\label{ssec:introII}
We return to the three directions $T$, $S$, $R$ of \S\ref{ssec:intro-squares}. The box factor of
two directions $D,D'$ always contains $Y_D\vee Y_{D'}$, and we call $X$ \emph{pairwise quasirandom} if
it is $(D,D')$-QR for each pair of directions $D\ne D'$. We work under the following two hypotheses.
\begin{itemize}[leftmargin=3.2em]
\item[(E)] The action of $G$ on $X$ is ergodic.
\item[(Z)] $X$ is pairwise quasirandom:
\[ Z_{T,S}(X)=Y_S\vee Y_T,\qquad Z_{S,R}(X)=Y_S\vee Y_R,\qquad Z_{R,T}(X)=Y_R\vee Y_T. \]
\end{itemize}
A pairwise quasirandom system need not be
magic, in the sense of Host, for the three directions together: for the Heisenberg nilsystem of \S\ref{sec:heis},
$Z_{T,S,R}(X)=X\ne Y_S\vee Y_T\vee Y_R$.

Hypothesis (Z) does not hold for general systems. For example, it fails for the rotations
$T_gw=w+\iota(g)$, $S_hw=w+\iota(h)$ on a non-trivial compact abelian group $A$, where
$\iota\colon V\to A$ is a homomorphism with dense image. Indeed, here $Y_S$ and $Y_T$ are trivial,
while $Z_{T,S}(X)=X$, since by (K5) in \S\ref{sec:prelim} the factor $Z_{T,S}(X)$ is the maximal
compact extension of $Y_S$ in $X$ relative to the action of $T$. In this example an eigenfunction $e(\lambda(w))$,
$\lambda\in\widehat A$, becomes measurable with respect to the join of the invariant factors after
passing to the extension
\[ T_g(w,v)=(w+\iota(g),\,v+\iota(g)),\qquad S_h(w,v)=(w+\iota(h),\,v) \]
on $A\times A$, since $e(\lambda(w))=e(\lambda(w-v))\,e(\lambda(v))$ with $w-v$ invariant under $T$ and $v$
invariant under $S$. This is the phenomenon behind Host's magic extensions. Host showed that every system of
commuting transformations has an extension which is magic for them \cite{Ho09}. For two
transformations $S$, $T$ this is an $(S,T)$-QR extension. For the rotation above, the extension on
$A\times A$ is pairwise quasirandom: in the coordinates $(x,y)=(v,w-v)$ it is the rotation $A^2$ of
Lemma~\ref{lem:A2}, of which $X$ is the factor $\sigma(x+y)$. In general, Host's extension for the pair $(T,S)$ is an extension of the whole action of $G$, and the
difficulty is to treat the three pairs at the same time. One can show that this is possible:
every ergodic $G$-system has an ergodic pairwise quasirandom extension
(Remark~\ref{rem:qrext}). We do not use this result.
Hypothesis (Z) asks
that $X$ itself be quasirandom for the three pairs of directions.

\emph{The scope of the results.} All results of Part~II are proved for pairwise quasirandom
systems only. Explicit examples are the rotations of $G$ on $A^2$ by
$(g,h)\mapsto(\iota g,\iota h)$ and the Heisenberg nilsystem constructed in \S\ref{sec:heis}. Moreover, the limit
systems of the correspondence principle of \cite{II} satisfy (E) and (Z) \cite[Lemmas~5.4
and~5.6]{II}, because the alphabet of the correspondence is closed under corner witnesses
(\S\ref{ssec:companion}). For the finitary application the
correspondence limits are the right systems. The application needs an inverse theorem on the
limit system $X$ itself, with correlating functions whose structure is explicit: the invariant
factors of $X$ correspond to the functions of $x$, of $y$ and of $x+y$. An extension of $X$ cannot
serve this purpose. Without (Z), the results of Part~I still describe the box factor of every ergodic
system as far as Corollary~\ref{cor:cover}.

\subsection{The main results}\label{ssec:intro-results}
Assume (E) and (Z). Since any two directions generate $G$ and $X$ is quasirandom for each pair of
them, $G$ is quasirandomly generated by the frame $(T,S,R)$ relative to $X$. Hence Theorem~A applies
to $\Gamma=G$ and $(T,S,R)$, with $W=Y=Y_S\vee Y_T\vee Y_R$. It follows that the box factor $Z_{T,S,R}(X)$ is an
abelian group extension $Y\times_\rho U$, and every character $\chi\circ\rho$, $\chi\in\widehat U$, is
of type $(T,S,R)$ (Theorem~\ref{thm:ext}). The
base $Y$ is described in Theorem~\ref{thm:base}. The three invariant factors are ergodic
$V$-systems with the same group $\Lambda\le\widehat V$ of eigenvalues. Let $A:=\widehat\Lambda$ be the
\emph{Kronecker group} of the system, and let $\iota\colon V\to A$ be dual to the inclusion. Then
there are measurable maps $x,y,s\colon X\to A$, generating the Kronecker factors of $Y_S$, $Y_T$,
$Y_R$, with
\[ x(T_gS_hw)=x(w)+\iota(g),\qquad y(T_gS_hw)=y(w)+\iota(h),\qquad s=x+y . \]
Moreover, $Y_S$ and $Y_T$ are independent, and $Y_R$ is relatively independent of $Y_S\vee Y_T$
over $\sigma(s)$.

Structure theories of characteristic factors proceed by induction on the number of directions.
For the three directions, the induction gives that $Z_{T,S,R}(X)$ is a compact extension of
$Z_{T,S}(X)=Y_S\vee Y_T$ relative to $R$ (Theorem~\ref{thm:compact}(i)). This is the wrong base:
$Z_{T,S,R}(X)$ contains the third invariant factor $Y_R$, which in general is not contained in
$Y_S\vee Y_T$. The right base is the join $Y$ of all three invariant factors.

\emph{The obstruction.} We write $P_{T,S,R}(X)$ for the exact functions of the frame $(T,S,R)$.
By (Z), $X$ is $(S,R)$-QR, and therefore the exact functions of the pair $(S,R)$
are the products of invariant functions (Lemma~\ref{lem:pairexact}). Combining this with Theorem~\ref{thm:exact}, we see that
the inverse theorem with exact functions for $(T,S,R)$ is equivalent to the following statement about the
cocycle: \emph{for every $\chi\in\widehat U$ there is a function $\theta$ on $Y$ such that}
\begin{equation}\label{eq:exactintro}
\chi\bigl(\rho(T_g;\cdot)\bigr)=\Delta_{T_g}\theta+\nu_S(g;\cdot)+\nu_R(g;\cdot)\qquad(g\in V),
\end{equation}
\emph{with $\nu_S(g;\cdot)$ and $\nu_R(g;\cdot)$ measurable with respect to $Y_S$ and $Y_R$.} The
obstruction to solving \eqref{eq:exactintro} is a cohomology class. To every cocycle of type
$(T,S,R)$, in particular to every $\chi\circ\rho$, we associate a class in the measurable
cohomology group $\Hm^3(A,\T)$ of the Kronecker group, and \eqref{eq:exactintro} can be solved if
and only if this class vanishes (Theorems~\ref{thm:obst} and~\ref{thm:inverse}). These results hold
for every countable abelian group $V$, and so does the descent to the \emph{Kronecker factor} $A^2$,
the rotation $T_gS_h(x,y)=(x+\iota g,y+\iota h)$ of $G$ on $A\times A$: modulo coboundaries and
functions which are invariant under $S$ or under $R$, every solution of the type equation for the
direction $T$ is the pull-back of a solution on $A^2$ (Theorem~\ref{thm:descent}). When $V$ is a
countable free abelian group and the group of eigenvalues $\Lambda$ is torsion free, the companion
paper \cite{III} represents every class by an explicit solution on $A^2$, built from finitely many
elementary quasi-homomorphisms, and applies this to an inverse theorem for the box norm on
$\Z/N\Z\times\Z/N\Z$.

\emph{Vector spaces over $\Fp$.} The class restricts to zero on the orbits of $S$: its pull-back along
$\iota\colon V\to A$ vanishes (Corollary~\ref{cor:restrict}). For vector spaces over $\Fp$ this
forces it to vanish (Theorem~\ref{thm:split}). This gives the main result
of the paper.

\begin{theorem}[Inverse theorem with exact functions over $\Fp$]\label{thm:main}
Let $V$ be a countable vector space over $\Fp$, and let $X$ be a system of two commuting
actions $T,S$ of $V$ which satisfies \textup{(E)} and \textup{(Z)}. Then a function
$F\in L^\infty(X)$ has positive box seminorm $\tn{F}_{T,S,R}$ if and only if $\int F\,\ov\Psi\,d\mu\ne0$
for some exact function $\Psi$. Moreover a function $\Psi\colon X\to S^1$ is exact if and only if
\begin{equation}\label{eq:12intro}
\Psi\circ T_g=e\bigl(\alpha_S(g;\cdot)+\alpha_R(g;\cdot)+B(y,g)\bigr)\,\Psi,\qquad
\Psi\circ S_h=e\bigl(\alpha_T(h;\cdot)+\alpha_R(h;\cdot)+B(h,x)\bigr)\,\Psi
\end{equation}
for all $g,h\in V$, where $\alpha_S,\alpha_T,\alpha_R$ are cocycles of the invariant factors of $S$, $T$,
$R$, $B$ is a bilinear form on $V$ such that the characters $B(h,\cdot)$ and $B(\cdot,g)$ of $V$
belong to $\Lambda$, and $x,y$ are the Kronecker coordinates of the invariant
factors of $S$ and $T$ \textup{(}see \S\ref{ssec:cocycles} for the notation\textup{)}.
\end{theorem}

Theorem~\ref{thm:main} combines Theorems~\ref{thm:inverse} and~\ref{thm:split} and
Proposition~\ref{prop:normone}, which are proved in \S\S\ref{sec:obst}--\ref{sec:normal}. In the
finite model the solutions of \eqref{eq:12intro} are the box phases. The identities
\eqref{eq:12intro} come from a normal form of the extension cocycle: over $\Fp$, every $\chi\circ\rho$
is cohomologous to the sum of the lifts to $Y$ of three cocycles of the invariant factors and a
bilinear cocycle defined by a bilinear form as in Theorem~\ref{thm:main}, which we call
\emph{separately continuous} (Theorem~\ref{thm:Fp}). This is
how the counterpart of the factor $e(B(x,y))$ of the box phases arises.

\emph{The case $V=\Z$.} For $V=\Z$ the obstruction class need not vanish. We identify $\widehat\Z$
with $\T$. A \emph{quasi-homomorphism} is a Borel map $C\colon A\to\T$ with
$C(t)+C(t')-C(t+t')\in\Lambda$ for all $t,t'\in A$. The class of every cocycle of type $(T,S,R)$ is
the class of a quasi-homomorphism $C$ (\S\ref{ssec:cocycles}), and in the normal form the bilinear
cocycle is replaced by a cocycle $\sigma^C$ defined by $C$ (Theorem~\ref{thm:Z}). Modulo sums of
lifted cocycles, the cocycles which satisfy the type equation of the direction $T$ are pulled back
from the Kronecker factor $A^2$ (Corollary~\ref{cor:classesZ}). Proposition~\ref{prop:heis} provides an
explicit construction where the inverse theorem with exact functions fails.

\subsection{The argument: old and new ideas}\label{ssec:ideas}
We describe the proof and say where its ideas come from.

\emph{Part~I.} The cubic measures $\mu^{[d]}$, the seminorms defined by them and their
characteristic factors were introduced in \cite{HK05}, for a single transformation. They were
extended in \cite{Ho09} to commuting transformations, and in \cite{TZ16} to arbitrary subgroups of
a countable abelian group. We use this theory for frames of subgroups and without ergodicity.
The facts which we need are collected in \S\ref{ssec:cubes}. For a single
transformation, Theorem~\ref{thm:compact} was proved in \cite{HK05}, on the basis of the structure
theory of Furstenberg \cite{Fu77}, Zimmer \cite{Zi76a,Zi76b} and Mackey \cite{Ma66}. For a frame,
Lemma~\ref{lem:compact} gives compactness over $W$ relative to each $H_i$, by a similar argument.
Compactness relative to their sum then follows from the theorem of Furstenberg and Katznelson on
sums of subgroups \cite[Proposition~2.3]{FK78}.

We call the compact group $K$ of Theorem~\ref{thm:compact}(iii) the \emph{structure group} of the
extension. The main point of Theorem~A is that $K$ is abelian. In \cite{HK05} the structure group
is shown to be abelian via the following argument: a fibre rotation applied at the two vertices of
an edge of the cube acts trivially on the invariant $\sigma$-algebra of the cube, and the
commutator of two such edge rotations, along two edges of the next cube which meet at a single
vertex, is the rotation by the commutator of the two group elements at that vertex alone, which
must then be trivial. A variant of this argument, due to Szegedy \cite{Sz09}, is used for two
subgroups in \cite{TZ16}. For a frame of distinct subgroups, however, this argument determines the
structure group only if the lower box factors of the \emph{cover} are already known to lie in the
base, and this is not known a priori. The proof given here has three new ingredients. First, fibre
rotations are applied on faces of all dimensions (Lemma~\ref{lem:faces}). This gives normal
subgroups $K_B$ of the structure group, one for each subframe, such that $K_B$ and $K_{B^c}$
commute. Second, a group theoretic lemma (Lemma~\ref{lem:group}) shows that for $d\ge3$ these
relations force all $K_B$ to coincide with one abelian normal subgroup. Hence the cover is an
abelian extension of an \emph{invariant layer} $\cM$, a system which is generated over $W$ by its
$H_i$-invariant functions, for each $i$. Third, a lemma on relatively independent joinings
(Lemma~\ref{lem:layer}), applied at the internal nodes of a quasirandom tree, shows that the
invariant layer is trivial (Proposition~\ref{prop:nolayer}).

\emph{Part~II.} By Part~I, the box factor is an abelian group extension $Y\times_\rho U$ of the join
$Y$ of the three invariant factors, and the cocycle $\rho$ satisfies the type equations
\eqref{eq:typeeq}. To solve them we first need the structure of the base $Y$
(Theorem~\ref{thm:base}). It follows from condition (Z), the description of the box factor of two
subgroups as a maximal compact extension, and the classical
description of the invariant functions of a product system by eigenfunctions
(Lemma~\ref{lem:tensor}).

We then solve the type equation \eqref{eq:typeeq} for the direction $T$. It is a relative of the
functional equation of Conze and
Lesigne \cite{CL84,Les84}, which governs the systems of order two. By a doubling argument it is equivalent to
a \emph{pair equation} on the pairs of points of one fibre of $Y\to Y_S$.
Statements of this kind are a basic tool in \cite{Zi02,Zi07}, and the
proofs of Proposition~\ref{prop:pair}, of Lemma~\ref{lem:simp}(d) and of Lemma~\ref{lem:pairexact}
follow the idea of the proofs there.

Passing from the pair equation to the equation \eqref{eq:exactintro} on single points is new.
Let $\delta$ denote the alternating sum over the faces of a simplex. For a solution $m$ of the pair
equation, $c:=\delta m$ is a function of three points of one fibre of $Y\to Y_S$, and it is the sum
of a function $c_T$ of their $Y_T$-coordinates and a function $c_R$ of their $Y_R$-coordinates
(Lemma~\ref{lem:decomp}). Since $\delta c=\delta\delta m=0$, the function $\Omega:=\delta c_T=-\delta c_R$ of four
points $z_0,\dots,z_3$ of one fibre is a function of their $Y_T$-coordinates and also of their
$Y_R$-coordinates.
Hence it depends only on the differences $y(z_i)-y(z_{i-1})$ of their Kronecker coordinates
(Lemma~\ref{lem:simp}(c)), and it is a measurable $3$-cocycle of $A$.
Its class vanishes if and only if \eqref{eq:exactintro} can be solved
(Proposition~\ref{prop:integrate}). Every class is the class of a solution on the Kronecker factor
$A^2$, and this gives the descent (Theorem~\ref{thm:descent}). For comparison, for the equation of Conze and Lesigne the
corresponding obstruction lies in a second cohomology group.

To show that the class vanishes over $\Fp$ we also use the $S$-part of the cocycle. If the class is
represented by a \emph{strict} cocycle $k$ of $A$, that is, by an everywhere defined Borel map
$A^3\to\T$ which satisfies the cocycle identity at every point of $A^4$, then the cocycle identity
which ties the $T$-part to the $S$-part shows that $(h,h',h'')\mapsto k(\iota h,\iota h',\iota h'')$ is
a coboundary of $V$ (Proposition~\ref{prop:restrict} and Corollary~\ref{cor:restrict}). The cocycle
$k$ must be strict, because $\iota(V)^3$ is a null set when $A$ is infinite. If $V$ is a vector space
over $\Fp$, then $A$ is profinite, and by the continuity theorem of Austin and Moore \cite{AM13}
every class of $\Hm^3(A,\T)$ is lifted from a finite quotient $A/O$. Such a class has a strict
representative. Moreover the homomorphism $V\to A/O$ has a right inverse which is a homomorphism.
Hence the pull-back from $A/O$ to $V$ is injective, and the class vanishes. For $V=\Z$ the
pull-back from $A$ to $V$ sends every class of $\Hm^3(A,\T)$ to zero, whether the class vanishes or
not, because $H^3(\Z,\T)$ is zero. Thus it gives no information on the class, and the
class need not vanish (\S\ref{sec:heis}).

Finally, given \eqref{eq:exactintro}, the cocycle identities determine the $S$-part of the cocycle
(Proposition~\ref{prop:Spart}), and the cocycle is a \emph{twisted sum} of three twisted cocycles of
the invariant factors (Proposition~\ref{thm:general}). Over $\Fp$ the alternating form of the
multiplier of the twisted sum has a separately continuous half, and this turns the twisted sum into
three cocycles of the invariant factors and a bilinear cocycle (Theorem~\ref{thm:Fp}). For $V=\Z$
the normal form is obtained instead from a strict cocycle which represents the class
(Proposition~\ref{prop:normalk}). The bilinear cocycles are the analogue, for two commuting
actions, of the Heisenberg type extensions of \cite{BTZ10}.

\subsection{The finitary application}\label{ssec:companion}
The finite model of \S\ref{ssec:intro-squares} is a $G$-system for $V=\Fp^n$, and
Theorem~\ref{thm:main} applies to it. However, for a finite system it has no content, since every
non-zero function on $\Fp^n\times\Fp^n$ has positive box norm and correlates with some box phase.
The content of Theorem~\ref{thm:main} in the finite setting is quantitative, and it is extracted
in the companion paper \cite{II} by a correspondence principle. This gives the alternative proof
of the theorem of Astra mentioned in \S\ref{ssec:intro-squares}.

\emph{The deduction.} The proof is by contradiction. Suppose that
$f_j\colon\Fp^{n_j}\times\Fp^{n_j}\to\C$ are bounded by one and satisfy $\|f_j\|_\square\ge\delta$, but
correlate with no box phase by more than $1/j$. Random sampling along subspaces encodes the
$f_j$, together with countably many auxiliary functions, as invariant measures on a compact
space, and a limit of these measures along a subsequence $J$ is a system $X$ of two commuting actions of the countable
vector space $V=\bigoplus\Fp$, with a function $F$. As in \cite{TZ10}, $X$ satisfies (E), and
$\tn{F}_{T,S,R}=\lim_{j\in J}\|f_j\|_\square\ge\delta$ \cite[Lemmas~5.4 and~5.5]{II}. The results of the present paper enter at three points.
\begin{enumerate}[label=\textup{(\arabic*)},leftmargin=2.2em]
\item \emph{Hypothesis} (Z). The limit of a general correspondence need not be pairwise quasirandom
(\S\ref{ssec:introII}). However, the correspondence can be arranged so that the limit system
remembers the elementary inverse theorem for two directions (\S\ref{ssec:intro-boxnorms}). For a
function $f$ on $V_n\times V_n$ bounded by one and two directions $D_1\ne D_2$ there are functions
$\alpha,\beta$ bounded by one, $\alpha$ invariant under $D_2$ and $\beta$ under $D_1$, with
$|\E_{z\in V_n\times V_n}f(z)\,\alpha(z)\,\beta(z)|\ge\|f\|_{D_1,D_2}^4$ \cite[Lemma~3.6]{II}. In
\cite[\S4.2]{II} the alphabet of the correspondence is closed under the formation of these
\emph{corner witnesses}. In the limit this gives
$\tn{F'}_{D_1,D_2}^4\le\|\E(F'\mid Y_{D_1}\vee Y_{D_2})\|_{L^1(\mu)}$ for every $F'$ on $X$ bounded by
one, and hence $Z_{D_1,D_2}(X)=Y_{D_1}\vee Y_{D_2}$ for each of the three pairs \cite[Lemma~5.6]{II}.
Thus (Z) holds for $X$, and Theorem~\ref{thm:main} applies. The systems which matter for the
finitary problem therefore satisfy a condition much stronger than ergodicity, and this is what
makes a precise structure theorem possible.
\item \emph{The inverse theorem.} Theorem~\ref{thm:main} provides an exact function $\Psi$ on $X$
with $\int F\,\ov\Psi\,d\mu\ne0$. Approximating $\Psi$ by a polynomial in the values of finitely many of the
encoded functions at finitely many points of $V$, and transferring the correlation back, one finds that the $f_j$ correlate,
uniformly in $j$, with functions $\psi_j$ bounded by one whose box norm is close to one
\cite[Proposition~5.7]{II}.
\item \emph{From approximate to exact solutions.} A function with box norm close to one is
close to a box phase. This ``$99\%$ inverse theorem'' is \cite[Theorem~6.1(i)]{II}. It can be
deduced from a stability theorem of Austin \cite{Au13a}. To make \cite{II} self-contained, we give an
alternative proof there. It follows that $f_j$ correlates with a box phase, which contradicts the choice of
$f_j$.
\end{enumerate}

\emph{The bilinear term.} The bilinear term of Theorem~\ref{thm:main} corresponds to the factor
$e(B(x,y))$ of the box phases. In the finite model every function is measurable with respect to
$Y$, and the bilinear cocycle is the coboundary of the function $B(y,x)$. What Theorem~\ref{thm:main} says about the finite
models, namely bounds which are uniform in $n$, is seen only in the limit systems, where the group
of eigenvalues is infinite, $B$ is only separately continuous, and the form $\Alt(B)$ may have
infinite rank. Heuristically, a sequence of box phases whose forms $B_j-B_j^t$ have unbounded rank,
which by \S\ref{ssec:intro-squares} are far from the products of invariant functions, is encoded in
the limit by a bilinear term whose form $\Alt(B)$ has infinite rank.

\subsection{Organisation}
Part~I consists of \S\S\ref{sec:prelim}--\ref{sec:type}: the preliminaries on cubic measures and
compact extensions (\S\ref{sec:prelim}), the exact functions and exact cocycles (\S\ref{sec:one}),
the compact extension (Theorem~\ref{thm:compact}, \S\ref{sec:compact}), the proof of Theorem~A
(\S\S\ref{sec:faces}--\ref{sec:type}), and Theorem~\ref{thm:exact} (\S\ref{ssec:thmC}). Part~II
consists of \S\S\ref{sec:results}--\ref{sec:heis}. It begins with the statements of its results
(\S\ref{sec:results}), and the organisation of their proofs is described at the end of
\S\ref{ssec:twosteps}. Appendix~\ref{app:compact} contains the proofs of the facts (K3)--(K5) on
compact extensions, and Appendix~\ref{app:coh} the facts on measurable cohomology which are used in
Part~II, together with the computation of $\Hm^3(A,\T)$ for $V=\Z$.

Theorem~\ref{thm:main} uses Part~I, \S\S\ref{sec:base}--\ref{sec:normal}, Appendix~\ref{app:compact},
and the continuity theorem of Austin and Moore \cite{AM13}.
\S\S\ref{sec:Z} and~\ref{sec:heis}, Appendix~\ref{app:coh} and the theorems of Moore \cite{Mo76} are
used only for $V=\Z$.

\subsection{Notation and conventions}\label{ssec:notation}
$\T=\R/\Z$ is written additively, $e(t):=e^{2\pi it}$, $S^1:=\{\zeta\in\C:|\zeta|=1\}$, and $\cj$
denotes complex conjugation, $\cj F:=\ov F$. All probability spaces are standard, and all actions of countable
groups are by measure preserving Borel maps. A \emph{factor} of a system is an invariant
sub-$\sigma$-algebra, considered modulo null sets; we identify it with the corresponding factor
system, and write $\vee$ and $\wedge$ for joins and intersections, $\E(\cdot\mid\cA)$ for
conditional expectations, and $\mu=\int\mu_z\,dz$ for disintegrations. Equalities between
measurable functions hold almost everywhere, and identities indexed by group elements are
required to hold, for each element, almost everywhere. For a standard probability space
$(X,\mu)$ and a sub-$\sigma$-algebra $\cA$, $L^0(X)=L^0(X,\T)$ is the group of the measurable maps
$X\to\T$ modulo null sets, and $L^0(\cA)$ its subgroup of $\cA$-measurable maps. For
$n\in L^0(X)$ and a measure preserving map $\gamma$ we write $\Delta_\gamma n:=n\circ\gamma-n$;
for complex valued $F$, $\Delta_\gamma F:=(F\circ\gamma)\ov F$; so
$\Delta_\gamma e(n)=e(\Delta_\gamma n)$. For a frame $\fr=(H_1,\dots,H_d)$,
\[ \cS_\fr(X):=\{n\in L^0(X):\ \Delta_{h_1}\cdots\Delta_{h_d}n=0\ \text{for all }h_i\in H_i\},\qquad
P_\fr(X)=\{e(n):n\in\cS_\fr(X)\}. \]

Let a countable abelian group $\Gamma$ act on $W$. For a Polish abelian group $U$, written
additively, a \emph{cocycle} is a measurable $\sigma\colon\Gamma\times W\to U$ with
\[ \sigma(\gamma+\gamma';w)=\sigma(\gamma;w)+\sigma(\gamma';\gamma w); \]
for measurable
$F\colon W\to U$, $\partial F(\gamma;w):=F(\gamma w)-F(w)$ is a \emph{coboundary}, and
$\sigma\sim\sigma'$ (cohomologous) means that $\sigma-\sigma'$ is a coboundary. For a compact
metrizable group $K$, written multiplicatively, a cocycle is a measurable
$\sigma\colon\Gamma\times W\to K$ with
\[ \sigma(\gamma+\gamma';w)=\sigma(\gamma';\gamma w)\,\sigma(\gamma;w), \]
and the skew product $W\times_\sigma K$ is $W\times K$ with the product of the measure of $W$ and of
the Haar measure $m_K$ and the action $\gamma(w,k):=(\gamma w,\sigma(\gamma;w)k)$; for a closed
subgroup $L\le K$, $W\times_\sigma K/L$ is its factor of the functions which are invariant under
the right translations by $L$. F\o lner sequences are denoted $(\Phi_n)$, and
$\E_{h\in\Phi}$ is the average over a finite set $\Phi$. The dual group of a discrete or compact
abelian group $B$ is denoted $\widehat B$.

\subsection{AI Statement}\label{ssec:AI}
This project began in September 2026, when I learned from S.~Peluse that the large language
model Astra had produced a finitary proof of an inverse theorem for the box norm associated
with the directions $(1,0)$, $(0,1)$ and $(1,-1)$ \cite{As26}. I had
highlighted this problem in my recent ICM talk \cite{Zi26}. In a forthcoming paper \cite{GLP}, Green, Leng and Peluse give an
interpretation of Astra's finitary proof. In this paper and in its companion \cite{II} I pursue
a dynamical approach.

The paper was written with the assistance of the language models Claude Opus~5.5 and Claude
Fable~5.1, developed by Anthropic. In my prompts I introduced the relevant background: my own
work \cite{Zi02,Zi07}, my joint work with Bergelson and Tao \cite{BTZ10} and with Tao
\cite{TZ10,TZ12,TZ16}, and the work of Host and Kra \cite{HK05,HK18}, Host \cite{Ho09},
Austin \cite{Au10,Au10b,Au13a,Au13b,Au15a,Au15b}, Conze and Lesigne \cite{CL84}, and
Furstenberg and Weiss \cite{FW96}. I worked in collaborative mode on two separate projects, one
on the ergodic theorem for three dependent directions, which led to the present paper, and one
on the combinatorial result via the correspondence principle, which led to \cite{II}. After a
couple of weeks of exploring both projects, I was able to pin down what the finitary inverse
theorem for the box norm along two directions translates to in the ergodic setting, namely the
pairwise quasirandomness of the limit systems. It also became clear that the right base in the
ergodic setting is the join of the invariant factors of all three directions, rather than the
join of two of them, which is what arises naturally from an inductive argument. In the
remaining prompts I guided the model, step by step, through the proof of the ergodic-theoretic
result: first through the abelianization argument, which leads to the type equations; then
through the analysis of the type equations in special cases, with weakly mixing invariant
factors and with Kronecker invariant factors; and then in general. Finally, running the language model Claude Fable~5.2 on this paper and its companion \cite{II} led to simplifications of some of the ergodic-theoretic arguments, and to the alignment of the notation and the numbering of the two papers.

\part{Box factors of general frames}
\section{Preliminaries: cubic measures and compact extensions}\label{sec:prelim}

Throughout, $\Gamma$ is a countable abelian group, written additively, and a $\Gamma$-system is
a standard Borel probability space $(X,\mu)$ with a measure preserving action
$\gamma\mapsto T_\gamma$ of $\Gamma$. We write $\gamma x$ for $T_\gamma x$. Factors are identified with
invariant sub-$\sigma$-algebras, modulo null sets. For $H\le\Gamma$, $\cI(H)=\cI_X(H)$ is the
$\sigma$-algebra of the $H$-invariant sets. All F\o lner sequences are sequences of finite
subsets. We use the mean ergodic theorem in the following form: for a unitary
representation $U$ of a countable abelian group $H$ on a Hilbert space and a F\o lner
sequence $(\Phi_n)$ of $H$, $\E_{h\in\Phi_n}U_h$ converges strongly to the orthogonal projection
onto the $U(H)$-invariant vectors. Here $\E_{h\in\Phi}$ denotes the average over the finite set
$\Phi$.

The facts on cubic measures and on compact extensions which we use are collected in
\S\ref{ssec:cubes} and \S\ref{ssec:compact}, with references. In places where the literature treats a special case
only, we indicate why the proofs carry over. The facts (K3)--(K5) on compact extensions are proved
in Appendix~\ref{app:compact}.

\subsection{Relatively independent joinings}
If $(W,\nu)$ is a standard probability space and $\cA$ a sub-$\sigma$-algebra, the relatively
independent self-joining $\nu\times_\cA\nu$ is the probability measure on $W\times W$ with
$\int F\otimes F'\,d(\nu\times_\cA\nu)=\int\E(F\mid\cA)\,\E(F'\mid\cA)\,d\nu$ for $F,F'\in L^\infty(\nu)$; if
$\nu=\int\nu_t\,dP(t)$ is the disintegration over $\cA$, then $\nu\times_\cA\nu=\int\nu_t\otimes\nu_t\,dP(t)$.
More generally, for factor maps $W_1\to\cZ\leftarrow W_2$ of systems, $W_1\times_\cZ W_2$ denotes the
relatively independent joining over $\cZ$, with the diagonal action. We use repeatedly:
\begin{equation}\label{eq:relprod}
\parbox{0.86\textwidth}{if an invertible measure preserving map $\theta$ of $(W,\nu)$ satisfies
$\theta^{-1}\cA=\cA$ modulo null sets, then $\theta\times\theta$ preserves $\nu\times_\cA\nu$; if moreover
$\theta$ fixes every $\cA$-measurable function, then $\theta\times\mathrm{id}$ preserves $\nu\times_\cA\nu$.}
\end{equation}
Indeed, in the first case $\E(F\circ\theta\mid\cA)=\E(F\mid\cA)\circ\theta$, and in the second case
moreover $\E(F\mid\cA)\circ\theta=\E(F\mid\cA)$.

\begin{lemma}[Functions on the relatively independent square]\label{lem:diag}
Let $(W,\nu)$ be a standard probability space, $\cA$ a sub-$\sigma$-algebra and $F\in L^2(\nu)$. Then
\[ \int|F-\E(F\mid\cA)|^2\,d\nu=\frac12\int|F(w)-F(w')|^2\,d(\nu\times_\cA\nu)(w,w') ; \]
so $F$ is $\cA$-measurable if and only if $F(w)=F(w')$ for $\nu\times_\cA\nu$-almost every $(w,w')$.
Likewise, a measurable map $\vartheta\colon W\to\T$ is $\cA$-measurable if and only if
$\vartheta(w)=\vartheta(w')$ for $\nu\times_\cA\nu$-almost every $(w,w')$.
\end{lemma}
\begin{proof}
Both marginals of $\nu\times_\cA\nu$ are $\nu$, so both sides are continuous in $F\in L^2(\nu)$; and for
bounded $F$ the right side is
$\|F\|_2^2-\mathrm{Re}\int F\otimes\ov F\,d(\nu\times_\cA\nu)=\|F\|_2^2-\|\E(F\mid\cA)\|_2^2$. For $\vartheta$,
apply this to $F=e(\vartheta)$.
\end{proof}

\subsection{Cubic measures, box seminorms, box factors}\label{ssec:cubes}
For $j\ge0$ write $X^{[j]}:=X^{\{0,1\}^j}$, with points $\bx=(x_\eps)_{\eps\in\{0,1\}^j}$, and
identify $X^{[j]}=X^{[j-1]}\times X^{[j-1]}$ by writing $\eps=(\eps',\eps_j)$ and $\bx=(\bx',\bx'')$
with $\bx'=(x_{\eps',0})_{\eps'}$, $\bx''=(x_{\eps',1})_{\eps'}$. For $\gamma\in\Gamma$ let
$\gamma^\Delta$ act diagonally on $X^{[j]}$, and put $|\eps|:=\eps_1+\dots+\eps_j$. Let
$\fr=(H_1,\dots,H_d)$ be a frame.

\begin{definition}[Cubic measures and box seminorms {\cite[\S3]{HK05}, \cite[\S2]{Ho09}, \cite[\S\S2, 3]{TZ16}}]\label{def:cubes}
Put $\mu^{[0]}:=\mu$ and, for $1\le j\le d$, $\mu^{[j]}:=\mu^{[j-1]}\times_{\cI_j}\mu^{[j-1]}$, where
$\cI_j$ is the $\sigma$-algebra of the $H_j^\Delta$-invariant sets of $(X^{[j-1]},\mu^{[j-1]})$. We write
$\mu^{[d]}_\fr=\mu^{[d]}_{H_1,\dots,H_d}:=\mu^{[d]}$, and for $f\in L^\infty(\mu)$
\[ \tn{f}_\fr=\tn{f}_{H_1,\dots,H_d}:=\Bigl(\int\bigotimes_{\eps\in\{0,1\}^d}\cj^{|\eps|}f\,d\mu^{[d]}_\fr\Bigr)^{1/2^d}. \]
\end{definition}
The integral is $\|\E(F\mid\cI_d)\|_2^2\ge0$ for $F:=\bigotimes_{\eps'}\cj^{|\eps'|}f$ on $X^{[d-1]}$. In
\eqref{eq:boxgeneral} the vertex $\eps$ is conjugated $d-|\eps|$ times. For odd $d$ this replaces the
integrand by its conjugate, and the integral does not change, since it is real. By
induction on $j$ and \eqref{eq:relprod}, $\Gamma^\Delta$ preserves $\mu^{[j]}$, and all one-dimensional
marginals of $\mu^{[j]}$ are equal to $\mu$. For $B\subseteq[d]$ let $\fr_B:=(H_i)_{i\in B}$, and
\[ \mu^{[B]}:=\mu^{[|B|]}_{\fr_B}\ \text{ on } X^{[B]}:=X^{\{0,1\}^B},\qquad Z_B(X):=Z_{\fr_B}(X),\qquad B^c:=[d]\sm B, \]
where $\{0,1\}^B$ is identified with $\{0,1\}^{|B|}$ by the increasing enumeration of $B$,
with $\mu^{[\emptyset]}=\mu$ and $Z_\emptyset(X)$ the trivial $\sigma$-algebra. Here $Z_\fr(X)$ is the box
factor of (C3) below. For a map $\phi$ of $X$ and a set $P\subseteq\{0,1\}^B$ of vertices,
$\phi^{(P)}$ is the map of $X^{[B]}$ which applies $\phi$ at the vertices in $P$ and the identity at
the others. A \emph{side map} of $X^{[d]}$ is a map $\gamma^{(P)}$ with $\gamma\in H_i$ and
$P=\{\eps:\eps_i=a\}$ for some $i\in[d]$ and $a\in\{0,1\}$. We use the following facts; references
follow the list.

\begin{itemize}[leftmargin=3.4em]
\item[(C1)] (Symmetry and faces.) For a permutation $\pi$ of $[d]$, the map
$(x_\eps)_\eps\mapsto(x_{\eps\circ\pi})_\eps$ carries $\mu^{[d]}_{H_{\pi(1)},\dots,H_{\pi(d)}}$ to
$\mu^{[d]}_{H_1,\dots,H_d}$. Here $\eps\in\{0,1\}^d$ is regarded as a map $[d]\to\{0,1\}$, so that
$(\eps\circ\pi)_k=\eps_{\pi(k)}$. Consequently, if $B\subseteq[d]$, $B^c=\{j_1,\dots,j_r\}$ and
$B_s:=B\cup\{j_1,\dots,j_s\}$, then, in the splitting
$X^{[B_s]}=X^{[B_{s-1}]}\times X^{[B_{s-1}]}$ according to the digit $\eps_{j_s}$,
$\mu^{[B_s]}=\mu^{[B_{s-1}]}\times_{\cI}\mu^{[B_{s-1}]}$ with $\cI$ the $\sigma$-algebra of the
$H_{j_s}^\Delta$-invariant sets of $(X^{[B_{s-1}]},\mu^{[B_{s-1}]})$. In particular the image of
$\mu^{[d]}$ under the projection to the vertices of a face $\{\eps:\eps|_{B^c}=q\}$ is $\mu^{[B]}$; for
$B=\{i\}$: two vertices which differ in the digit $i$ only have the joint law
$\mu\times_{\cI(H_i)}\mu$.
\item[(C2)] (Seminorms.) For $f_\eps\in L^\infty(\mu)$, $\eps\in\{0,1\}^d$, the Cauchy--Schwarz--Gowers
inequality holds:
$\bigl|\int\bigotimes_\eps f_\eps\,d\mu^{[d]}_\fr\bigr|\le\prod_\eps\tn{f_\eps}_\fr$. Hence $\tn{\cdot}_\fr$ is a seminorm on $L^\infty(\mu)$. Moreover
$\tn{f}_{H_1}=\|\E(f\mid\cI(H_1))\|_2$. Let $F:=\bigotimes_{\eps'}\cj^{|\eps'|}f$, the tensor product over
$\eps'\in\{0,1\}^{d-1}$, a function on $X^{[d-1]}$; then, for $d\ge2$ and any F\o lner sequence
$(\Phi_n)$ of $H_d$,
\begin{equation}\label{eq:recursion}
\tn{f}_\fr^{2^d}=\bigl\|\E(F\mid\cI_d)\bigr\|_{L^2(\mu^{[d-1]})}^2
=\lim_{n\to\infty}\E_{h\in\Phi_n}\tn{(f\circ h)\,\ov f}_{H_1,\dots,H_{d-1}}^{2^{d-1}} .
\end{equation}
As $\|\E(F\mid\cI_d)\|_2\ge|\int F\,d\mu^{[d-1]}|=\tn{f}_{H_1,\dots,H_{d-1}}^{2^{d-1}}$, it follows that
$\tn{f}_{H_1,\dots,H_{d-1}}\le\tn{f}_\fr$.
\item[(C3)] (Box factors.) There is a unique factor $Z_\fr(X)$ of $X$ such that, for
$f\in L^\infty(\mu)$, $\tn{f}_\fr=0$ if and only if $\E(f\mid Z_\fr(X))=0$. It does not depend on the
order of the $H_i$; $Z_B(X)\subseteq Z_{B'}(X)$ for $B\subseteq B'$; and $Z_{\{i\}}(X)=\cI(H_i)$. For
bounded $f_\eps$, $\eps\ne0$, the \emph{dual function} $x\mapsto\E\bigl(\prod_{\eps\ne0}f_\eps(x_\eps)\bigm|x_0=x\bigr)$,
the conditional expectation on $(X^{[d]},\mu^{[d]})$ given the coordinate $x_0$, is
$Z_\fr(X)$-measurable, and the dual functions span a dense subspace of $L^2(Z_\fr(X))$.
\item[(C4)] (Factors.) If $W$ is a factor of $X$, with factor map $\pi$, then $\mu^{[d]}_\fr(W)$ is
the image of $\mu^{[d]}_\fr(X)$ under $\pi^{[d]}$, $\tn{f\circ\pi}_\fr=\tn{f}_\fr$ for $f\in L^\infty(W)$, and
$Z_\fr(W)=W\wedge Z_\fr(X)$.
\item[(C5)] (Relative independence over a box factor.) If $W$ is a factor of $X$ with
$W\supseteq Z_\fr(X)$, and $\mu=\int\mu_w\,d\nu(w)$ is the disintegration over $W$, then
$\mu^{[d]}_\fr(X)=\int\bigotimes_\eps\mu_{w_\eps}\,d\mu^{[d]}_\fr(W)(\bw)$.
\item[(C6)] (Side maps and reflections.) The side maps and the reflections
$(x_\eps)_\eps\mapsto(x_{\eps+e_i})_\eps$, where $\eps+e_i$ is $\eps$ with the digit $i$ changed, preserve
$\mu^{[d]}$. If $F\in L^2(\mu^{[d]})$ is invariant under all side maps, then $F(\bx)=f(x_0)$ for a
function $f$ which is invariant under $H_1+\dots+H_d$. In particular, if $H_1+\dots+H_d$ acts
ergodically on $X$, then the group generated by the side maps acts ergodically on
$(X^{[d]},\mu^{[d]})$.
\item[(C7)] (Determinacy.) A function $f\in L^\infty(\mu)$ is $Z_\fr(X)$-measurable if and only if
there is a bounded measurable function $F$ of $(x_\eps)_{\eps\ne0}$ with
$f(x_0)=F\bigl((x_\eps)_{\eps\ne0}\bigr)$ for $\mu^{[d]}$-almost every $\bx$; and if and only if the
function $\bx'\mapsto f(x'_0)$ on $(X^{[d-1]},\mu^{[d-1]})$ is measurable with respect to
$\sigma(x'_{\eps'}:\eps'\ne0)\vee\cI_d$, modulo null sets.
\end{itemize}

\emph{References for \textup{(C1)--(C7)}.} For $H_1=\dots=H_d=\Gamma=\Z$ these facts are due to
Host and Kra \cite[\S\S3, 4]{HK05}, and for commuting transformations to Host \cite[\S2]{Ho09}.
For subgroups of a countable abelian group, which need not act ergodically, Tao and Ziegler define
the cubic measure by the identity (28) of \cite[Definition~3.1]{TZ16}, which expresses
$\int\bigotimes_\eps\cj^{|\eps|}f_\eps\,d\mu^{[d]}_\fr$ as the joint limit of the cubic averages
along finite multisets in $H_1,\dots,H_d$; the limit exists by \cite[Theorem~2.1]{TZ16}. As
remarked there, the inductive construction of Definition~\ref{def:cubes} gives this measure. This
follows by induction on $d$ from the mean ergodic theorem and the argument of
\cite[Remark~1.14]{TZ16}, which compares averages along F\o lner sequences with limits along
multisets; for commuting transformations, the corresponding formula with iterated limits is
\cite[Lemma~1]{Ho09}. As the joint limit is symmetric in $H_1,\dots,H_d$, this gives the symmetry
in (C1) \cite[\S3]{TZ16}, and the statements on faces follow from the symmetry and
Definition~\ref{def:cubes}. The Cauchy--Schwarz--Gowers inequality follows from
Definition~\ref{def:cubes} and (C1) by applying the Cauchy--Schwarz inequality once for each digit.
The seminorm property follows from this inequality by
expanding $\tn{f+g}_\fr^{2^d}$, and the rest of (C2) follows from Definition~\ref{def:cubes} and the
mean ergodic theorem. In (C3), the existence of $Z_\fr(X)$ and the statement on dual functions are
\cite[Theorem~2.4]{TZ16}; the other statements follow from (C1), from the
monotonicity in (C2), and from $\tn{f}_{H_i}=\|\E(f\mid\cI(H_i))\|_2$. In (C4), the first two
statements follow by induction on $j$ in Definition~\ref{def:cubes}, since by the mean ergodic
theorem the conditional expectations on the $\sigma$-algebras $\cI_j$ commute with the composition
with $\pi^{[j-1]}$; and $Z_\fr(W)=W\wedge Z_\fr(X)$ is \cite[Corollary~2.5]{TZ16}. (C5)
follows from (C2)--(C4), by writing $f_\eps=\E(f_\eps\mid W)+f'_\eps$, where $\tn{f'_\eps}_\fr=0$
by (C3), and expanding. For commuting transformations, the invariance under the side maps and the
reflections is \cite[\S2.2]{Ho09}, and by \cite[Corollary~1]{Ho09} the functions which are
invariant under the side maps with $a=1$ (the maps $T_i^\Delta T_i^{*-1}$ of \cite{Ho09}) are
functions of $x_0$; the proofs apply to frames, using (C1). If $F$ is invariant under all side
maps, then $F(\bx)=f(x_0)$, and the side maps with $a=0$, which act at the vertex $0$, show that
$f$ is invariant under $H_1+\dots+H_d$. This gives (C6). The first characterisation in (C7) is the
definition of the box factor in \cite[\S2.6]{Ho09}, where it is
shown to have the property of (C3) \cite[Lemma~4]{Ho09}; the proof uses
(C2) and (C6), and applies to frames. The second follows from the first, since on
$X^{[d]}=X^{[d-1]}\times X^{[d-1]}$ an $\cI_d$-measurable function of $\bx'$ coincides almost
everywhere with the same function of $\bx''$, and
$\E\bigl(a(\bx')\,b(\bx'')\bigm|\bx'\bigr)=a(\bx')\,\E(b\mid\cI_d)(\bx')$ for bounded $a$ and~$b$.

An automorphism of the $\Gamma$-system $X$, that is, an invertible measure preserving map
$\tau$ of $X$ which commutes with the action, preserves the cubic measures (by induction on
Definition~\ref{def:cubes} and \eqref{eq:relprod}: $\tau^\Delta$ commutes with $H_j^\Delta$), hence
the seminorms and the box factors: $f\mapsto f\circ\tau$ maps $L^2(Z_B(X))$ onto itself for every
$B\subseteq[d]$.

\subsection{Compact extensions}\label{ssec:compact}
Let $\cZ$ be a factor of $X$, with disintegration $\mu=\int\mu_z\,dz$, and $H\le\Gamma$. A
\emph{finite-rank $H$-invariant module over $\cZ$} is a closed subspace $\cH\subseteq L^2(\mu)$
which is invariant under multiplication by $L^\infty(\cZ)$ and under $f\mapsto f\circ h$, $h\in H$,
and whose fibres $\cH_z\subseteq L^2(\mu_z)$ satisfy $\operatorname{ess\,sup}_z\dim\cH_z<\infty$. The
closed linear span of all such modules is $L^2$ of a factor $\Isom_H(X|\cZ)\supseteq\cZ$, the
\emph{maximal compact} (or \emph{isometric}) \emph{extension of $\cZ$ in $X$ relative to $H$}. We
say that $X\to\cZ$ is \emph{$H$-compact} if $\Isom_H(X|\cZ)=X$. This is the relative notion of
discrete spectrum of Furstenberg and Zimmer \cite{Fu77,Zi76a,Zi76b}, in the form relative to a
subgroup, which need not act ergodically, of Furstenberg and Katznelson \cite{FK78}; see
Theorem~\ref{thm:FZ} for its description by invariant kernels. We use the following facts.
(K3)--(K5) are proved in Appendix~\ref{app:compact}, and references for (K1) and (K2) follow the
list.
\begin{itemize}[leftmargin=3.4em]
\item[(K1)] $\cI(H)\vee\cZ\subseteq\Isom_H(X|\cZ)$. If $\Psi\colon X\to S^1$ is such that $\Delta_h\Psi$
is $\cZ$-measurable for every $h\in H$, then $\Psi$ is measurable with respect to
$\Isom_H(X|\cZ)$. If $W\subseteq Z$ are factors of $X$, then $\Isom_H(Z|W)=Z\wedge\Isom_H(X|W)$. In
particular $Z\to W$ is $H$-compact if $Z\subseteq\Isom_H(X|W)$.
\item[(K2)] (Mackey--Zimmer \cite{Ma66}, \cite[Theorem~4.3]{Zi76a}; see also \cite{Zi76b},
\cite[\S\S5, 7]{FW96} and \cite{JT22}.) Let $\Gamma$ act ergodically on $X$ and let $W$ be
a factor such that $X\to W$ is $\Gamma$-compact. Then there are a compact metrizable group $K$,
a closed subgroup $K_0\le K$ and a cocycle $\sigma\colon\Gamma\times W\to K$ such that
$\Zt:=W\times_\sigma K$, with the action $\gamma(w,k)=(\gamma w,\sigma(\gamma;w)k)$ and the measure
$\nu_W\otimes m_K$, is ergodic, and $X\cong W\times_\sigma K/K_0=\Zt/K_0$ as extensions of $W$. Here
$\Zt/L$ denotes the factor of the functions which are invariant under the right translations
$(w,k)\mapsto(w,kl)$, $l\in L$. One can choose $K_0$ core-free, that is, containing no non-trivial
normal subgroup of $K$. If $\Zt=W\times_\sigma K$ is ergodic, then every factor of $\Zt$ which
contains $W$ is of the form $\Zt/L$ for a closed subgroup $L\le K$, and $L\mapsto\Zt/L$ is
injective.
\item[(K3)] (The Hilbert--Schmidt argument.) \textup{(a)} For $f\in L^\infty(\mu)$ and a F\o lner
sequence $(\Phi_n)$ of $H$: $\E(f\mid\Isom_H(X|\cZ))=0$ if and only if
$\lim_n\E_{h\in\Phi_n}\|\E((f\circ h)\ov f\mid\cZ)\|_2^2=0$. \textup{(b)} Let $W_1\to\cZ\leftarrow W_2$ be
factor maps of $H$-systems. Every $H$-invariant function $F\in L^2(W_1\times_\cZ W_2)$ is
measurable with respect to the $\sigma$-algebra generated by the $\Isom_H(W_1|\cZ)$-measurable
functions of $w_1$ and by all measurable functions of $w_2$.
\item[(K4)] (Sums of subgroups; cf.\ \cite[Proposition~2.3]{FK78}.) If $X\to\cZ$ is $H_1$-compact
and $H_2$-compact for subgroups $H_1,H_2\le\Gamma$, then it is $(H_1+H_2)$-compact.
\item[(K5)] (The box factor of two subgroups; cf.\ \cite[\S4.3]{Ho09}.) For $H,H'\le\Gamma$,
$Z_{H,H'}(X)=\Isom_{H'}(X|\cI(H))=\Isom_H(X|\cI(H'))$.
\end{itemize}

(K1) follows from the definitions. If $g\in L^\infty(\mu)$ satisfies $g\circ h\in L^\infty(\cZ)\,g$
for every $h\in H$, for instance if $g$ is $H$-invariant, or if $|g|=1$ and every $\Delta_hg$ is
$\cZ$-measurable, then the closure of $L^\infty(\cZ)\,g$ is an $H$-invariant module of rank at most
one. This gives the first two statements. For the third, the finite-rank $H$-invariant modules
over $W$ in $L^2(Z)$ are such modules in $L^2(X)$; conversely, $\E(\cdot\mid Z)$ commutes with the
multiplications by $L^\infty(W)$ and with the action of $H$, and acts on the fibres over $W$ by
orthogonal projections, so that it maps every such module in $L^2(X)$ into such a module in
$L^2(Z)$, and it fixes $L^2(Z\wedge\Isom_H(X|W))$. In (K2), $L^2(X)$ is the closed linear span of
the finite-rank $\Gamma$-invariant modules over $W$. By Zorn's lemma there is a maximal family of
mutually orthogonal non-zero such modules. It spans $L^2(X)$, since the closure of the projection
of such a module to the orthogonal complement of the family is again one; and the dimension of
the fibres of each of them is a $\Gamma$-invariant function on the ergodic system $W$, hence
constant. Thus $X$ has relatively discrete spectrum over $W$ in the sense of Zimmer \cite{Zi76a},
and the Mackey--Zimmer theorem applies. If $N$ is the largest normal subgroup of $K$ contained in
$K_0$, one may replace $K$, $K_0$ and $\sigma$ by $K/N$, $K_0/N$ and $\sigma\bmod N$; hence $K_0$ can
be chosen core-free. The description of the factors of $\Zt$ which contain $W$ is
\cite[Lemma~7.3]{FW96}, and the injectivity of $L\mapsto\Zt/L$ follows by testing with the
functions $(w,k)\mapsto\phi(k)$, $\phi\in C(K/L)$.

\emph{Quasirandom systems.} By (K1) and (K5), $X$ is $(H,H')$-QR (\S\ref{ssec:intro-partI}) if
and only if every finite-rank $H'$-invariant module over $\cI(H)$ lies in
$L^2(\cI(H)\vee\cI(H'))$. A module generated, as a closed $L^\infty(\cI(H))$-module, by
$H'$-invariant functions does. Conversely, if $H+H'$ acts ergodically, every finite-rank
$H'$-invariant module $\cH$ over $\cI(H)$ in $L^2(\cI(H)\vee\cI(H'))$ is of this form. Indeed, $\cI(H)$
and $\cI(H')$ are independent (Lemma~\ref{lem:relind}), so that
$L^2(\cI(H)\vee\cI(H'))=L^2(\cI(H))\otimes L^2(\cI(H'))$, and the fibres $\cH_y$ at the points $y$ of
the factor $\cI(H)$ are subspaces of $L^2(\cI(H'))$. They satisfy $\cH_{hy}=\cH_y$ for $h\in H'$, as $H'$ acts trivially on $\cI(H')$.
Since $H'$ acts ergodically on $\cI(H)$, they are almost all equal to one finite-dimensional space
of $H'$-invariant functions, which generates $\cH$. Thus, if $H+H'$ acts ergodically, $X$ is
$(H,H')$-QR if and only if every finite-rank $H'$-invariant module over $\cI(H)$ is generated by
$H'$-invariant functions. In other words, relative to $\cI(H)$, the action of $H'$ has no non-trivial
finite-dimensional representations. This is a relative form of the quasirandom groups of
Gowers \cite{Go08}, which have no non-trivial representations of small dimension, and of the
minimally almost periodic groups of von Neumann \cite{vN34}, which have no non-trivial
finite-dimensional unitary representations.

\subsection{Two lemmas}
\begin{lemma}[Relative independence]\label{lem:relind}
Let $H\le\Gamma$, let $\cY$ be an $H$-invariant sub-$\sigma$-algebra of $X$, and let $\cA\subseteq\cI(H)$
be a sub-$\sigma$-algebra. Then $\cY$ and $\cA$ are relatively independent over
$\mathcal C:=\cY\wedge\cI(H)$: $\E(fg\mid\mathcal C)=\E(f\mid\mathcal C)\,\E(g\mid\mathcal C)$ for
$f\in L^\infty(\cA)$ and $g\in L^\infty(\cY)$.
\end{lemma}
\begin{proof}
For $g\in L^\infty(\cY)$, $\E(g\mid\cI(H))$ is the $L^2$-limit of F\o lner averages of the
$\cY$-measurable functions $g\circ h$, $h\in H$; so it is $\mathcal C$-measurable, and equal to
$\E(g\mid\mathcal C)$. Hence, for $f\in L^\infty(\cA)$ and $c\in L^\infty(\mathcal C)$,
$\int fgc=\int f\,\E(gc\mid\cI(H))=\int fc\,\E(g\mid\mathcal C)=\int\E(f\mid\mathcal C)\,\E(g\mid\mathcal C)\,c$.
\end{proof}

\begin{lemma}[Invariant functions of products with a trivial factor]\label{lem:meas}
Let a countable abelian group act on $(W,\nu)$, and trivially on $(Z,m)$. Then the invariant
$\sigma$-algebra of $(W\times Z,\nu\otimes m)$ is $\cI_W\otimes\cB_Z$ modulo null sets, where $\cB_Z$
is the Borel $\sigma$-algebra of $Z$.
\end{lemma}
\begin{proof}
By the mean ergodic theorem the projection of
$L^2(\nu\otimes m)=L^2(\nu)\otimes L^2(m)$ onto the invariant functions is $P\otimes1$, where $P$ is the
projection of $L^2(\nu)$ onto $L^2(\cI_W)$. Its range is $L^2(\cI_W\otimes\cB_Z)$.
\end{proof}
\section{Exact functions and exact cocycles}\label{sec:one}
We call the elements of $P_\fr(X)$ the \emph{exact functions} of the frame $\fr$ (\S\ref{sec:intro}).
For the empty frame ($d=0$), $P_\emptyset(X)=\{1\}$. This case occurs at the start of the inductions below, and in
Lemma~\ref{lem:exact} for $d=1$. The first lemma shows that the exact functions are the
functions of modulus at most one and of seminorm one.

\begin{lemma}[Functions of seminorm one]\label{lem:one}
Let $d\ge1$, and let $\Psi\colon X\to\C$ be measurable with $|\Psi|\le1$. The following are equivalent:
\begin{enumerate}[label=\textup{(\roman*)}]
\item $\tn{\Psi}_\fr=1$;
\item $|\Psi|=1$ almost everywhere, and $\prod_{\eps\in\{0,1\}^d}\cj^{|\eps|}\Psi(x_\eps)=1$ for
$\mu^{[d]}_\fr$-almost every $\bx$;
\item $\Psi\in P_\fr(X)$, that is, $|\Psi|=1$ and $\Delta_{h_1}\cdots\Delta_{h_d}\Psi=1$ almost everywhere,
for all $h_i\in H_i$.
\end{enumerate}
If they hold, then $\Psi$ is measurable with respect to $Z_\fr(X)$. Moreover $P_\fr(X)$ is a
group under multiplication, closed under conjugation, and $P_{\fr\sm i}(X)\subseteq P_\fr(X)$.
Statements \textup{(ii)} and \textup{(iii)} are equivalent also for $d=0$, where both say that
$\Psi=1$. Statement \textup{(i)} is not considered for $d=0$, since for the empty frame the
integral of Definition~\ref{def:cubes} is $\int\Psi\,d\mu$, which is not a seminorm.
\end{lemma}
\begin{proof}
(i)$\Leftrightarrow$(ii). $\tn{\Psi}_\fr^{2^d}$ is the integral of $\prod_\eps \cj^{|\eps|}\Psi(x_\eps)$,
whose modulus is at most $1$. Hence the integral is $1$ if and only if the integrand is $1$ almost
everywhere, and then $|\Psi(x_0)|=1$ almost everywhere, the marginal of $\mu^{[d]}_\fr$ at the
vertex $0$ being $\mu$.

(ii)$\Rightarrow$(iii), by induction on $d$; for $d=0$ both statements say that $\Psi=1$. Let
$d\ge1$ and $h\in H_d$. The side map $\mathrm{id}\times h^\Delta$ of $X^{[d]}=X^{[d-1]}\times X^{[d-1]}$
preserves $\mu^{[d]}_\fr$ by (C6). Hence the product in (ii) equals $1$ also at the point
$(\bx',h^\Delta\bx'')$, for almost every $\bx=(\bx',\bx'')$. Dividing, and using $|\Psi|=1$, we get
$\prod_{\eps'\in\{0,1\}^{d-1}}\cj^{|\eps'|}(\Delta_h\Psi)(x''_{\eps'})=1$ almost everywhere. As the law of
$\bx''$ is $\mu^{[d-1]}$ (Definition~\ref{def:cubes}: $\mu^{[d]}$ is a relatively independent
self-joining of $\mu^{[d-1]}$), the function $\Delta_h\Psi$ satisfies (ii) for the frame
$(H_1,\dots,H_{d-1})$. By the induction hypothesis $\Delta_{h_1}\cdots\Delta_{h_{d-1}}\Delta_h\Psi=1$ for
all $h_i\in H_i$.

(iii)$\Rightarrow$(i), by induction on $d\ge1$. For $d=1$, $\Psi$ is $H_1$-invariant and
$\tn{\Psi}_{H_1}=\|\E(\Psi\mid\cI(H_1))\|_2=1$ by (C2). For $d\ge2$ and $h\in H_d$ the function
$\Delta_h\Psi$ lies in $P_{H_1,\dots,H_{d-1}}(X)$, so $\tn{\Delta_h\Psi}_{H_1,\dots,H_{d-1}}=1$ by the
induction hypothesis, and \eqref{eq:recursion} gives $\tn{\Psi}_\fr=1$.

By (ii), $\Psi(x_0)=\prod_{\eps\ne0}\cj^{|\eps|+1}\Psi(x_\eps)$ almost everywhere. Hence $\Psi(x_0)$ is
measurable with respect to $\sigma(x_\eps:\eps\ne0)$, and $\Psi\in L^2(Z_\fr(X))$ by (C7). The last
assertions are clear from (iii), since the operators $\Delta_h$ are multiplicative and commute.
\end{proof}
For $H_1=\dots=H_d$, the corresponding statement for phase polynomials is in \cite{BTZ10}.

Recall from \S\ref{sec:intro} the cube $C_i(W)$, the cocycle $\square_i\sigma$ of \eqref{eq:box} and
the notion of an exact cocycle.

\begin{lemma}[Exact cocycles]\label{lem:exact}
Let $W$ be a $\Gamma$-system, $\sigma\colon\Gamma\times W\to\T$ a cocycle, $\widetilde W:=W\times_\sigma\T$
with fibre coordinate $u$, and $i\in[d]$. The following are equivalent:
\textup{(a)} $\square_i\sigma=0$; \textup{(b)} $e(\sigma(h;\cdot))\in P_{\fr\sm i}(W)$ for every
$h\in H_i$; \textup{(c)} $e(u)\in P_\fr(\widetilde W)$. In particular, if $\square_i\sigma=0$ for one
$i\in[d]$, then $\sigma$ is exact. An exact cocycle is of type $\fr$, and the sum of an exact
cocycle and of a coboundary is of type $\fr$.
\end{lemma}
\begin{proof}
(a) says that $\prod_\eps \cj^{|\eps|}e(\sigma(h;w_\eps))=1$ almost everywhere on $C_i(W)$, for every
$h\in H_i$. By Lemma~\ref{lem:one} for the frame $\fr\sm i$, this is (b). The function $F:=e(u)$
satisfies $\Delta_\gamma F=e(\sigma(\gamma;\cdot))$. As the operators $\Delta_\gamma$ commute,
$F\in P_\fr(\widetilde W)$ if and only if $\Delta_hF\in P_{\fr\sm i}(\widetilde W)$ for all $h\in H_i$,
and a function on $W$ lies in $P_{\fr\sm i}(\widetilde W)$ if and only if it lies in
$P_{\fr\sm i}(W)$. Thus (b)$\Leftrightarrow$(c), and (c) does not depend on $i$. Finally, for a
measurable $n\colon W\to\T$, $\square_i(\partial n)$ is the coboundary of
$\bw\mapsto\sum_\eps(-1)^{|\eps|}n(w_\eps)$ on $C_i(W)$.
\end{proof}
\section{The box factor is a compact extension of the join}\label{sec:compact}

The first step towards Theorem~A holds without ergodicity. For an invariant sub-$\sigma$-algebra $\cZ$ and a subgroup $H$,
$\Isom_H(X|\cZ)$ denotes the maximal compact (isometric) extension of $\cZ$ in $X$ relative to the
action of $H$ (\S\ref{ssec:compact}), and $W=W_\fr(X)$ is the join \eqref{eq:intro-W} of the box
factors of the subframes $\fr\sm i$.

\begin{theorem}[Compact extension]\label{thm:compact}
Let $\Gamma$ be a countable abelian group acting on $(X,\mu)$, let $\fr=(H_1,\dots,H_d)$,
$d\ge2$, be a frame, let $W$ be as in \eqref{eq:intro-W}, and assume that $\Gamma=H_1+\dots+H_d$; part
\textup{(i)} holds without this assumption.
\begin{enumerate}[label=\textup{(\roman*)}]
\item $Z_\fr(X)\subseteq\Isom_{H_i}\bigl(X\,|\,Z_{\fr\sm i}(X)\bigr)$ for every $i\in[d]$.
\item $W\subseteq Z_\fr(X)$, and $Z_\fr(X)$ is a compact extension of $W$ relative to the action of
$\Gamma$.
\item If $\Gamma$ acts ergodically on $X$, then
$Z_\fr(X)\cong W\times_\sigma K/K_0$ over $W$, where $K$ is a compact metrizable group, $K_0\le K$
is a closed subgroup which contains no non-trivial normal subgroup of $K$,
$\sigma\colon\Gamma\times W\to K$ is a cocycle, and $W\times_\sigma K$ is ergodic.
\end{enumerate}
\end{theorem}
The proof is standard, and its sources are described in \S\ref{ssec:ideas}.

\begin{lemma}[Compactness of the last step]\label{lem:compact}
Let $d\ge2$, $i\in[d]$, and let $W'$ be a factor of $X$ with $W'\supseteq Z_{\fr\sm i}(X)$. If
$f\in L^\infty(\mu)$ and $\E\bigl(f\mid\Isom_{H_i}(X|W')\bigr)=0$, then $\tn{f}_\fr=0$. Consequently
\[ Z_\fr(X)\subseteq\Isom_{H_i}\bigl(X\,|\,W'\bigr). \]
\end{lemma}
\begin{proof}
By (C1) and (C3) we may assume $i=d$. Put $\fr':=\fr\sm d$, $m:=d-1$ and $Z':=Z_{\fr'}(X)$. For
$g\in L^\infty(\mu)$ let $\mathcal Dg$ be the dual function of the family $(\cj^{|\eps|}g)_{\eps\ne0}$ for the
frame $\fr'$, so that $\tn{g}_{\fr'}^{2^m}=\int g\,\mathcal Dg\,d\mu$. By (C3), $\mathcal Dg$ is
$Z'$-measurable, and $|\mathcal Dg|\le\|g\|_\infty^{2^m-1}$. Hence
\[ \tn{g}_{\fr'}^{2^m}=\int\E(g\mid Z')\,\mathcal Dg\,d\mu\le\|\E(g\mid Z')\|_2\,\|g\|_\infty^{2^m-1}
\le\|\E(g\mid W')\|_2\,\|g\|_\infty^{2^m-1}, \]
because $Z'\subseteq W'$. We apply this to $g=(f\circ h)\ov f$, $h\in H_d$. By \eqref{eq:recursion} and
the Cauchy--Schwarz inequality, for a F\o lner sequence $(\Phi_n)$ of $H_d$,
\[ \tn{f}_\fr^{2^d}=\lim_n\E_{h\in\Phi_n}\tn{(f\circ h)\ov f}_{\fr'}^{2^m}
\le\|f\|_\infty^{2^d-2}\,\limsup_n\Bigl(\E_{h\in\Phi_n}\bigl\|\E\bigl((f\circ h)\ov f\bigm|W'\bigr)\bigr\|_2^2\Bigr)^{1/2}, \]
and the right side is $0$ by (K3)(a) if $\E(f\mid\Isom_{H_d}(X|W'))=0$. This proves the first
assertion. For $f\in L^\infty(\mu)$ the function $f':=f-\E(f\mid\Isom_{H_d}(X|W'))$ is bounded and
satisfies the hypothesis, so $\tn{f'}_\fr=0$ and $\E(f'\mid Z_\fr(X))=0$, by (C3). These functions
$f'$ are dense in the orthogonal complement of $L^2(\Isom_{H_d}(X|W'))$. Hence this complement is
orthogonal to $L^2(Z_\fr(X))$.
\end{proof}
The proof follows the scheme of \cite[Lemma~6.2]{HK05} and \cite[Proposition~3.5]{TZ16}: a
function which is relatively weakly mixing over a factor containing the box factor of one
order less has vanishing seminorm.

\begin{proof}[Proof of Theorem~\ref{thm:compact}]
(i) is Lemma~\ref{lem:compact} for $W'=Z_{\fr\sm i}(X)$. (ii) Let $Z:=Z_\fr(X)$. By (C3),
$Z_{\fr\sm i}(X)\subseteq Z$ for every $i$, so $W\subseteq Z$. By Lemma~\ref{lem:compact} for $W'=W$,
$Z\subseteq\Isom_{H_i}(X|W)$ for every $i\in[d]$. Hence $Z\to W$ is $H_i$-compact by (K1), and
$(H_1+\dots+H_d)$-compact by (K4) and induction. (iii) If $\Gamma=H_1+\dots+H_d$ acts ergodically on
$X$, then $Z$ and $W$ are ergodic $\Gamma$-systems and $Z\to W$ is $\Gamma$-compact. Hence (K2)
applies.
\end{proof}
\section{The cover, and fibre rotations on faces}\label{sec:faces}

This section and the next two contain the proof that the box factor is an abelian extension
of $W$ (Theorem~A(i)). We begin with two statements about cubic measures which hold for every
$\Gamma$-system.

\begin{lemma}[Single vertex; cf.\ {\cite[Proposition~3.6]{TZ16}}]\label{lem:vertex}
Let $\psi$ be an invertible measure preserving map of $X$ such that $\psi^{(\{\eps_0\})}$ preserves
$\mu^{[d]}_\fr$ for some vertex $\eps_0\in\{0,1\}^d$. Then $f\circ\psi=f$ for every
$f\in L^2(Z_\fr(X))$.
\end{lemma}
\begin{proof}
Conjugating with reflections, which preserve $\mu^{[d]}_\fr$ by (C6), we may take $\eps_0=0$. For
bounded $f_\eps$, $\eps\ne0$, let $\mathcal D(x):=\E\bigl(\prod_{\eps\ne0}f_\eps(x_\eps)\mid x_0=x\bigr)$. For
$f\in L^\infty(\mu)$ the invariance of $\mu^{[d]}_\fr$ under $\psi^{(\{0\})}$ gives
$\int(f\circ\psi)\,\mathcal D\,d\mu=\int f(\psi x_0)\prod_{\eps\ne0}f_\eps(x_\eps)\,d\mu^{[d]}_\fr=\int f\,\mathcal D\,d\mu$,
so $\mathcal D\circ\psi^{-1}=\mathcal D$. Moreover, the functions $\mathcal D$ span a dense subspace of
$L^2(Z_\fr(X))$ by (C3).
\end{proof}

For $B\subseteq[d]$ and $q\in\{0,1\}^B$ let
\[ F_{B,q}:=\{\eps\in\{0,1\}^d:\ \eps_i=q_i\ \text{for }i\in B\}, \]
the face through $q$ which is spanned by the directions outside $B$. For $|B|=d-1$ it is an
edge, for $|B|=1$ a facet, and for $B=\emptyset$ it is the whole cube. In (C1) this is the face
$\{\eps:\eps|_B=q\}$, with $B^c$ in place of $B$. Thus the image of $\mu^{[d]}_\fr$ under the
projection to its vertices is $\mu^{[B^c]}$.

\begin{lemma}[Faces]\label{lem:faces}
Let $B\subseteq[d]$ and $q\in\{0,1\}^B$, and let $\tau$ be an automorphism of the $\Gamma$-system
$X$ which fixes every $Z_B(X)$-measurable function \textup{(}no condition if
$B=\emptyset$\textup{)}. Then $\tau^{(F_{B,q})}$ preserves $\mu^{[d]}_\fr$.
\end{lemma}
\begin{proof}
\emph{Step 1: $\Psi_0:=\tau^{(\{q\})}$ preserves $\mu^{[B]}$.} For $B=\emptyset$ this says that $\tau$
preserves $\mu$. Let $B\ne\emptyset$. For $F\in L^\infty(\mu)$ and $G\in L^\infty(Z_B(X))$
we have $\int(F\circ\tau)\,G\,d\mu=\int(F\circ\tau)(G\circ\tau)\,d\mu=\int FG\,d\mu$. Hence
$\E(F\circ\tau-F\mid Z_B(X))=0$, and $\tn{F\circ\tau-F}_{\fr_B}=0$ by (C3). Let $f_\eps\in L^\infty(\mu)$,
$\eps\in\{0,1\}^B$. By (C2), the integral against $\mu^{[B]}$ of a tensor product which has the
factor $f_q\circ\tau-f_q$ at the vertex $q$ vanishes. Hence the tensor products
$\bigotimes_\eps f_\eps$ and $(\bigotimes_\eps f_\eps)\circ\Psi_0$, which differ only in this factor, have
the same integral. As the tensor products determine probability measures on $X^{[B]}$, $\Psi_0$
preserves $\mu^{[B]}$.

\emph{Step 2: doubling.} Enumerate $B^c=\{j_1,\dots,j_r\}$, let
$B_s:=B\cup\{j_1,\dots,j_s\}$ and $\Psi_s:=\Psi_{s-1}\times\Psi_{s-1}$ on
$X^{[B_s]}=X^{[B_{s-1}]}\times X^{[B_{s-1}]}$. Each $\Psi_s$ commutes with the diagonal action of
$\Gamma$, because $\tau$ does. If $\Psi_{s-1}$ preserves $\mu^{[B_{s-1}]}$, then it preserves the
$\sigma$-algebra of the $H_{j_s}^\Delta$-invariant sets, and $\Psi_s$ preserves $\mu^{[B_s]}$ by (C1)
and \eqref{eq:relprod}. Finally $\Psi_r$ applies $\tau$ at the vertices $\eps$ with $\eps|_B=q$ and
the identity at the others: $\Psi_r=\tau^{(F_{B,q})}$, and $\mu^{[B_r]}=\mu^{[d]}_\fr$.
\end{proof}

For $|B|=d-1$, this lemma replaces the hypothesis on the lower factors in
\cite[Proposition~3.6]{TZ16}. For a single transformation, it says that fibre rotations over
the factor of order $d-2$, applied at the vertices of an edge, preserve the cube measure
\cite[\S6]{HK05}. The cases $|B|<d-1$ are new. For a facet, $B=\{i\}$, the hypothesis says that
$\tau$ fixes the $H_i$-invariant functions.

\subsection{The cover}
\emph{From now on until the end of \S\ref{sec:group} we assume:} $\Gamma$ acts ergodically on $X$,
$d\ge2$, and $H_1+\dots+H_d=\Gamma$. These hypotheses follow from those of Theorem~A,
since every member of the quasirandom closure is a sum of members of $\fr$
(\S\ref{ssec:intro-partI}). Quasirandomness is used only in \S\ref{sec:layer}. Let
$Z:=Z_\fr(X)$ and $W:=\bigvee_iZ_{\fr\sm i}(X)$. The statements up to Corollary~\ref{cor:comm} hold
for every $d\ge2$; from Lemma~\ref{lem:group} on we assume $d\ge3$.

\begin{lemma}[The cover]\label{lem:cover}
\begin{enumerate}[label=\textup{(\alph*)}]
\item $Z\cong W\times_\sigma K/K_0$ over $W$, where $K$ is a compact metrizable group, $K_0\le K$ a
closed core-free subgroup, $\sigma\colon\Gamma\times W\to K$ a cocycle, and the \emph{cover}
$\Zt:=W\times_\sigma K$ is ergodic.
\item $Z_{[d]}(Z)=Z$, and $Z_B(Z)\subseteq W$ for every $B\subsetneq[d]$.
\item $Z_{[d]}(\Zt)=\Zt$.
\end{enumerate}
\end{lemma}
\begin{proof}
(a) is Theorem~\ref{thm:compact}(iii), as $H_1+\dots+H_d=\Gamma$. (b) By (C4),
$Z_B(Z)=Z\wedge Z_B(X)$; for $B=[d]$ this is $Z$, and for $B\subsetneq[d]$ it is contained in
$Z_{\fr\sm i}(X)\subseteq W$ for any $i\notin B$, by (C3). (c) By (C4)
and (b), $Z=Z_{[d]}(Z)=Z\wedge Z_{[d]}(\Zt)$. Hence $Z_{[d]}(\Zt)$ is a factor of $\Zt$ which contains
$Z\supseteq W$, and by (K2) it equals $\Zt/L'$ for a closed subgroup $L'\le K$. The right
translations
\[ \tau_k(w,k'):=(w,k'k)\qquad(k\in K) \]
are automorphisms of the $\Gamma$-system $\Zt$, so they map $L^2(Z_{[d]}(\Zt))$ onto itself
(\S\ref{ssec:cubes}). As $f\mapsto f\circ\tau_k$ maps the functions which are invariant under the
right translations by $L'$ onto those which are invariant under the right translations by
$kL'k^{-1}$, the bijectivity in (K2) gives $kL'k^{-1}=L'$. Finally $\Zt/K_0=Z\subseteq\Zt/L'$: the
$Z$-measurable functions are invariant under the right translations by $K_0$ and by $L'$, hence
under those by the closed subgroup $L''$ generated by $K_0$ and $L'$. Thus
$\Zt/K_0\subseteq\Zt/L''\subseteq\Zt/K_0$, and $L''=K_0$ by the injectivity in (K2); that is,
$L'\subseteq K_0$. A normal subgroup of $K$ contained in the core-free subgroup $K_0$ is
trivial, so $L'=\{e\}$.
\end{proof}

The translations $\tau_k$ fix every $W$-measurable function, and $\tau_k\tau_{k'}=\tau_{k'k}$. For
$B\subseteq[d]$ let
\[ K_B:=\bigl\{k\in K:\ f\circ\tau_k=f\ \text{for all }f\in L^\infty(Z_B(\Zt))\bigr\}. \]

\begin{lemma}[The subgroups $K_B$]\label{lem:KB}
\begin{enumerate}[label=\textup{(\alph*)}]
\item $K_B$ is a closed normal subgroup of $K$; $K_\emptyset=K$, $K_{[d]}=\{e\}$, and
$K_{B'}\subseteq K_B$ for $B\subseteq B'$.
\item $\Zt/K_B=W\vee Z_B(\Zt)$.
\item $K_0K_B=K$ for every $B\subsetneq[d]$.
\end{enumerate}
\end{lemma}
\begin{proof}
(a) Each $\tau_k$ maps $L^2(Z_B(\Zt))$ onto itself, and $K_B$ is the kernel of the continuous
unitary representation $k\mapsto(f\mapsto f\circ\tau_k)$ of $K$ on this space.
$K_{[d]}=\{e\}$ by Lemma~\ref{lem:cover}(c), and the monotonicity follows from (C3).

(b) By (K2), $W\vee Z_B(\Zt)=\Zt/L$ for a closed subgroup $L\le K$, and its measurable functions
are the functions invariant under $\tau_l$, $l\in L$. Hence $L\subseteq K_B$. If $k\in K_B$, then
$\tau_k$ fixes the $W$-measurable and the $Z_B(\Zt)$-measurable functions, hence every function
measurable with respect to $W\vee Z_B(\Zt)=\Zt/L$. Hence these functions are invariant under the
closed subgroup $L'$ generated by $L$ and $k$. Thus $\Zt/L=\Zt/L'$, and $k\in L'=L$ by the
bijectivity in (K2).

(c) $K_0K_B$ is a closed subgroup, as $K_B$ is
normal. Let $f\in L^\infty(\Zt/K_0K_B)$ with $\E(f\mid W)=0$, let $F_0\in L^\infty(W)$, and
$F:=\E(f\ov{F_0}\mid Z_B(\Zt))$. For $k\in K_0$, $\tau_k$ preserves $Z_B(\Zt)$ and fixes
$f\ov{F_0}$, so $F\circ\tau_k=F$. Thus $F$ is measurable with respect to $\Zt/K_0=Z$, hence with
respect to $Z\wedge Z_B(\Zt)=Z_B(Z)\subseteq W$, by (C4) and Lemma~\ref{lem:cover}(b). Then
$\|F\|_2^2=\langle f\ov{F_0},F\rangle=\langle f,F_0F\rangle=\langle\E(f\mid W),F_0F\rangle=0$. Thus $f$ is orthogonal to
all products $F_0F'$ with $F_0\in L^\infty(W)$ and $F'\in L^\infty(Z_B(\Zt))$, which span a dense subspace
of $L^2(W\vee Z_B(\Zt))=L^2(\Zt/K_B)\ni f$, by (b). Hence $f=0$, $\Zt/K_0K_B=W=\Zt/K$, and
$K_0K_B=K$.
\end{proof}

\begin{corollary}\label{cor:comm}
For every $B\subseteq[d]$, the subgroups $K_B$ and $K_{B^c}$ commute elementwise.
\end{corollary}
\begin{proof}
The faces $F:=F_{B,0}$ and $F':=F_{B^c,0}$ meet in the single vertex $0$. Let $k\in K_B$ and
$k'\in K_{B^c}$. By the definition of these groups, Lemma~\ref{lem:faces} applies to the system
$\Zt$ and to $\tau_k$, $\tau_{k^{-1}}$ on $F$ and $\tau_{k'}$, $\tau_{k'^{-1}}$ on $F'$. Hence the map
$\tau_{k'^{-1}}^{(F')}\tau_{k^{-1}}^{(F)}\tau_{k'}^{(F')}\tau_{k}^{(F)}$ preserves $\mu^{[d]}_\fr(\Zt)$. It is the
identity at every vertex other than $0$, and at $0$ it is
$\tau_{k'^{-1}}\tau_{k^{-1}}\tau_{k'}\tau_k=\tau_c$ with $c:=kk'k^{-1}k'^{-1}$. By Lemma~\ref{lem:vertex} and
Lemma~\ref{lem:cover}(c), $f\circ\tau_c=f$ for every $f\in L^2(\Zt)$. Hence $c=e$.
\end{proof}

For two edges, that is, for $|B|=|B'|=d-1$ with $B\ne B'$, the same proof shows that $K_B$ and
$K_{B'}$ commute. This is the commutator argument of \cite[Proposition~6.3]{HK05}, in the form of
\cite{Sz09} and \cite[Proposition~3.6]{TZ16}. On its own, it determines $K$ only if the factors
$Z_B(\Zt)$, $|B|=d-1$, of the cover are already known to lie in the base, so that $K_B=K$. The
relations of Corollary~\ref{cor:comm} for complementary faces of all dimensions remove the need
for this hypothesis.

\section{Group theory, and the structure of the cover}\label{sec:group}

\begin{lemma}\label{lem:group}
Let $K$ be a group, $K_0\le K$ a subgroup which contains no non-trivial normal subgroup of
$K$, $d\ge3$, and for every $B\subseteq[d]$ with $\emptyset\ne B\ne[d]$ let $K_B$ be a normal subgroup of
$K$ such that
\begin{enumerate}[label=\textup{(\roman*)}]
\item $K_{B'}\subseteq K_B$ whenever $B\subseteq B'$;
\item $K_0K_B=K$;
\item $K_B$ and $K_{B^c}$ commute elementwise.
\end{enumerate}
Then all the subgroups $K_B$ coincide with one abelian normal subgroup $L$, and
$K=L\rtimes K_0$, that is, $LK_0=K$ and $L\cap K_0=\{e\}$.
\end{lemma}
\begin{proof}
Fix $B$. The subgroup $K_0\cap K_B$ is normalised by $K_0$, since $K_B$ is normal, and it is
centralised by $K_{B^c}$, by (iii). By (ii) for $B^c$, $K=K_0K_{B^c}$. Hence $K_0\cap K_B$ is a normal
subgroup of $K$ contained in $K_0$, hence trivial. Thus every $K_B$ is a normal complement of
$K_0$. If $B\subseteq B'$ and $n\in K_B$, write $n=mk_0$ with $m\in K_{B'}$ and $k_0\in K_0$, by (ii);
then $k_0=m^{-1}n\in K_B\cap K_0=\{e\}$ by (i), so $n\in K_{B'}$, and $K_B=K_{B'}$. Any two proper
non-empty subsets of $[d]$ are joined by a chain of inclusions between proper non-empty
subsets ($B\supseteq\{i\}\subseteq\{i,j\}\supseteq\{j\}\subseteq B'$ for $i\in B$, $j\in B'$. Here $d\ge3$ is
used, so that $\{i,j\}\ne[d]$). Thus all $K_B$ coincide. Finally $L=K_B=K_{B^c}$ is abelian by (iii).
\end{proof}

For $d=2$ the first part of the proof still shows that $K_{\{1\}}$ and $K_{\{2\}}$ are normal
complements of $K_0$ which commute elementwise, but they need not coincide and need not be
abelian: take $K=L\times L$ for a group $L$ with trivial centre, $K_0$ the diagonal,
$K_{\{1\}}=L\times\{e\}$ and $K_{\{2\}}=\{e\}\times L$. This example is realized by a system.
Let $L$ be a compact metrizable group with trivial centre, for instance the symmetric group $S_3$,
let $\theta$ be the shift of $L^\Z$, $(\theta y)_n:=y_{n+1}$, and equip $L^\Z$ with the product of the
Haar measures. Let $\Gamma:=\Z^2$ act on $X:=L^\Z\times L^\Z\times L$ by
\[ T_1(y,y',l):=(\theta y,y',y_0l),\qquad T_2(y,y',l):=(y,\theta y',l\,y'_0), \]
and let $H_i$ be the subgroup generated by $T_i$. The map $(y,l)\mapsto(\psi_n)_{n\in\Z}$, with
$\psi_0:=l$ and $\psi_{n+1}:=y_n\psi_n$, conjugates $(y,l)\mapsto(\theta y,y_0l)$ to the shift of $L^\Z$,
and similarly for $T_2$. Hence $\cI(H_1)$ is generated by the coordinate $y'$, $\cI(H_2)$ by the
coordinate $y$, and $X$ is ergodic. Since $T_2$ acts by isometries on the fibres of
$X\to\cI(H_1)$, (K5) gives $Z_{H_1,H_2}(X)=\Isom_{H_2}(X|\cI(H_1))=X$. Here $W=\cI(H_1)\vee\cI(H_2)$.
Let $\sigma(T_1;y,y'):=(y_0,e)$ and $\sigma(T_2;y,y'):=(e,{y'_0}^{-1})$. Then the map
$(y,y',a,b)\mapsto(y,y',ab^{-1})$ identifies $W\times_\sigma(L\times L)/K_0$ with $X$, where $K_0$ is the
diagonal, and $W\times_\sigma(L\times L)$ is ergodic by the same argument. Thus the cover has
$K=L\times L$, and $K_0$, $K_{\{1\}}$, $K_{\{2\}}$ are the subgroups above. In particular, for two
subgroups the structure group $K$ of the extension $Z_\fr(X)\to W$ need not be abelian.

\begin{corollary}[Structure of the cover]\label{cor:cover}
Let $\Gamma$ act ergodically on $X$, let $d\ge3$ and $H_1+\dots+H_d=\Gamma$, and let
$\Zt=W\times_\sigma K$ and $K_0$ be as in Lemma~\ref{lem:cover}. There is a closed normal abelian
subgroup $L$ of $K$ with $K=L\rtimes K_0$ and $K_B=L$ for every $B$ with $\emptyset\neq B\neq[d]$. In
particular, for every $i\in[d]$,
\[ \Zt/L=W\vee\cI_{\Zt}(H_i). \]
\end{corollary}
\begin{proof}
Lemma~\ref{lem:group} applies by Lemma~\ref{lem:KB}(a),(c) and Corollary~\ref{cor:comm}. The
displayed identity is Lemma~\ref{lem:KB}(b) for $B=\{i\}$, as $Z_{\{i\}}(\Zt)=\cI_{\Zt}(H_i)$.
\end{proof}

Thus, in every ergodic system with $d\ge3$ and $H_1+\dots+H_d=\Gamma$, the box factor
$Z_\fr(X)=\Zt/K_0$ is a factor of the extension $\Zt$ of $\Zt/L$ by the abelian group $L$. Moreover, the
whole lower-order structure of the cover is generated over $W$ by its $H_i$-invariant
functions, for each single $i$.
\section{Quasirandom trees: the abelian extension in Theorem~A}\label{sec:layer}

By Corollary~\ref{cor:cover}, in every ergodic system with $d\ge3$ and $H_1+\dots+H_d=\Gamma$ the
cover $\Zt$ is an extension of $\cM:=\Zt/L$ by the abelian group $L$, and $\cM$ is generated over
$W$ by its $H_i$-invariant functions, for each $i$. To prove Theorem~A(i) it
remains to show that $\cM=W$. This is the only point in the proof where quasirandomness is used.
The basic step is Lemma~\ref{lem:layer}, which says that if $\cM$ is generated over $W$ by its
$D_1$-invariant functions and also by its $D_2$-invariant functions, and $W$ is $(D_1,D_2)$-QR, then
$\cM$ is generated over $W$ by its $(D_1+D_2)$-invariant functions. Applying this step along a
quasirandom tree, we move from the leaves $H_1,\dots,H_d$ to the root $\Gamma$, whose invariant
functions are constant (Proposition~\ref{prop:nolayer}).

\subsection{No invariant layer along a quasirandom tree}
For $B\subseteq[d]$ we write $H_B:=\sum_{i\in B}H_i$, as in \S\ref{ssec:intro-partI}. For a factor
$\cN$ of a $\Gamma$-system and $D\le\Gamma$, $\cI_\cN(D)$ is the $\sigma$-algebra of the
$D$-invariant sets of $\cN$. Note that $\cI_\cN(D)=\cN\wedge\cI_X(D)$ if $\cN$ is a factor of $X$,
and that $\cI_X(D_1)\wedge\cI_X(D_2)=\cI_X(D_1+D_2)$.

\begin{lemma}[Invariant functions of a join with an invariant factor]\label{lem:proj}
Let $(Y,\nu)$ be a $\Gamma$-system and $H\le\Gamma$, let $\cB\subseteq\cI_Y(H)$ be a
sub-$\sigma$-algebra, and let $\cA$ be a sub-$\sigma$-algebra with $h^{-1}\cA=\cA$ \textup{(}modulo
null sets\textup{)} for all $h\in H$. Then every $H$-invariant function $F\in L^2(\cB\vee\cA)$ is
measurable with respect to $\cB\vee\cI_\cA(H)$, where $\cI_\cA(H):=\cA\wedge\cI_Y(H)$.
\end{lemma}

\begin{proof}
Let $P$ be the orthogonal projection of $L^2(\nu)$ onto the $H$-invariant functions, and let
$b\in L^\infty(\cB)$ and $a\in L^\infty(\cA)$. By the mean ergodic theorem, $P(ba)=b\,Pa$, as $b$ is
$H$-invariant, and $Pa$ is an $L^2$-limit of averages of the $\cA$-measurable functions $a\circ h$,
$h\in H$. Thus $Pa$ is measurable with respect to $\cA\wedge\cI_Y(H)=\cI_\cA(H)$, and
$P(ba)\in L^2(\cB\vee\cI_\cA(H))$. As the products $ba$ span a dense subspace of $L^2(\cB\vee\cA)$,
$P$ maps $L^2(\cB\vee\cA)$ into $L^2(\cB\vee\cI_\cA(H))$; and $F=PF$.
\end{proof}

\begin{lemma}[No invariant layer]\label{lem:layer}
Let $\cM$ be a $\Gamma$-system, $W$ a factor of $\cM$, and $D_1,D_2\le\Gamma$. Suppose that
\begin{enumerate}[label=\textup{(\alph*)}]
\item $\cM=W\vee\cI_\cM(D_1)$, and
\item $W$ is $(D_1,D_2)$-QR, that is, $Z_{D_1,D_2}(W)=\cI_W(D_1)\vee\cI_W(D_2)$.
\end{enumerate}
Then
\[ \cI_\cM(D_2)\subseteq\cI_W(D_2)\vee\cI_\cM(D_1+D_2). \]
If moreover $\cM=W\vee\cI_\cM(D_2)$, then $\cM=W\vee\cI_\cM(D_1+D_2)$.
\end{lemma}

Note that no ergodicity is assumed, and that $D_1+D_2$ need not be $\Gamma$. If $D_1+D_2=\Gamma$ and $\cM$ is
ergodic, then $\cI_\cM(D_1+D_2)$ is trivial. In that case the lemma says that $\cI_\cM(D_2)=\cI_W(D_2)$,
and that $\cM=W$ if $\cM=W\vee\cI_\cM(D_1)=W\vee\cI_\cM(D_2)$.

\begin{proof}
Put $\cA:=\cI_\cM(D_1)$ and $\cN_j:=\cI_W(D_j)=W\wedge\cI_\cM(D_j)$ for $j=1,2$. As $\Gamma$ is
abelian, $\cA$ is $\Gamma$-invariant. Moreover, $W\wedge\cA=\cN_1$. By Lemma~\ref{lem:relind}, applied to
the subgroup $D_1$, the $\Gamma$-invariant $\sigma$-algebra $W$ and the $\sigma$-algebra
$\cA\subseteq\cI_\cM(D_1)$, the $\sigma$-algebras $W$ and $\cA$ are relatively independent over
$W\wedge\cI_\cM(D_1)=\cN_1$. As $\cM=W\vee\cA$ by (a), the $\Gamma$-system $\cM$ is the relatively
independent joining $W\times_{\cN_1}\cA$ of the $\Gamma$-systems $W$ and $\cA$ over their common
factor $\cN_1$, with the diagonal action.

Let $F\in L^2(\cM)$ be $D_2$-invariant. By (K3)(b), applied to the group $D_2$ and to the factor
maps $W\to\cN_1\leftarrow\cA$ of $D_2$-systems, $F$ is measurable with respect to the
$\sigma$-algebra generated by $\Isom_{D_2}(W|\cN_1)\subseteq W$ and by $\cA$. By (K5) for the system
$W$ and by (b),
\[ \Isom_{D_2}(W|\cN_1)=\Isom_{D_2}(W|\cI_W(D_1))=Z_{D_1,D_2}(W)=\cN_1\vee\cN_2. \]
As $\cN_1\subseteq\cA$, $F$ is measurable with respect to $\cN_2\vee\cA$.

Now $\cN_2\subseteq\cI_\cM(D_2)$, and $\cA$ is $D_2$-invariant. By Lemma~\ref{lem:proj}, applied to
$Y=\cM$, $H=D_2$, $\cB=\cN_2$ and $\cA$, the function $F$ is measurable with respect to
$\cN_2\vee\cI_\cA(D_2)$, and
$\cI_\cA(D_2)=\cI_\cM(D_1)\wedge\cI_\cM(D_2)=\cI_\cM(D_1+D_2)$. This proves the inclusion. If
$\cM=W\vee\cI_\cM(D_2)$, then
$\cM\subseteq W\vee\cN_2\vee\cI_\cM(D_1+D_2)=W\vee\cI_\cM(D_1+D_2)\subseteq\cM$.
\end{proof}

\begin{lemma}[Quasirandom closures]\label{lem:closure}
Let $\fr=(H_1,\dots,H_d)$ be a frame, $Y$ and $X$ $\Gamma$-systems, and $W=W_\fr(X)$.
\begin{enumerate}[label=\textup{(\alph*)}]
\item Every member of $\cQ_Y(\fr)$ is of the form $H_B$ with $\emptyset\ne B\subseteq[d]$. In particular
$\cQ_Y(\fr)$ is finite, and if $\Gamma\in\cQ_Y(\fr)$, then $H_1+\dots+H_d=\Gamma$.
\end{enumerate}
Suppose now that $d\ge2$, and let $B,B'\subseteq[d]$ be non-empty.
\begin{enumerate}[label=\textup{(\alph*)},resume]
\item $\cI_X(H_B)\subseteq W$, and $\cI_W(H_B)=\cI_X(H_B)$.
\item If $X$ is $(H_B,H_{B'})$-QR, then so is $W$.
\item $\cQ_X(\fr)\subseteq\cQ_W(\fr)$.
\end{enumerate}
\end{lemma}

\begin{proof}
(a) The set $\{H_B:\ \emptyset\ne B\subseteq[d]\}$ has properties (i) and (ii) of
the definition of the quasirandom closure in \S\ref{ssec:intro-partI}, as $H_B+H_{B'}=H_{B\cup B'}$. Hence it contains $\cQ_Y(\fr)$. If
$\Gamma=H_B$, then $\Gamma=H_B\subseteq H_{[d]}\subseteq\Gamma$.

(b) Let $i\in B$ and choose $j\in[d]\sm\{i\}$. By (C3), $\cI_X(H_B)\subseteq\cI_X(H_i)=Z_{\{i\}}(X)
\subseteq Z_{\fr\sm j}(X)\subseteq W$. Hence $\cI_W(H_B)=W\wedge\cI_X(H_B)=\cI_X(H_B)$.

(c) By (C4) for the frame $(H_B,H_{B'})$, the hypothesis and (b),
\begin{align*}
Z_{H_B,H_{B'}}(W)&=W\wedge Z_{H_B,H_{B'}}(X)=W\wedge\bigl(\cI_X(H_B)\vee\cI_X(H_{B'})\bigr)\\
&=\cI_X(H_B)\vee\cI_X(H_{B'})=\cI_W(H_B)\vee\cI_W(H_{B'}).
\end{align*}

(d) By (a), the members of $\cQ_W(\fr)$ are of the form $H_B$. By (c), if $D,D'\in\cQ_W(\fr)$
and $X$ is $(D,D')$-QR, then $W$ is $(D,D')$-QR, so $D+D'\in\cQ_W(\fr)$. Thus
$\cQ_W(\fr)$ has properties (i) and (ii) of the definition of the quasirandom closure in \S\ref{ssec:intro-partI} relative to $X$, and
contains $\cQ_X(\fr)$.
\end{proof}

\begin{proposition}[No invariant layer along a quasirandom tree]\label{prop:nolayer}
Let $\fr=(H_1,\dots,H_d)$ be a frame, $W$ a $\Gamma$-system, and $\cM$ an ergodic $\Gamma$-system
having $W$ as a factor, such that $\cM=W\vee\cI_\cM(H_i)$ for every $i\in[d]$. If $\Gamma$ is
quasirandomly generated by $\fr$ relative to $W$, then $\cM=W$.
\end{proposition}

\begin{proof}
Let $\cS$ be the set of the subgroups $D\le\Gamma$ with $\cM=W\vee\cI_\cM(D)$. By hypothesis,
$H_1,\dots,H_d\in\cS$. If $D,D'\in\cS$ and $W$ is $(D,D')$-QR, then Lemma~\ref{lem:layer},
applied to $D_1=D$ and $D_2=D'$, gives $D+D'\in\cS$. Thus $\cS$ has properties (i) and (ii) of
the definition of the quasirandom closure in \S\ref{ssec:intro-partI} relative to $W$, and $\cQ_W(\fr)\subseteq\cS$. As $\Gamma\in\cQ_W(\fr)$, we
get $\cM=W\vee\cI_\cM(\Gamma)$, and $\cI_\cM(\Gamma)$ is trivial since $\cM$ is ergodic.
\end{proof}

For $\fr=(D_1,D_2)$ with $D_1+D_2=\Gamma$ and a $(D_1,D_2)$-QR system $W$, Proposition~\ref{prop:nolayer}
is just the last assertion of Lemma~\ref{lem:layer} for ergodic $\cM$.

\begin{proof}[Proof of Theorem~A\textup{(i)}]
By Lemma~\ref{lem:closure}(d) we may assume that $\Gamma$ is quasirandomly generated by $\fr$
relative to $W$, and by Lemma~\ref{lem:closure}(a), $H_1+\dots+H_d=\Gamma$. Thus the hypotheses of
\S\S\ref{sec:faces}--\ref{sec:group} hold, with $d\ge3$. Let $\Zt=W\times_\sigma K$ and $K_0$ be as in
Lemma~\ref{lem:cover}, let $L$ be as in Corollary~\ref{cor:cover}, and put $\cM:=\Zt/L$, a factor
of $\Zt$ which contains $W$. It is ergodic, as $\Zt$ is. By Corollary~\ref{cor:cover},
$\cM=W\vee\cI_{\Zt}(H_i)$ for every $i$. In particular $\cI_{\Zt}(H_i)\subseteq\cM$, so that
$\cI_{\Zt}(H_i)=\cI_\cM(H_i)$, and
\[ \cM=W\vee\cI_\cM(H_i)\qquad(i\in[d]). \]
The box factors $Z_{D,D'}(W)$ and the invariant factors $\cI_W(D)$ depend only on the
$\Gamma$-system $W$, so the hypothesis that $\Gamma$ is quasirandomly generated by $\fr$ relative to $W$
refers equally to $W$ as a factor of $X$ and as a factor of $\cM$. By
Proposition~\ref{prop:nolayer}, $\cM=W$, that is, $\Zt/L=W=\Zt/K$, and $L=K$ by the injectivity
in (K2). Hence $K$ is abelian, and $K_0=K_0\cap L=\{e\}$. Thus $Z_\fr(X)\cong\Zt=W\times_\sigma K$ over
$W$, an ergodic skew product; put $U:=K$, written additively, and $\rho:=\sigma$. This proves
Theorem~A(i). Part~(ii) is proved in \S\ref{ssec:typeproof}, independently of \S\ref{ssec:gp}.
\end{proof}

\subsection{Quasirandom chains, and frames in general position}\label{ssec:gp}
The simplest quasirandom trees are chains.

\begin{corollary}[Quasirandom chains]\label{cor:chain}
Let $\Gamma$ act ergodically on $X$, and let $\fr$ be a frame with $d\ge3$. Suppose that there are
distinct indices $i_1,\dots,i_r\in[d]$ with $H_{i_1}+\dots+H_{i_r}=\Gamma$ such that $X$ \textup{(}or
$W$\textup{)} is $(H_{i_1}+\dots+H_{i_{s-1}},\,H_{i_s})$-QR for $2\le s\le r$. Then the
conclusions of Theorem~A hold.
\end{corollary}

\begin{proof}
Put $D_s:=H_{i_1}+\dots+H_{i_s}$. By induction on $s$, $D_s\in\cQ_X(\fr)$ (respectively
$D_s\in\cQ_W(\fr)$): $D_1=H_{i_1}$, and $D_s=D_{s-1}+H_{i_s}$ with $X$ (respectively $W$)
being $(D_{s-1},H_{i_s})$-QR. Thus $\Gamma=D_r$ is quasirandomly generated by $\fr$ relative to $X$
(respectively $W$), and Theorem~A applies.
\end{proof}

For example, if $\Gamma$ acts ergodically on $X$, $\fr=(H_1,H_2,H_3,H_4)$ with $H_1+H_2+H_3=\Gamma$, and
$X$ is $(H_1,H_2)$-QR and $(H_1+H_2,H_3)$-QR, then $Z_\fr(X)$ is an abelian group extension of
$W=Z_{H_1,H_2,H_3}\vee Z_{H_2,H_3,H_4}\vee Z_{H_1,H_2,H_4}\vee Z_{H_1,H_3,H_4}$, by a cocycle which
satisfies the four type equations \eqref{eq:typeeq}. There is no condition on $H_4$.

The hypothesis of Corollary~\ref{cor:chain} is natural for frames of directions.

\begin{definition}[Independence; hypothesis (Q)]\label{def:Q}
A family $(D_1,\dots,D_m)$, $m\ge1$, of subgroups of $\Gamma$ is \emph{independent} if $d_1+\dots+d_m=0$ with
$d_j\in D_j$ implies $d_1=\dots=d_m=0$, that is, if the sum $D_1+\dots+D_m$ is direct. The system
$X$ is \emph{$(D_1,\dots,D_m)$-quasirandom}, or \emph{$(D_1,\dots,D_m)$-QR}, if
$Z_{D_1,\dots,D_m}(X)=\cI(D_1)\vee\dots\vee\cI(D_m)$. For $m=2$ this is the notion of
\S\ref{ssec:intro-partI}, and the inclusion $\supseteq$ always holds by (C3). We say
that $(X,\fr)$ satisfies \emph{hypothesis \textup{(Q)}} if $X$ is $(H_{B_1},\dots,H_{B_m})$-QR for
every independent family $(H_{B_1},\dots,H_{B_m})$, where $m\ge2$ and $B_1,\dots,B_m\subseteq[d]$
are non-empty and pairwise disjoint.
\end{definition}

\begin{definition}[General position]\label{def:gp}
Let $k\ge2$. A frame $\fr=(H_1,\dots,H_d)$ is \emph{in general position of rank $k$} if $d\ge k$
and, for every $B\subseteq[d]$ with $|B|=k$, the family $(H_i)_{i\in B}$ is independent and
$\bigoplus_{i\in B}H_i=\Gamma$.
\end{definition}

\begin{example}[Directions]\label{ex:directions}
Let $V$ be a countable abelian group, $k\ge2$, $\Gamma=V^k$, and let $v_1,\dots,v_d\in\Z^k$,
$d\ge k$, be such that any $k$ of them form a basis of $\Z^k$. Put
$H_i:=\{gv_i:\ g\in V\}=\{(v_{i,1}g,\dots,v_{i,k}g):g\in V\}$. For $B=\{i_1,\dots,i_k\}$ the
homomorphism $V^k\to V^k$, $(g_1,\dots,g_k)\mapsto\sum_jg_jv_{i_j}$, is given by a matrix in
$GL_k(\Z)$ and is therefore bijective. Hence $\fr=(H_1,\dots,H_d)$ is in general position of rank
$k$. If $V$ has prime exponent $p$, it suffices that any $k$ of the $v_i$ form a basis of
$\Fp^k$. For $k=2$ and $(v_1,v_2,v_3)=((1,0),(0,1),(1,-1))$ these are the directions $T,S,R$ of
Part~II. For $k=3$ and $(v_1,\dots,v_4)=(e_1,e_2,e_3,e_1+e_2+e_3)$ we obtain four directions in
general position in $V^3$.
\end{example}

\begin{corollary}[Frames in general position]\label{cor:gp}
Let $\Gamma$ act ergodically on $X$, let $\fr$ be in general position of rank $k\ge2$, and
suppose that $(X,\fr)$ satisfies \textup{(Q)}.
\begin{enumerate}[label=\textup{(\alph*)}]
\item For every $B\subseteq[d]$ with $1\le|B|\le k$, $Z_B(X)=\bigvee_{i\in B}\cI(H_i)$.
\item For every $B\subseteq[d]$ with $|B|\ge k+1$, the conclusions of Theorem~A hold
for the frame $\fr_B$: $Z_B(X)$ is isomorphic over $W_B:=\bigvee_{i\in B}Z_{B\sm\{i\}}(X)$ to an
ergodic skew product $W_B\times_{\rho_B}U_B$ with $U_B$ compact abelian, and for every pair
$(U_B,\rho_B)$ of this kind, every $i\in B$ and every $\chi\in\widehat{U_B}$, the cocycle
$\square_i(\chi\circ\rho_B)$ is a coboundary of $C_i(W_B)$ \textup{(}for the frame $\fr_B$\textup{)}.
\item If $|B|=k+1$, then $W_B=\bigvee_{i\in B}\cI(H_i)$. In particular, if $d=k+1$, then
$Z_\fr(X)$ is isomorphic over $Y:=\cI(H_1)\vee\dots\vee\cI(H_d)$ to an ergodic skew product
$Y\times_\rho U$ with $U$ compact abelian, and every cocycle $\chi\circ\rho$, $\chi\in\widehat U$, is of
type $\fr$.
\end{enumerate}
\end{corollary}

\begin{proof}
(a) Let $1\le|B|\le k$. Since $d\ge k$, $B$ is contained in a set $B'\subseteq[d]$ with $|B'|=k$,
and $(H_i)_{i\in B'}$ is independent. Hence so is $(H_i)_{i\in B}$. If $|B|=1$, then
$Z_B(X)=\cI(H_i)$ by (C3). If $|B|\ge2$, hypothesis (Q), applied to the singletons
$B_j=\{i_j\}$, $B=\{i_1,\dots,i_m\}$, says that $X$ is $(H_i)_{i\in B}$-QR.

(b) Let $|B|\ge k+1$, and choose distinct $i_1,\dots,i_k\in B$. Then
$H_{i_1}\oplus\dots\oplus H_{i_k}=\Gamma$, so the members of $\fr_B$ generate $\Gamma$. For $2\le s\le k$, the
family $(H_{\{i_1,\dots,i_{s-1}\}},H_{i_s})$ is independent, as $(H_{i_1},\dots,H_{i_k})$ is, and
the index sets $\{i_1,\dots,i_{s-1}\}$ and $\{i_s\}$ are disjoint. Hence $X$ is
$(H_{i_1}+\dots+H_{i_{s-1}},H_{i_s})$-QR by (Q). The frame $\fr_B$ has $|B|\ge k+1\ge3$ members, and
$W_{\fr_B}(X)=W_B$. By Corollary~\ref{cor:chain} applied to $\fr_B$, the conclusions of
Theorem~A hold for $\fr_B$. By Theorem~A(ii), the type equations hold
for every $i\in B$.

(c) If $|B|=k+1$, then $|B\sm\{i\}|=k$ for every $i\in B$, and by (a)
$Z_{B\sm\{i\}}(X)=\bigvee_{j\in B\sm\{i\}}\cI(H_j)$. Every $j\in B$ belongs to $B\sm\{i\}$ for some
$i\in B$, so $W_B=\bigvee_{j\in B}\cI(H_j)$. For $d=k+1$ apply (b) and (c) to $B=[d]$.
\end{proof}

Part (a) uses (Q) only for the families $(H_i)_{i\in B}$ with $2\le|B|\le k$, part (c) only for
those with $|B|=k$, and part (b) uses it, for each $B$, only for the pairs
$(H_{i_1}+\dots+H_{i_{s-1}},H_{i_s})$ along one chain $i_1,\dots,i_k$ in $B$. For the directions
$T,S,R$ of Part~II ($k=2$, $d=3$), hypothesis (Q) is the hypothesis (Z) that $X$ is pairwise
quasirandom, and Corollary~\ref{cor:gp}(c) is the first part of Theorem~\ref{thm:ext}. For the four
directions of Example~\ref{ex:directions} in $V^3$ ($k=3$, $d=4$), the conclusion of (c), that
$Z_\fr(X)$ is an abelian group extension of $\cI(H_1)\vee\cI(H_2)\vee\cI(H_3)\vee\cI(H_4)$ by a
cocycle of type $\fr$, uses only that $X$ is QR for the four triples of members of $\fr$, for one
pair $(H_{i_1},H_{i_2})$, and for the pair $(H_{i_1}+H_{i_2},H_{i_3})$, where $i_1,i_2,i_3$ are
distinct.
\section{Type, vertical characters, and exactness}\label{sec:type}

\subsection{Order and type}
A $\Gamma$-system $\widetilde W$ is \emph{of order $\fr$} if $Z_\fr(\widetilde W)=\widetilde W$.

\begin{proposition}[Order and type]\label{prop:type}
Let $W$ be a $\Gamma$-system, $U$ a compact metrizable abelian group, $\rho\colon\Gamma\times W\to U$
a cocycle, $\widetilde W:=W\times_\rho U$, and $i\in[d]$, $d\ge2$.
\begin{enumerate}[label=\textup{(\alph*)}]
\item Suppose that $H_1+\dots+H_d$ acts ergodically on $W$, that
$Z_{\fr\sm i}(\widetilde W)\subseteq W$, and that $\widetilde W$ is of order $\fr$. Then
$\square_i(\chi\circ\rho)$ is a coboundary of the $H_i$-system $C_i(W)$ for every
$\chi\in\widehat U$.
\item If $W\subseteq Z_\fr(\widetilde W)$ and $\square_i(\chi\circ\rho)$ is a coboundary of $C_i(W)$ for
every $\chi\in\widehat U$, then $\widetilde W$ is of order $\fr$.
\end{enumerate}
\end{proposition}
For $H_1=\dots=H_d$, (a) is \cite[Proposition~6.4]{HK05}, \cite[Proposition~4.4]{BTZ10} and
\cite[Proposition~3.7(i)]{TZ16}, and (b) is \cite[Proposition~3.7(ii)]{TZ16}.
\begin{proof}
By (C1) we may assume $i=d$. Let $\nu:=\mu^{[d-1]}_{\fr\sm d}(W)$, write the points of
$\widetilde W^{[d-1]}$ as $(\bw,\bu)$ with $\bw\in W^{[d-1]}$, $\bu\in U^{[d-1]}$, fix $\chi\in\widehat U$,
write $\rho_\chi:=\chi\circ\rho$, and put $\Xi(\bu):=e\bigl(\sum_\eps(-1)^{|\eps|}\chi(u_\eps)\bigr)$, so that
$\Xi\circ h^\Delta=\Xi\cdot e(\square_d\rho_\chi(h;\bw))$ for $h\in H_d$.

(a) \emph{Step 1: a twisted invariant function.} By (C5) for the factor
$W\supseteq Z_{\fr\sm d}(\widetilde W)$, whose fibre measures are copies of $m_U$,
$\mu^{[d-1]}_{\fr\sm d}(\widetilde W)=\nu\otimes m_U^{\otimes2^{d-1}}$. As $\widetilde W$ is of order $\fr$, the
non-zero function $e(\chi(u))$ is $Z_\fr(\widetilde W)$-measurable, and by (C3) and
\eqref{eq:recursion}, $0<\tn{e(\chi(u))}_\fr^{2^d}=\|\E(\Xi\mid\cI(H_d^\Delta))\|_2^2$. The fibre
translations $\tau_{\bk}(\bw,\bu):=(\bw,\bu+\bk)$, $\bk\in U^{[d-1]}$, preserve the measure and commute
with $H_d^\Delta$, and $\Xi\circ\tau_\bk=\Xi(\bk)\,\Xi$. Thus
$\E(\Xi\mid\cI(H_d^\Delta))\circ\tau_\bk=\Xi(\bk)\,\E(\Xi\mid\cI(H_d^\Delta))$ for each $\bk$. Hence
$\E(\Xi\mid\cI(H_d^\Delta))\,\ov\Xi$ is $\tau_\bk$-invariant for each $\bk$, and therefore a function $\phi(\bw)$:
in its expansion in the characters $\eta$ of $U^{[d-1]}$, with coefficients in $L^2(\nu)$, $\tau_\bk$
multiplies the coefficient of $\eta$ by $e(\eta(\bk))$, so the coefficients with $\eta\ne0$ vanish. Thus
$\E(\Xi\mid\cI(H_d^\Delta))=\phi(\bw)\,\Xi(\bu)$ with $0\ne\phi\in L^2(\nu)$, and the invariance reads
\begin{equation}\label{eq:twisted}
\phi(h^\Delta\bw)\;e\bigl(\square_d\rho_\chi(h;\bw)\bigr)=\phi(\bw)\qquad(h\in H_d).
\end{equation}

\emph{Step 2: side maps act on the solutions.} Let $\mathcal S\subseteq L^2(\nu)$ be the closed
subspace of the solutions of \eqref{eq:twisted}; $|\phi|$ is $H_d^\Delta$-invariant for
$\phi\in\mathcal S$. Let $\Theta$ be a side map of $C_d(W)$, which applies an element $\gamma'$ of
some $H_j$, $j\ne d$, at the vertices of a set $P$ (one of the two facets $\{\eps_j=1\}$,
$\{\eps_j=0\}$). $\Theta$ preserves $\nu$ by (C6) and commutes with $H_d^\Delta$. The cocycle identity
$\rho_\chi(h;\gamma'w)-\rho_\chi(h;w)=\rho_\chi(\gamma';hw)-\rho_\chi(\gamma';w)$ gives
\[ \square_d\rho_\chi(h;\Theta\bw)-\square_d\rho_\chi(h;\bw)=q_\Theta(h^\Delta\bw)-q_\Theta(\bw),\qquad
q_\Theta(\bw):=\sum_{\eps\in P}(-1)^{|\eps|}\rho_\chi(\gamma';w_\eps). \]
Hence, for $\phi\in\mathcal S$, the function $\phi':=(\phi\circ\Theta)\,e(q_\Theta)$ lies in $\mathcal S$:
\[ \phi'(h^\Delta\bw)\,e\bigl(\square_d\rho_\chi(h;\bw)\bigr)
=\phi(h^\Delta\Theta\bw)\,e\bigl(\square_d\rho_\chi(h;\Theta\bw)\bigr)\,e\bigl(q_\Theta(\bw)\bigr)=\phi(\Theta\bw)\,e\bigl(q_\Theta(\bw)\bigr)=\phi'(\bw), \]
where the second equality is \eqref{eq:twisted} at the point $\Theta\bw$. Moreover
$\{\phi'\ne0\}=\Theta^{-1}\{\phi\ne0\}$, and the inverse of a side map is a side map.

\emph{Step 3: gluing.} Let $N$ be the essential union of the sets $\{\phi\ne0\}$,
$\phi\in\mathcal S$. By Step~1, $N$ is not null. By Step~2, $\Theta^{-1}N=N$ modulo null sets for
every side map $\Theta$, and $N$ is $H_d^\Delta$-invariant, as $|\phi|$ is $H_d^\Delta$-invariant for
$\phi\in\mathcal S$. By (C6), applied to the cube $C_d(W)$ of the frame $\fr\sm d$, $1_N(\bw)=f(w_0)$
for a function $f$ on $W$ which is invariant under $H_1+\dots+H_{d-1}$. As the marginal of $\nu$ at
the vertex $0$ is the measure of $W$, the $H_d^\Delta$-invariance of $N$ shows that $f$ is also
invariant under $H_d$. Thus $f$ is invariant under $H_1+\dots+H_d$, hence constant, and $N$ is
conull. Choose $\phi_n\in\mathcal S$ with $\bigcup_n\{\phi_n\ne0\}=N$ and put
$\psi:=\phi_n/|\phi_n|$ on the $H_d^\Delta$-invariant set
$\{\phi_n\ne0\}\sm\bigcup_{m<n}\{\phi_m\ne0\}$. Then $|\psi|=1$ almost everywhere and $\psi$ satisfies
\eqref{eq:twisted}; that is, $\square_d\rho_\chi=\partial\Phi$ with $e(-\Phi)=\psi$.

(b) Let $\square_d\rho_\chi=\partial\Phi$ on $C_d(W)$, and $\psi:=e(\Phi)$. By (C4) the identity
$\square_d\rho_\chi(h;\bw)=\Phi(h^\Delta\bw)-\Phi(\bw)$ holds almost everywhere with respect to
$\mu^{[d-1]}_{\fr\sm d}(\widetilde W)$, and so $\ov\psi(\bw)\,\Xi(\bu)$ is $H_d^\Delta$-invariant on
$\widetilde W^{[d-1]}$. Therefore
\[ e(\chi(u_0))=\bigl(\ov\psi(\bw)\,\Xi(\bu)\bigr)\cdot\psi(\bw)\cdot\prod_{\eps\ne0}e\bigl(-(-1)^{|\eps|}\chi(u_\eps)\bigr) \]
is measurable with respect to $\cA:=\sigma(\tilde w_\eps:\eps\ne0)\vee\cI(H_d^\Delta)$, where
$\tilde w_\eps=(w_\eps,u_\eps)$, as soon as the coordinate $w_0$ is $\cA$-measurable; and this holds by
(C7), because $W\subseteq Z_\fr(\widetilde W)$. By (C7) again, $e(\chi(u))\in L^2(Z_\fr(\widetilde W))$.
As the functions $a(w)\,e(\chi(u))$, $a\in L^\infty(W)$, $\chi\in\widehat U$, span a dense subspace of
$L^2(\widetilde W)$, $\widetilde W$ is of order $\fr$.
\end{proof}

\subsection{The type equations: proof of Theorem~A\textup{(ii)}}\label{ssec:typeproof}
\begin{proof}[Proof of Theorem~A\textup{(ii)}]
Let $(U,\rho)$ be as in Theorem~A(i), with an isomorphism
$\beta\colon W\times_\rho U\to Z:=Z_\fr(X)$ which is the identity on $W$, and let $i\in[d]$. By
Lemma~\ref{lem:closure}(a), $H_1+\dots+H_d=\Gamma$, so the hypotheses of \S\ref{sec:faces} hold. By
Lemma~\ref{lem:cover}(b), $Z_\fr(Z)=Z$ and $Z_{\fr\sm i}(Z)\subseteq W$. As box factors are preserved by
isomorphisms, $W\times_\rho U$ is of order $\fr$ and
$Z_{\fr\sm i}(W\times_\rho U)=\beta^{-1}(Z_{\fr\sm i}(Z))\subseteq\beta^{-1}(W)=W$. As
$\Gamma=H_1+\dots+H_d$ acts ergodically on $X$, it acts ergodically on its factor $W$. Thus
Proposition~\ref{prop:type}(a), applied to $W$, $U$, $\rho$ and $i$, shows that
$\square_i(\chi\circ\rho)$ is a coboundary of $C_i(W)$ for every $\chi\in\widehat U$, which is the
type equation \eqref{eq:typeeq}.
\end{proof}

The cube $C_i(W)$ can be described in terms of the box factor $Z_i:=Z_{\fr\sm i}(X)$ of the
subframe, which is contained in $W$ by the definition of $W$. By (C4),
$Z_{\fr\sm i}(W)=W\wedge Z_{\fr\sm i}(X)=Z_i$ and $Z_{\fr\sm i}(Z_i)=Z_i$, so $Z_i$ is of order
$\fr\sm i$. Moreover, by (C5), applied to the system $W$, the frame $\fr\sm i$ and the factor
$Z_i\supseteq Z_{\fr\sm i}(W)$, the measure $\mu^{[d-1]}_{\fr\sm i}(W)$ of $C_i(W)$ is the relatively
independent lift of $\mu^{[d-1]}_{\fr\sm i}(Z_i)$: if $(\mu_z)_z$ is the disintegration of the
measure of $W$ over $Z_i$, then
$\mu^{[d-1]}_{\fr\sm i}(W)=\int\bigotimes_\eps\mu_{z_\eps}\,d\mu^{[d-1]}_{\fr\sm i}(Z_i)(\bz)$.

Conversely, a single type equation characterises the abelian extensions of $W$ of order $\fr$:
if $U'$ is a compact metrizable abelian group and $\sigma\colon\Gamma\times W\to U'$ a cocycle such
that, for one $i\in[d]$, $\square_i(\chi\circ\sigma)$ is a coboundary of $C_i(W)$ for every
$\chi\in\widehat{U'}$, then $W\times_\sigma U'$ is of order $\fr$, by Proposition~\ref{prop:type}(b). Its
hypothesis $W\subseteq Z_\fr(W\times_\sigma U')$ holds because $W\subseteq Z_\fr(X)$ by (C3), so that
$W=Z_\fr(W)=W\wedge Z_\fr(W\times_\sigma U')$ by (C4).

\subsection{Exact functions and exact cocycles}\label{ssec:thmC}
Recall from \S\ref{ssec:intro-partI} the group $P_\fr(X)$ of the exact functions, and the inverse
theorem with exact functions. The next result relates the exact functions, the vertical
characters of the extension of Theorem~A, and the exact cocycles.

\begin{theorem}[Exact functions and exact cocycles]\label{thm:exact}
Assume the hypotheses of Theorem~A, and let $U$ be a compact metrizable abelian
group and $\rho\colon\Gamma\times W\to U$ a cocycle with $Z_\fr(X)\cong W\times_\rho U$ over $W$, that is,
by an isomorphism which is the identity on $W$. Write the points of $W\times_\rho U$ as $(w,u)$.
\begin{enumerate}[label=\textup{(\roman*)}]
\item The space $L^2(Z_\fr(X))$ is the orthogonal sum
$\bigoplus_{\chi\in\widehat U}L^2(W)\,e(\chi(u))$; and a function $F\in L^\infty(\mu)$ satisfies
$\tn{F}_\fr>0$ if and only if $\int F\,\varphi\,e(\chi(u))\,d\mu\ne0$ for some $\chi\in\widehat U$ and
$\varphi\in L^\infty(W)$.
\item Every $\Psi\in P_\fr(X)$ is of the form $\varphi\,e(\chi(u))$ with $\chi\in\widehat U$ and a
$W$-measurable $\varphi\colon X\to S^1$.
\item For $\chi\in\widehat U$ the following are equivalent: \textup{(a)} there is a
$W$-measurable $\varphi\colon X\to S^1$ with $\varphi\,e(\chi(u))\in P_\fr(X)$; \textup{(b)}
$\chi\circ\rho$ is cohomologous to an exact cocycle of $W$; \textup{(c)} for some (equivalently,
for every) $i\in[d]$ there is a measurable $n\colon W\to\T$ with
\[ e\bigl(\chi(\rho(h;\cdot))-\Delta_hn\bigr)\in P_{\fr\sm i}(W)\qquad\text{for all }h\in H_i, \]
where $\Delta_hn:=n\circ h-n$.
\item Suppose that $L^2(W)$ is spanned by $P_\fr(X)\cap L^\infty(W)$. This is the case if
$L^2(Z_{\fr\sm i}(X))$ is spanned by $P_{\fr\sm i}(X)$ for every $i$. Then the following are
equivalent: \textup{(a)} every $F\in L^\infty(\mu)$ with $\tn{F}_\fr>0$ satisfies
$\int F\,\ov\Psi\,d\mu\ne0$ for some $\Psi\in P_\fr(X)$; \textup{(b)} the conditions of
\textup{(iii)} hold for every $\chi\in\widehat U$. The implication \textup{(a)}$\Rightarrow$\textup{(b)}
holds without the hypothesis on $L^2(W)$.
\end{enumerate}
\end{theorem}

Thus, once the inverse theorem with exact functions is known for the frames $\fr\sm i$ (this is
equivalent to the condition on $P_{\fr\sm i}(X)$ in (iv), see the end of this subsection), it holds
for $\fr$ if and only if every vertical character of $Z_\fr$ over $W$ is exact up to a coboundary.
The question is therefore whether the type equations \eqref{eq:typeeq}, which hold up to
coboundaries $\Phi_i$ by Theorem~A(ii), can be solved with $\Phi_i=0$ after changing the cocycle by a
coboundary.

\begin{proposition}[Vertical characters]\label{prop:one}
Assume the hypotheses of Theorem~A, let $(U,\rho)$ be any pair as in
Theorem~A(i), and write the points of
$Z_\fr(X)\cong W\times_\rho U$ as $(w,u)$. Every
$\Psi\in P_\fr(X)$ is of the form $\varphi\,e(\chi(u))$ with $\chi\in\widehat U$ and
$\varphi\colon X\to S^1$ measurable with respect to $W$.
\end{proposition}
\begin{proof}
By Lemma~\ref{lem:one}, $\Psi$ is $Z$-measurable, and by (C4) $\prod_\eps \cj^{|\eps|}\Psi(x_\eps)=1$ for
$\mu^{[d]}_\fr(Z)$-almost every cube. For $t\in U$ the fibre rotation $\tau_t(w,u):=(w,u+t)$ is an
automorphism of the $\Gamma$-system $Z$ which fixes every $W$-measurable function, in
particular every function measurable with respect to $Z_{\fr\sm i}(Z)\subseteq W$
(Lemma~\ref{lem:cover}(b)). By Lemma~\ref{lem:faces} with $B=[d]\sm\{i\}$, $\tau_t^{(E)}$ preserves
$\mu^{[d]}_\fr(Z)$ for every edge $E$ in direction $i$. Comparing the products at $\bx$ and at
$\tau_t^{(E)}\bx$ we see that $\Psi_t:=(\Psi\circ\tau_t)\ov\Psi$ takes the same value at the two
vertices of $E$, for almost every cube. By (C1) these two vertices have the joint law
$\mu\times_{\cI(H_i)}\mu$. Thus $\Psi_t$ is $\cI(H_i)$-measurable by Lemma~\ref{lem:diag}, for every $i$.
Hence $\Psi_t$ is invariant under $H_1+\dots+H_d$, which is $\Gamma$ by Lemma~\ref{lem:closure}(a),
and constant: $\Psi\circ\tau_t=c(t)\Psi$. Here
$c(t)=\int(\Psi\circ\tau_t)\ov\Psi\,d\mu$ is a continuous character of $U$, $c=e(\chi(\cdot))$, and
$\varphi:=\Psi\,e(-\chi(u))$ is invariant under every $\tau_t$, hence $W$-measurable: as in Step~1 of
the proof of Proposition~\ref{prop:type}(a), $\tau_t$ multiplies the coefficient of a character $\eta$ of
$U$ in the expansion of $\varphi$ by $e(\eta(t))$, so only the coefficient of $\eta=0$ is non-zero.
\end{proof}
Proposition~\ref{prop:one} is the analogue, for the exact functions of a frame, of a classical
fact on a single transformation $T$: if $W\times_\rho U$ is ergodic and $\Psi$ is a function of
modulus one on it such that $(\Psi\circ T)\,\ov\Psi$ is $W$-measurable, then $\Psi$ is the product of a
$W$-measurable function and a character of $U$ \cite[Lemma~3.10]{Zi07}. The proof above follows the same
route.

\begin{proof}[Proof of Theorem~\ref{thm:exact}]
(i) The characters of $U$ form an orthonormal basis of $L^2(m_U)$. By (C3), $\tn{F}_\fr>0$ if
and only if $\E(F\mid Z_\fr(X))\ne0$; and $L^\infty(W)$ is dense in $L^2(W)$. (ii) is
Proposition~\ref{prop:one}.

(iii) Let $n\in L^0(W)$ and $F:=e(\chi(u)-n(w))$, a function on $Z\cong W\times_\rho U$. Then
$\Delta_\gamma F=e(\sigma(\gamma;\cdot))$ for $\gamma\in\Gamma$, with the cocycle
$\sigma:=\chi\circ\rho-\partial n$ of $W$. As in the proof of Lemma~\ref{lem:exact}, for each fixed
$i$: $F\in P_\fr(X)$ if and only if $e(\sigma(h;\cdot))\in P_{\fr\sm i}(W)$ for all $h\in H_i$, if and
only if $\sigma$ is exact. This proves the equivalence of (a), (b) and (c), with
$\varphi=e(-n)$.

(iv) Suppose that $L^2(Z_{\fr\sm i}(X))$ is spanned by $P_{\fr\sm i}(X)$ for every $i$. The linear
span of the products $\Psi_1\cdots\Psi_d$ with $\Psi_i\in P_{\fr\sm i}(X)$ is an algebra of bounded
functions which is closed under conjugation and generates the $\sigma$-algebra $W$. Hence it is
dense in $L^2(W)$, and its generators lie in $P_\fr(X)$ by Lemma~\ref{lem:one}. This proves the
first assertion. (a)$\Rightarrow$(b), which does not use the hypothesis on $L^2(W)$: the function
$e(\chi(u))$ is $Z_\fr(X)$-measurable and not zero, so $\tn{e(\chi(u))}_\fr>0$, and by (a) it correlates with some $\Psi\in P_\fr(X)$. By (ii),
$\Psi=\varphi\,e(\chi'(u))$, and the correlation vanishes unless $\chi'=\chi$. (b)$\Rightarrow$(a):
let $\tn{F}_\fr>0$. By (i) there are $\chi$ and $\varphi\in L^\infty(W)$ with
$\int F\,\varphi\,e(\chi(u))\,d\mu\ne0$. Let $\Psi_\chi=\varphi_\chi\,e(\chi(u))\in P_\fr(X)$ be as in
(iii)(a). Then $\varphi\,e(\chi(u))=(\varphi\ov{\varphi_\chi})\,\Psi_\chi$, and $\varphi\ov{\varphi_\chi}\in L^2(W)$
is a limit of linear combinations of elements of $P_\fr(X)\cap L^\infty(W)$. Thus
$\int F\,\Psi'\,\Psi_\chi\,d\mu\ne0$ for some $\Psi'\in P_\fr(X)$, and $\ov{\Psi'\Psi_\chi}\in P_\fr(X)$.
\end{proof}

The condition in (iv) that $L^2(Z_{\fr\sm i}(X))$ is spanned by $P_{\fr\sm i}(X)$ is equivalent to the
inverse theorem with exact functions for the frame $\fr\sm i$. Indeed, the elements of $P_{\fr\sm i}(X)$ are
$Z_{\fr\sm i}(X)$-measurable (Lemma~\ref{lem:one}), and their span is an algebra of bounded functions
which contains the constants and is closed under conjugation. Hence its closure is $L^2(\cA)$ for a
factor $\cA\subseteq Z_{\fr\sm i}(X)$. If $\cA=Z_{\fr\sm i}(X)$ and $\tn{F}_{\fr\sm i}>0$, then
$\E(F\mid Z_{\fr\sm i}(X))\ne0$ by (C3), and $F$ correlates with an element of the span, hence with
an element of $P_{\fr\sm i}(X)$. If $\cA\ne Z_{\fr\sm i}(X)$, a bounded non-zero
$Z_{\fr\sm i}(X)$-measurable function orthogonal to $L^2(\cA)$ has positive seminorm by (C3) and
correlates with no element of $P_{\fr\sm i}(X)$.

\subsection{Two subgroups}
For $d=2$ the exact solutions are products of invariant functions. This is the first step of
the induction which Theorem~\ref{thm:exact} suggests, and it is used in Part~II.

\begin{lemma}[Exact solutions for two subgroups]\label{lem:pairexact}
Let $\Gamma=H_1+H_2$ act ergodically on $X$, and let $X$ be $(H_1,H_2)$-QR. Then
$\cI(H_1)$ and $\cI(H_2)$ are independent, and
\begin{gather*}
P_{H_1,H_2}(X)=\bigl\{a_1a_2:\ a_i\colon X\to S^1\ \text{measurable with respect to }\cI(H_i)\bigr\},\\
\cS_{H_1,H_2}(X)=L^0(\cI(H_1))+L^0(\cI(H_2)).
\end{gather*}
In particular $L^2(Z_{H_1,H_2}(X))$ is spanned by $P_{H_1,H_2}(X)$.
\end{lemma}
\begin{proof}
By Lemma~\ref{lem:relind}, $\cI(H_1)$ and $\cI(H_2)$ are relatively independent over
$\cI(H_1)\wedge\cI(H_2)=\cI(\Gamma)$, which is trivial. Let $\Psi\in P_{H_1,H_2}(X)$. For $h\in H_2$ the
function $\Delta_h\Psi$ is $H_1$-invariant. Hence $\Psi$ is measurable with respect to
$\Isom_{H_2}(X|\cI(H_1))=Z_{H_1,H_2}(X)=\cI(H_1)\vee\cI(H_2)$, by (K1), (K5) and the hypothesis.
Write $Y_i$ for the factor $\cI(H_i)$, with points $y_i$. Thus $\Psi=\Psi(y_1,y_2)$ on $Y_1\times Y_2$
with the product measure, $H_2$ acts on $Y_1$, ergodically (its invariant functions on $Y_1$
are $\Gamma$-invariant), and trivially on $Y_2$, and $\Delta_h\Psi$ is a function of $y_1$ for
$h\in H_2$. On $Y_1\times Y_2\times Y_2$, with the product measure and the action of $H_2$ on the first
coordinate, the function $D(y_1,y_2,y_2'):=\Psi(y_1,y_2)\,\ov{\Psi(y_1,y_2')}$ is therefore
invariant, and by Lemma~\ref{lem:meas} it is a function $\widetilde D(y_2,y_2')$. By Fubini's
theorem there is $y_*$ with $\Psi(y_1,y_2)=\Psi(y_1,y_*)\,\widetilde D(y_2,y_*)$ for almost every
$(y_1,y_2)$. This is the required product. The converse inclusion is clear. For the additive
statement let $n\in\cS_{H_1,H_2}(X)$. Then $e(n)=e^{2\pi in}$ lies in $P_{H_1,H_2}(X)$, so
$e(n)=a_1a_2$ as above, and writing $a_i=e(n_i)$ with $n_i\in L^0(\cI(H_i))$ gives $n=n_1+n_2$. The
last assertion follows as in the proof of Theorem~\ref{thm:exact}(iv).
\end{proof}

\begin{remark}[Quasirandom extensions]\label{rem:qrext}
Let $G=V\oplus V$, with the three directions $T$, $S$, $R$ of \S\ref{ssec:intro-squares}. For a
$G$-system $X$, the hypotheses of Lemma~\ref{lem:pairexact} hold for each pair of directions if and
only if (E) and (Z) of \S\ref{ssec:introII} hold. Every ergodic $G$-system $X$ has an ergodic
extension $\widetilde X$ which is pairwise quasirandom, that is, which satisfies (E) and (Z). We do
not use this result. In outline, for two
directions $D\ne D'$, let $G=D\oplus D'$ act on $(X^{[2]},\mu^{[2]}_{D,D'})$, with $D$ acting at the
vertices $\eps$ with $\eps_1=0$ and $D'$ at the vertices with $\eps_2=0$. By (C6) this action
preserves $\mu^{[2]}_{D,D'}$, and the coordinate $x_0$ defines an extension of $X$. By (C7), in this
extension $Z_{D,D'}(X)$ is measurable with respect to the coordinates $x_\eps$, $\eps\ne0$, each of
which is invariant under $D$ or under $D'$. As $X$ is ergodic, almost every ergodic component of
$\mu^{[2]}_{D,D'}$ is again an extension of $X$. It has the same property, because $Z_{D,D'}(X)$ is
countably generated. One applies this construction to the three pairs in
turn, each of them infinitely often, passes to an ergodic component at each step, and takes the
inverse limit, as in the work of Leng \cite{Le25}. The box factors of the limit $\widetilde X$ are
generated by those of its terms. Indeed, let $f$ be a bounded function on $\widetilde X$ which is
orthogonal to the box factors of all the terms for the pair $(D,D')$, and let $f_n$ be its
conditional expectation on the $n$-th term. Then $\tn{f_n}_{D,D'}=0$ by (C3) and (C4). Moreover
$\tn{f-f_n}_{D,D'}\le\|f-f_n\|_{L^4}$ by H\"older's inequality, since the marginals of the cubic
measure are equal to the measure of $\widetilde X$, and $\|f-f_n\|_{L^4}\to0$. Hence
$\tn{f}_{D,D'}=0$. Thus $\widetilde X$ is pairwise quasirandom.
The same argument applies to frames in general position whose members are non-zero, and
gives extensions which satisfy hypothesis (Q) of Definition~\ref{def:Q}.
\end{remark}

\part{Three dependent directions}
\section{Three dependent directions: setting and results}\label{sec:results}

\subsection{Setting}
Throughout Part~II, $V$ is a countable abelian group, written additively, and $G:=V\oplus V$.
The structure of the box factor and of its base (Theorems~\ref{thm:ext} and~\ref{thm:base}), the
obstruction to exactness and its relation to the inverse theorem (Theorems~\ref{thm:obst}
and~\ref{thm:inverse}), and the descent of the type equation to the Kronecker factor
(Theorem~\ref{thm:descent}) are treated for all such $V$. We
then determine the obstruction, and prove the normal forms, in two cases. The first is the
countable vector spaces over a prime field $\Fp$, $p=2$ included, that is, the finite and the
countable direct sums $\bigoplus\Fp$, where it vanishes. The second is $V=\Z$, where it need not. Let $T=(T_g)_{g\in V}$ and
$S=(S_h)_{h\in V}$ be commuting measure preserving actions of $V$ on a standard probability
space $(X,\mu)$, so that $(g,h)\mapsto T_gS_h$ is an action of $G$, and $R_g:=T_gS_{-g}$. We identify
$T$, $S$, $R$ with the subgroups $V\oplus0$, $0\oplus V$, $\{(g,-g)\}$ of $G$, and call them the
three \emph{directions}. Any two of them intersect trivially and generate $G$. For a direction $D$,
$Y_D:=\cI(D)$ is its invariant factor. We regard $Y_S$, $Y_T$, $Y_R$ as $V$-systems, with the
actions $g\mapsto T_g$, $h\mapsto S_h$ and $g\mapsto T_g$ respectively (on $Y_R$ the transformations
$T_g$ and $S_g$ coincide), and we write $ga$, $hb$, $gr$ for these actions on points $a\in Y_S$,
$b\in Y_T$, $r\in Y_R$. Let
\[ Y:=Y_S\vee Y_T\vee Y_R . \]
We assume (E) and (Z) of \S\ref{sec:intro}: $G$ acts ergodically, and
$Z_{D,D'}(X)=Y_D\vee Y_{D'}$ for each of the three pairs of directions. By (Z), $Y$ is the join
of the three box factors of the pairs. As any two directions generate $G$ and $X$ is quasirandom
for each pair of them, $G$ is quasirandomly generated by the frame $\fr=(T,S,R)$ relative to $X$.
Hence Theorem~A and Theorems~\ref{thm:compact} and~\ref{thm:exact} apply to $\Gamma=G$ and $\fr$:

\begin{theorem}[Structure]\label{thm:ext}
Assume \textup{(E)} and \textup{(Z)}. Then $Y\subseteq Z_{T,S,R}(X)$, and there are a compact
metrizable abelian group $U$ and a cocycle $\rho\colon G\times Y\to U$ such that $Y\times_\rho U$ is
ergodic and isomorphic to $Z_{T,S,R}(X)$ by an isomorphism which is the identity on $Y$. For
every compact metrizable abelian group $U$ and every cocycle $\rho\colon G\times Y\to U$ with this
property, and every $\chi\in\widehat U$, the cocycle $\chi\circ\rho$ is of type $(T,S,R)$; and every
exact function $\Psi\in P_{T,S,R}(X)$ is of the form $\varphi\,e(\chi(u))$ with $\chi\in\widehat U$ and a
$Y$-measurable $\varphi\colon X\to S^1$, where $u$ is the fibre coordinate of $Y\times_\rho U$.
\end{theorem}
\begin{proof}
By (Z), the base $W$ of Theorems~A and~\ref{thm:exact} for the frame $(T,S,R)$ is $Y$, and
$Y\subseteq Z_{T,S,R}(X)$ by Theorem~\ref{thm:compact}(ii). The rest is Theorem~A and
Theorem~\ref{thm:exact}(ii).
\end{proof}

Theorem~\ref{thm:ext} does not determine the pair $(U,\rho)$: for instance, $\rho$ may be replaced by
a cohomologous cocycle, or composed with an automorphism of $U$. In Part~II, $(U,\rho)$ is a fixed
but arbitrary pair as in Theorem~\ref{thm:ext}. The statements below which involve it hold for
every choice.

Here, for a direction $D$ with complementary pair $(D',D'')$, ordered as $(S,R)$, $(T,R)$, $(T,S)$
for $D=T,S,R$ (the order of $\fr\sm i$ in \S\ref{sec:intro}), the cube $C_D(Y)=(Y^{[2]},\mu^{[2]}_{D',D''}(Y))$ and the derivative $\square_D$ are
those of \S\ref{sec:intro}. In Part~II only $D=T$ is used:
$\square_T\sigma(g;\bz)=\sum_{\eps\in\{0,1\}^2}(-1)^{|\eps|}\sigma(T_g;z_\eps)$ on
$C_T(Y)=(Y^{[2]},\mu^{[2]}_{S,R}(Y))$, the first index of a vertex referring to $S$. The functions
in $P_{T,S,R}(X)$ -- the measurable $\Psi\colon X\to S^1$ with
$\Delta_{T_g}\Delta_{S_h}\Delta_{R_k}\Psi=1$ for all $g,h,k\in V$ -- are called \emph{exact functions}. By
Lemma~\ref{lem:one} they are the functions of modulus at most one with
$\tn{\Psi}_{T,S,R}=1$.

\subsection{The base}
\begin{theorem}[The base]\label{thm:base}
Assume \textup{(E)} and \textup{(Z)}.
\begin{enumerate}[label=\textup{(\roman*)}]
\item The $V$-systems $Y_S$, $Y_T$, $Y_R$ are ergodic and have the same group of eigenvalues
$\Lambda\le\widehat V$, a countable subgroup. Hence $A:=\widehat\Lambda$ is a compact metrizable abelian
group.
\item Let $\iota\colon V\to A$ be dual to the inclusion $\Lambda\hookrightarrow\widehat V$. There are
measurable maps $x,y,s\colon X\to A$, measurable with respect to $Y_S$, $Y_T$, $Y_R$
respectively and generating their Kronecker factors, with
\[ x(T_gS_hw)=x(w)+\iota(g),\qquad y(T_gS_hw)=y(w)+\iota(h),\qquad s=x+y . \]
\item $Y_S$ and $Y_T$ are independent, and $Y_R$ and $Y_S\vee Y_T$ are relatively independent
over $\sigma(s)$.
\end{enumerate}
\end{theorem}
The proof is given in \S\ref{sec:base}. We write $\langle\lambda,t\rangle:=t(\lambda)\in\T$ for
$\lambda\in\Lambda$, $t\in A$. Hence $\langle\lambda,\iota g\rangle=\lambda(g)$, and $\iota(V)$ is dense in
$A$. Points of $A$ are denoted $t,u,v$. The group $A$ is the \emph{Kronecker group} of the
system. It is profinite if and only if $\Lambda$ is a torsion group, for instance if $V$ has
finite exponent.

\subsection{Cocycles of \texorpdfstring{$Y$}{Y}: conventions}\label{ssec:cocycles}
A cocycle $f\colon G\times Y\to\T$ is determined by its $T$-part $g\mapsto f(T_g;\cdot)$ and its $S$-part
$h\mapsto f(S_h;\cdot)$, which are cocycles of the actions of $T$ and of $S$ and satisfy
\begin{equation}\label{eq:compat}
f(T_g;S_hz)-f(T_g;z)=f(S_h;T_gz)-f(S_h;z)\qquad(g,h\in V);
\end{equation}
conversely every pair of cocycles of $T$ and of $S$ which satisfies \eqref{eq:compat} defines a
cocycle of $G$ by $f(T_gS_h;z):=f(T_g;S_hz)+f(S_h;z)$, whose cocycle identity follows from those
of the two parts and from \eqref{eq:compat}. A \emph{pair} $(\varphi,\psi)$ of maps $V\to L^0(Y)$ is regarded as the candidate
with $T$-part $\varphi$ and $S$-part $\psi$. The coboundary of $F\in L^0(Y)$ is
$\partial F(\gamma;z):=F(\gamma z)-F(z)$, and $f\sim f'$ means that $f-f'$ is a coboundary.

\emph{Cochains and defects.} Let $W$ be one of the $V$-systems $Y_S$, $Y_T$, $Y_R$. For a map
$\nu\colon V\to L^0(W)$, $g\mapsto\nu(g;\cdot)$, its \emph{defect} is
\[ \delta_V\nu(g,g';w):=\nu(g;w)+\nu(g';gw)-\nu(g+g';w) . \]
The map $\nu$ is a cocycle of the $V$-system $W$ if and only if $\delta_V\nu=0$. The defect of a map
$\vartheta\colon V\to\T$ with constant values is
$\delta_V\vartheta(g,g')=\vartheta(g)+\vartheta(g')-\vartheta(g+g')$, its coboundary as a $1$-cochain of
the group $V$. A \emph{$2$-cocycle of $V$} is a
map $c\colon V\times V\to\T$ with $c(g',g'')-c(g+g',g'')+c(g,g'+g'')-c(g,g')=0$. We put
$\Alt(c)(g,g'):=c(g,g')-c(g',g)$.

\emph{Lifts.} For maps $\alpha_S\colon V\to L^0(Y_S)$, $\alpha_T\colon V\to L^0(Y_T)$,
$\alpha_R\colon V\to L^0(Y_R)$ the \emph{lifts} are the pairs
\[ q_S^*\alpha_S:=\bigl(\alpha_S(g;a),\,0\bigr),\qquad q_T^*\alpha_T:=\bigl(0,\,\alpha_T(h;b)\bigr),\qquad
q_R^*\alpha_R:=\bigl(\alpha_R(g;r),\,\alpha_R(h;r)\bigr), \]
the two entries being the values at $T_g$ and at $S_h$, at the point $z=(a,b,r)$. If
$\alpha_D$ is a cocycle of the $V$-system $Y_D$, then $q_D^*\alpha_D$ is a cocycle of $G$ on $Y$:
it is $\alpha_D(q_D(\gamma);\cdot)$ for the homomorphism $q_D\colon G\to V$ with kernel $D$ given by
$q_S(g,h)=g$, $q_T(g,h)=h$, $q_R(g,h)=g+h$. Let $\Lift(Y)$ be the group of the cocycles of $G$
on $Y$ which are cohomologous to a sum $q_S^*\alpha_S+q_T^*\alpha_T+q_R^*\alpha_R$ of lifted cocycles.

\emph{Bilinear cocycles.} A bicharacter $B\colon V\times V\to\T$ is \emph{separately continuous} if
the characters $B(h,\cdot)$ and $B(\cdot,g)$ of $V$ belong to $\Lambda$ for all $g,h$. Then
$B(h,t):=\langle B(h,\cdot),t\rangle$ and $B(t,g):=\langle B(\cdot,g),t\rangle$ are defined for $t\in A$, they are
continuous characters of $A$ in $t$ and homomorphisms in $h$, resp.\ $g$, and they extend $B$.
Let $\bil$ be the group of the separately continuous bicharacters, and $\bil_a$ its subgroup of
the alternating ones ($B(g,g)=0$ for all $g$). For $B\in\bil$,
\[ \omega_B:=\bigl(B(y,g),\ B(h,x)\bigr) \]
is a cocycle of $G$ on $Y$: the two parts are cocycles because $T$ fixes $y$ and $S$ fixes $x$,
and \eqref{eq:compat} holds because $B(y+\iota h,g)-B(y,g)=B(h,g)=B(h,x+\iota g)-B(h,x)$. If $V$ is a
vector space over $\Fp$, the bicharacters are the bilinear forms $V\times V\to\Fp=\frac1p\Z/\Z$. A
\emph{half} of an alternating bicharacter $\omega$ is a bicharacter $N$ with $\Alt(N)=\omega$, that is,
$N(g,h)-N(h,g)=\omega(g,h)$.

\emph{Quasi-homomorphisms.} Let $\QH(A;\Lambda)$ be the group of the Borel maps
$C\colon A\to\widehat V$ with
\[ \lambda_C(t,t'):=C(t)+C(t')-C(t+t')\in\Lambda\qquad\text{for all }t,t'\in A . \]
For such $C$, $\lambda_C$ is a symmetric $2$-cocycle of $A$ with values in the countable group
$\Lambda$, the function
\[ \Omega_C(v_1,v_2,v_3):=\langle\lambda_C(v_2,v_3),v_1\rangle \]
is a Borel $3$-cocycle of $A$ with values in the trivial module $\T$, and we denote by
$\ob_C\in\Hm^3(A,\T)$ its class in the measurable cohomology of $A$ (\S\ref{ssec:Hm}). The map
$\varphi_C(g;z):=\langle C(y(z)),g\rangle:=C(y(z))(g)$ is a cocycle of $T$, because $y$ is
$T$-invariant. Here $\langle\chi,g\rangle:=\chi(g)$ for $\chi\in\widehat V$ and $g\in V$; for $\chi\in\Lambda$
this agrees with the pairing of $\Lambda$ and $A$ above, since $\langle\chi,\iota g\rangle=\chi(g)$. We say that $C$ is \emph{admissible} if $C(\iota h)\in\Lambda$ for every $h\in V$. Then
$\mu_h(t):=C(t+\iota h)-C(t)=C(\iota h)-\lambda_C(t,\iota h)$ lies in $\Lambda$ for all $h\in V$, $t\in A$,
$\mu_{h+h'}(t)=\mu_h(t)+\mu_{h'}(t+\iota h)$, and
\[ \sigma^C:=\bigl(\langle C(y),g\rangle,\ \langle\mu_h(y),x\rangle\bigr) \]
is a cocycle of $G$ on $Y$: its $S$-part is a cocycle of $S$ because $S_h$ fixes $x$ and maps
$y$ to $y+\iota h$, and \eqref{eq:compat} holds because
$\langle C(y+\iota h)-C(y),g\rangle=\mu_h(y)(g)=\langle\mu_h(y),x+\iota g\rangle-\langle\mu_h(y),x\rangle$.

For $V=\Z$ we identify $\widehat\Z=\T$, so that $\Lambda\le\T$, $\lambda(g)=g\lambda$, $\iota(g)=g\,\iota(1)$
and $\langle C(y),g\rangle=g\,C(y)$. Then $C$ is admissible if and only if $C(\iota1)\in\Lambda$ (because
$C(t+\iota1)-C(t)-C(\iota1)\in\Lambda$ and $C(0)=\lambda_C(0,0)\in\Lambda$). Let
$\Lambda_\R:=\{c\in\R:\ c\bmod1\in\Lambda\}$, and for $t\in\T$ let $\{t\}\in[0,1)$ be its
representative. For $\mu\in\Lambda$ and $c\in\Lambda_\R$,
\[ E_{\mu,c}(t):=c\,\{\langle\mu,t\rangle\}\bmod1 \]
belongs to $\QH(A;\Lambda)$, with $\lambda_{E_{\mu,c}}(t,t')\in\{0,\ c\bmod1\}$.

\subsection{The results}
Let $X_1:=Y\times_{Y_S}Y$ be the system of the pairs $\bz=(z_0,z_1)$ of points of one fibre of
$Y\to Y_S$, and $\fR_1$ the $\sigma$-algebra generated by the $Y_R$-coordinates $(r_0,r_1)$ of the
two points (\S\ref{sec:simp}). The following group contains the $T$-parts of all cocycles of
type $(T,S,R)$.

\begin{definition}\label{def:T}
$\cT(Y)$ is the group of the maps $\varphi\colon V\to L^0(Y)$, $g\mapsto\varphi(g;\cdot)$, for which
there is a measurable $\Psi\colon Y^{[2]}\to\T$ with
$\sum_{\eps\in\{0,1\}^2}(-1)^{|\eps|}\varphi(g;z_\eps)=\Psi(T_g^\Delta\bz)-\Psi(\bz)$ for all $g\in V$ and
almost every $\bz\in C_T(Y)$. The cocycle identity is not required. If $\varphi$ is a cocycle,
this condition says that $\square_T\varphi$ is a coboundary of $C_T(Y)$. $\Typ_T(Y)$ is the group of
the cocycles $f$ of $G$ on $Y$ with $f(T_\cdot;\cdot)\in\cT(Y)$; for $f\in\Typ_T(Y)$ we write
$\ob(f):=\ob(f(T_\cdot;\cdot))$ for the class of Theorem~\ref{thm:obst}.
\end{definition}
By Theorem~\ref{thm:ext}, $\chi\circ\rho\in\Typ_T(Y)$ for every $\chi\in\widehat U$. All results below
are stated for the cocycles in $\Typ_T(Y)$. Hence only the type equation of the direction $T$ is
used.

\begin{theorem}[The obstruction to exactness]\label{thm:obst}
Let $V$ be a countable abelian group, and assume \textup{(E)} and \textup{(Z)}.
\begin{enumerate}[label=\textup{(\roman*)}]
\item \textup{(Pair equation.)} A map $\varphi\colon V\to L^0(Y)$ belongs to $\cT(Y)$ if and only
if there are $m\in L^0(X_1)$ and a map $\sigma\colon V\to L^0(\fR_1)$ with
\begin{equation}\label{eq:PE}
\varphi(g;z_1)-\varphi(g;z_0)=\sigma(g;r_0,r_1)+m(T_g\bz)-m(\bz)\qquad\text{for all }g\in V\text{ and a.e.\ }\bz\in X_1 .
\end{equation}
\item \textup{(Obstruction.)} There is a homomorphism $\ob\colon\cT(Y)\to\Hm^3(A,\T)$, defined in
Definition~\ref{def:ob}, such that $\ob(\varphi)=0$ if and only if there are $\theta\in L^0(Y)$ and maps
$\nu_S\colon V\to L^0(Y_S)$, $\nu_R\colon V\to L^0(Y_R)$ with
\begin{equation}\label{eq:exactT}
\varphi(g;z)=\theta(T_gz)-\theta(z)+\nu_S(g;a)+\nu_R(g;r)\qquad\text{for all }g\in V\text{ and a.e.\ }z=(a,b,r)\in Y .
\end{equation}
\item \textup{(Quasi-homomorphisms.)} For $C\in\QH(A;\Lambda)$, $\varphi_C$ belongs to $\cT(Y)$ and
$\ob(\varphi_C)=\ob_C$. In particular $\sigma^C\in\Typ_T(Y)$ and $\ob(\sigma^C)=\ob_C$ if $C$ is
admissible.
\end{enumerate}
\end{theorem}
Every map of the form \eqref{eq:exactT} belongs to $\cT(Y)$: $\square_T$ annihilates every function of
$a$ and every function of $r$, because for almost every $\bz\in C_T(Y)$ the vertices $z_{0j}$ and
$z_{1j}$ have the same coordinate $a$, and $z_{i0}$ and $z_{i1}$ the same coordinate $r$. Moreover, $\square_T$
maps $g\mapsto\theta\circ T_g-\theta$ to the coboundary of $\bz\mapsto\sum_\eps(-1)^{|\eps|}\theta(z_\eps)$. The
$T$-parts of lifted cocycles and of coboundaries are of this form. Hence $\Lift(Y)\subseteq\Typ_T(Y)$, and
$\ob=0$ on $\Lift(Y)$ by (ii). In the terminology of Part~I, \eqref{eq:exactT} says that
$e(\varphi(g;\cdot)-\Delta_{T_g}\theta)\in P_{S,R}(Y)$ for all $g$ (Lemma~\ref{lem:pairexact}, applied to
the $G$-system $Y$: it is ergodic, as a factor of $X$; it is $(S,R)$-QR by (C4) and (Z), as
$Z_{S,R}(Y)=Y\wedge Z_{S,R}(X)=Y\wedge(Y_S\vee Y_R)=Y_S\vee Y_R$; and $\cI_Y(S)=Y_S$, $\cI_Y(R)=Y_R$ by
Lemma~\ref{lem:strY}(c)): the
$T$-part is exact up to the coboundary of $\theta$. Thus, by Theorem~\ref{thm:exact}, the class $\ob$ decides
whether the inverse theorem holds with exact functions:

\begin{theorem}[The inverse theorem]\label{thm:inverse}
Let $V$ be a countable abelian group, assume \textup{(E)} and \textup{(Z)}, and let $U,\rho$ be as
in Theorem~\ref{thm:ext}, with fibre coordinate $u$.
\begin{enumerate}[label=\textup{(\roman*)}]
\item For $\chi\in\widehat U$ there is a $Y$-measurable $\varphi\colon X\to S^1$ such that
$\varphi\,e(\chi(u))$ is an exact function if and only if $\ob(\chi\circ\rho)=0$.
\item The following are equivalent: \textup{(a)} every $F\in L^\infty(\mu)$ with
$\tn{F}_{T,S,R}>0$ correlates with an exact function, that is, $\int F\,\ov\Psi\,d\mu\ne0$ for
some $\Psi\in P_{T,S,R}(X)$; \textup{(b)} $\ob(\chi\circ\rho)=0$ for every $\chi\in\widehat U$. In this
case, for every $\chi\in\widehat U$ there is $\theta_\chi\in L^0(Y)$ such that
$F_\chi:=e(\chi(u)-\theta_\chi)$ is exact, $L^2(Z_{T,S,R}(X))=\bigoplus_\chi L^2(Y)F_\chi$, and in
\textup{(a)} the function $\Psi$ can be taken of the form $b_1b_2b_3F_\chi$ with
$b_1,b_2,b_3\colon X\to S^1$ measurable with respect to $Y_S,Y_T,Y_R$.
\item Conversely, for every action of $G$: if $\int F\,\ov\Psi\,d\mu\ne0$ for some exact function
$\Psi$, then $\tn{F}_{T,S,R}>0$.
\end{enumerate}
\end{theorem}

The class $\ob(f)$ of a cocycle $f\in\Typ_T(Y)$ is not arbitrary: it restricts to zero on the
orbits of $S$, in the sense that the pull-back along $\iota\colon V\to A$ of every strict cocycle
which represents it is a coboundary (Proposition~\ref{prop:restrict} and
Corollary~\ref{cor:restrict}). For vector spaces over
$\Fp$ this forces the class to vanish:

\begin{theorem}[Vanishing of the obstruction over $\Fp$]\label{thm:split}
Let $V$ be a countable vector space over $\Fp$, and assume \textup{(E)} and \textup{(Z)}. Then
$\ob(f)=0$ for every $f\in\Typ_T(Y)$, and the equivalent statements of
Theorem~\ref{thm:inverse}(ii) hold: every bounded function with positive box seminorm
correlates with an exact function.
\end{theorem}
The only result on measurable cohomology which is used in the proof of Theorem~\ref{thm:split}
(\S\ref{sec:Fp}) is the continuity theorem of Austin and Moore (Fact~\ref{fact:AM}). The proof
evaluates cocycles of $A$ on the countable set $\iota(V)^3$ only when they are lifted from finite
quotients of $A$. Such cocycles are strict, and hence the theorem on strict representatives
\cite[Part~III, Theorem~5]{Mo76} is not needed. That theorem is used only for $V=\Z$, in
\S\ref{sec:Z} and Appendix~\ref{app:coh}.

Moreover, for vector spaces over $\Fp$ the cocycles are described completely:

\begin{theorem}[Normal form over $\Fp$]\label{thm:Fp}
Let $V$ be a countable vector space over $\Fp$, assume \textup{(E)} and \textup{(Z)}, and let
$f\in\Typ_T(Y)$; for instance $f=\chi\circ\rho$ with $\rho$ as in Theorem~\ref{thm:ext} and
$\chi\in\widehat U$. Then there are cocycles $\alpha_S,\alpha_T,\alpha_R$ of the $V$-systems $Y_S,Y_T,Y_R$
and a separately continuous bilinear form $B\in\bil$ such that
\[ f\sim q_S^*\alpha_S+q_T^*\alpha_T+q_R^*\alpha_R+\omega_B . \]
More precisely, there is a $2$-cocycle $c_0$ of $V$, the multiplier of a twisted triple as in
Proposition~\ref{thm:general}(ii), such that $\omega:=\Alt(c_0)$ is a separately continuous
alternating form, and for every half $N\in\bil$ of $\omega$ the statement holds with $B=N$, for
cocycles $\alpha_S,\alpha_T,\alpha_R$ which depend on $N$; such $N$ exist, they can be chosen so that the characters $N(h,\cdot)$, $N(\cdot,g)$ are of the form $\omega(h',\cdot)$, and
for odd $p$ one can take the alternating form $N=\frac12\omega$.
\end{theorem}

Conversely, let $V$ be any countable abelian group and assume \textup{(E)} and \textup{(Z)}. For all
cocycles $\alpha_S,\alpha_T,\alpha_R$ of the $V$-systems $Y_S,Y_T,Y_R$ and every $B\in\bil$, the cocycle
$\sigma:=q_S^*\alpha_S+q_T^*\alpha_T+q_R^*\alpha_R+\omega_B$ lies in $\Typ_T(Y)$, is exact for the frame
$(T,S,R)$, and satisfies $\ob(\sigma)=0$; and every $f\in\Typ_T(Y)$ with $\ob(f)=0$ is cohomologous to
an exact cocycle (Proposition~\ref{prop:converse}).

\begin{proposition}[Exact functions]\label{prop:normone}
Assume \textup{(E)} and \textup{(Z)}, and let $\Psi\colon X\to S^1$ be measurable. In the
following statements $a,b,r$ and $x,y$ denote the coordinates of a point of $X$ in the
invariant factors and the Kronecker maps.
\begin{enumerate}[label=\textup{(\roman*)}]
\item Let $V$ be a countable abelian group. Then $\Psi$ is exact if and only if there are maps
$\nu_S\colon V\to L^0(Y_S)$ and $\nu_R\colon V\to L^0(Y_R)$ with
$\Psi\circ T_g=e(\nu_S(g;a)+\nu_R(g;r))\,\Psi$ for all $g\in V$.
\item Let $V$ be a countable vector space over $\Fp$. Then $\Psi$ is exact if and only if
there are cocycles $\alpha_S,\alpha_T,\alpha_R$ of the $V$-systems $Y_S,Y_T,Y_R$ and a form $B\in\bil$
such that for all $g,h\in V$
\begin{equation}\label{eq:12}
\begin{aligned}
\Psi\circ T_g&=e\bigl(\alpha_S(g;a)+\alpha_R(g;r)+B(y,g)\bigr)\,\Psi,\\
\Psi\circ S_h&=e\bigl(\alpha_T(h;b)+\alpha_R(h;r)+B(h,x)\bigr)\,\Psi .
\end{aligned}
\end{equation}
\item Let $V=\Z$. Then $\Psi$ is exact if and only if \eqref{eq:12} holds with $B=0$ for some
cocycles $\alpha_S,\alpha_T,\alpha_R$ of the $\Z$-systems $Y_S,Y_T,Y_R$.
\end{enumerate}
\end{proposition}
In the finite model $X=\Fp^n\times\Fp^n$ of \S\ref{sec:intro}, part (ii) says that the exact functions
are the box phases $a(x)\,b(y)\,c(x+y)\,e(B(x,y))$ (with the form $B$ of \eqref{eq:12} replaced by its
transpose), since a cocycle of a free transitive action is a coboundary. Together, Theorem~\ref{thm:inverse}, Theorem~\ref{thm:split} and
Proposition~\ref{prop:normone}(ii) are the inverse theorem over $\Fp$: \emph{a bounded function
has positive box seminorm if and only if it correlates with a function $b_1b_2b_3F$, where
$b_1,b_2,b_3$ are functions of modulus one of the three invariant factors and $F$ satisfies
\eqref{eq:12}}.

For $V=\Z$ the class $\ob(f)$ need not vanish, but every class is the class of a
quasi-homomorphism, and this gives the normal form:

\begin{theorem}[Normal form for $V=\Z$]\label{thm:Z}
Let $V=\Z$, assume \textup{(E)} and \textup{(Z)}, and let $f\in\Typ_T(Y)$; for instance
$f=\chi\circ\rho$. Then there are cocycles $\alpha_S,\alpha_T,\alpha_R$ of the $\Z$-systems $Y_S,Y_T,Y_R$ and
an admissible quasi-homomorphism $C=\sum_{j=1}^mE_{\mu_j,c_j}$ with $\mu_j\in\Lambda$,
$c_j\in\Lambda_\R$, such that
\[ f\sim q_S^*\alpha_S+q_T^*\alpha_T+q_R^*\alpha_R+\sigma^C . \]
Moreover $\ob_C=\ob(f)$, and $f\in\Lift(Y)$ if and only if $\ob(f)=0$.
\end{theorem}
The term $\sigma^C$ cannot be omitted, and for $V=\Z$ the inverse theorem with exact functions
fails in general. For instance, let
$\tilde\alpha:=(\sqrt5-1)/2$, $\alpha:=\tilde\alpha\bmod1$, $\Lambda:=\Z\alpha\le\T$, $A=\widehat\Lambda\cong\T$,
$\iota(g)=g\alpha$, and $C:=E_{\alpha,-\tilde\alpha}$. As $\tilde\alpha^2=1-\tilde\alpha$, $C$ is admissible. The
system $X:=A^2\times_{\sigma^C}\T$ is a Heisenberg nilsystem. It satisfies (E) and (Z), it is of
order $(T,S,R)$, and $\ob_{kC}\ne0$ for all integers $k\ne0$. Hence no function $\varphi\,e(ku)$,
$k\ne0$, is exact, and the functions $e(ku)$, $k\ne0$, have positive box seminorm and are
orthogonal to all exact functions (Proposition~\ref{prop:heis}).

Finally, for $V=\Z$ the classes of the cocycles modulo lifted cocycles are pulled back from
the Kronecker base. The rotation of $G$ on $A^2$ by $(g,h)\mapsto(\iota g,\iota h)$ is a system
which satisfies (E) and (Z), with the same groups $\Lambda$ and $A$.

\begin{corollary}\label{cor:classesZ}
Let $V=\Z$, and assume \textup{(E)} and \textup{(Z)}. Then $f\mapsto\ob(f)$ induces an
isomorphism of $\Typ_T(Y)/\Lift(Y)$ onto the subgroup
$\mathcal O:=\{\ob_C:\ C\in\QH(A;\Lambda)\text{ admissible}\}$ of $\Hm^3(A,\T)$, which depends only
on $\Lambda$. The same holds for the system
$A^2$, and pull-back along the Kronecker coordinates $(x,y)\colon Y\to A^2$ induces an isomorphism
$\Typ_T(A^2)/\Lift(A^2)\to\Typ_T(Y)/\Lift(Y)$.
\end{corollary}
In \S\ref{sec:Z} the group $\mathcal O$ is also described without quasi-homomorphisms, as the
kernel of a homomorphism $\operatorname{adm}\colon\Hm^3(A,\T)\to\T/\Lambda$ (Lemma~\ref{lem:admclass}),
and Theorem~\ref{thm:Z} is derived from a normal form in which $\sigma^C$ is replaced by a cocycle
of $A^2$ built from any strict cocycle which represents $\ob(f)$ (Proposition~\ref{prop:normalk}).

\subsection{The Kronecker factor}\label{ssec:twosteps}
Let $A^2$ denote the rotation $T_gS_h(x,y)=(x+\iota g,y+\iota h)$ of $G$ on $A\times A$, with Haar
measure. It satisfies \textup{(E)} and \textup{(Z)}, with the same $\Lambda$, $A$ and $\iota$, and its base
is $A^2$ itself (Lemma~\ref{lem:A2}). Hence the results above apply to it, and its type equation for
the direction $T$ is \eqref{eq:typekron}, the \emph{Kronecker type equation}. The Kronecker maps
define a factor map $\pi:=(x,y)\colon Y\to A^2$ of $G$-systems, and we write $\varphi_0\circ\pi$ for the map
$g\mapsto\varphi_0(g;\cdot)\circ\pi$. For $W=Y$ and $W=A^2$ let $\cT_0(W)$ be the group of the maps
of the form \eqref{eq:exactT}; for $W=A^2$, $\nu_S$ and $\nu_R$ are functions of $x$ and of $x+y$. By
the remark after Theorem~\ref{thm:obst}, applied to $W$, $\cT_0(W)\subseteq\cT(W)$, and by
Theorem~\ref{thm:obst}(ii), $\cT_0(W)$ is the kernel of $\ob$.

\begin{theorem}[Descent to the Kronecker factor]\label{thm:descent}
Let $V$ be a countable abelian group, and assume \textup{(E)} and \textup{(Z)}.
\begin{enumerate}[label=\textup{(\roman*)}]
\item For every $\varphi\in\cT(Y)$ there is $\varphi_0\in\cT(A^2)$ with $\varphi-\varphi_0\circ\pi\in\cT_0(Y)$, that is,
there are $\theta\in L^0(Y)$, $\nu_S\colon V\to L^0(Y_S)$ and $\nu_R\colon V\to L^0(Y_R)$ with
\[ \varphi(g;z)=\theta(T_gz)-\theta(z)+\nu_S(g;a)+\nu_R(g;r)+\varphi_0(g;x,y)\qquad(g\in V). \]
\item For $\varphi_0\in\cT(A^2)$, the map $\varphi_0\circ\pi$ belongs to $\cT(Y)$, $\ob(\varphi_0\circ\pi)=\ob(\varphi_0)$, and
$\varphi_0\circ\pi\in\cT_0(Y)$ if and only if $\varphi_0\in\cT_0(A^2)$. Thus the pull-back induces an isomorphism
$\cT(A^2)/\cT_0(A^2)\to\cT(Y)/\cT_0(Y)$, and $\ob(\varphi_0)=\ob(\varphi)$ in~\textup{(i)}. Moreover $\ob$
induces isomorphisms of $\cT(A^2)/\cT_0(A^2)$ and of $\cT(Y)/\cT_0(Y)$ onto $\Hm^3(A,\T)$.
\end{enumerate}
\end{theorem}

Thus the solutions of the type equation for the direction $T$, modulo $\cT_0$, are the same on $Y$
and on $A^2$, and they are classified by the class. Every class is the class of an explicit solution
(Lemma~\ref{lem:explicit}). For a strict cocycle $k$ which represents it, this is $k(\iota g,x,y)$. For
the cocycles of $G$ the cocycle identity restricts the class and gives the normal forms
(\S\S\ref{sec:Fp}--\ref{sec:Z}). When $V$ is a countable free abelian group and the group of
eigenvalues $\Lambda$ is torsion free, the companion paper \cite{III}
represents every class by an explicit solution $\langle C(y),g\rangle$, where $C$ is a finite sum of
elementary quasi-homomorphisms. In the two cases treated here, the descent also holds for the cocycles of
$G$: by Theorems~\ref{thm:Fp} and~\ref{thm:Z}, every $f\in\Typ_T(Y)$ is congruent modulo $\Lift(Y)$ to
the pull-back of the cocycle $\omega_B$, resp.\ $\sigma^C$, of $A^2$.

The proofs are organised as follows. Theorem~\ref{thm:base} is proved in \S\ref{sec:base}; part~(i)
of Theorem~\ref{thm:obst}, the pair equation, in \S\S\ref{sec:simp}--\ref{sec:pair};
part~(ii) of Theorem~\ref{thm:obst} in \S\S\ref{sec:descent}--\ref{sec:obst}, where the function
$\delta m$ of the pair equation is decomposed (\S\ref{ssec:descent}), and the class is defined
(\S\ref{ssec:classob}) and shown to be the obstruction (\S\ref{ssec:kronclass});
Theorem~\ref{thm:inverse}, which uses only Theorem~\ref{thm:obst}(ii) and Part~I, at
the end of \S\ref{sec:obst}; part~(iii) of Theorem~\ref{thm:obst} and Theorem~\ref{thm:descent} in
\S\ref{ssec:explicit}, after Lemma~\ref{lem:explicit}; Theorem~\ref{thm:split} in \S\ref{sec:Fp}; Theorem~\ref{thm:Fp} and
Proposition~\ref{prop:normone}(i),(ii) in \S\ref{sec:normal}; and Theorem~\ref{thm:Z},
Proposition~\ref{prop:normone}(iii) and Corollary~\ref{cor:classesZ} in \S\ref{sec:Z}. The example
for $V=\Z$ is treated in
\S\ref{sec:heis}. The normal form over $\Fp$ is obtained from \eqref{eq:exactT} and the cocycle
identities through the \emph{twisted sum} of three twisted cocycles of the invariant factors
(Proposition~\ref{thm:general}), which is available for every countable abelian group $V$. For
$V=\Z$, \S\ref{sec:Z} works instead with a strict cocycle which represents the class
(Proposition~\ref{prop:normalk}).
\section{The base}\label{sec:base}
We prove Theorem~\ref{thm:base} and fix coordinates on $Y$. For
a unitary representation $\mathcal U$ of a countable abelian group on a Hilbert space $\cH$
let $\cH_d$ be the closed span of the joint eigenvectors.

\begin{lemma}[Invariant vectors of tensor products]\label{lem:tensor}
Let $\mathcal U_1,\mathcal U_2$ be unitary representations of a countable abelian group on
Hilbert spaces $\cH_1,\cH_2$. Every $\mathcal U_1\otimes\mathcal U_2$-invariant vector of
$\cH_1\otimes\cH_2$ lies in $\cH_{1,d}\otimes\cH_{2,d}$, and $(\cH_1\otimes\cH_2)_d=\cH_{1,d}\otimes\cH_{2,d}$.
\end{lemma}
\begin{proof}
Identifying $\cH_1\otimes\cH_2$ with the Hilbert--Schmidt operators from $\ov{\cH_2}$ to $\cH_1$, an
invariant vector becomes an operator $\Theta$ which intertwines $\ov{\mathcal U_2}$ with $\mathcal U_1$.
The eigenspaces of the compact operators $\Theta^*\Theta$ and $\Theta\Theta^*$ for non-zero eigenvalues are
finite dimensional and invariant, hence spanned by joint eigenvectors; so are $(\ker\Theta)^\perp$ and
the closure of the range of $\Theta$, which gives the first assertion. For the second, an eigenvector
with character $\chi$ is invariant for $(\ov\chi\,\mathcal U_1)\otimes\mathcal U_2$, and $\ov\chi\,\mathcal U_1$
has the same joint eigenvectors as $\mathcal U_1$. This is the standard argument; see \cite{BR88}.
\end{proof}

\begin{lemma}[Invariant functions of products]\label{lem:prod}
Let $\Lambda\le\widehat V$ be a countable subgroup, $A=\widehat\Lambda$ and $\iota\colon V\to A$ the dual
homomorphism, and let $W_1,\dots,W_n$ be ergodic $V$-systems, each with Kronecker factor
$\sigma(\pi_i)$ for a factor map $\pi_i\colon W_i\to A$ onto the rotation by $\iota$. Then the
invariant $\sigma$-algebra of $W_1\times\dots\times W_n$ (product measure, diagonal action) is generated
by $\pi_i-\pi_1$, $2\le i\le n$, and its point spectrum is $\Lambda$.
\end{lemma}
\begin{proof}
By Lemma~\ref{lem:tensor} and induction, the discrete part of $L^2(W_1\times\dots\times W_n)$ is the
closed span of the functions $\prod_ie(\langle\lambda_i,\pi_i\rangle)$, $\lambda_i\in\Lambda$, which are
eigenfunctions with eigenvalue $\sum_i\lambda_i\in\Lambda$. The invariant functions lie in the
discrete part, and the orthogonal projection onto the invariant functions maps such a product
to itself if $\sum_i\lambda_i=0$ and to $0$ otherwise. If $\sum_i\lambda_i=0$, the product is
$\prod_{i\ge2}e(\langle\lambda_i,\pi_i-\pi_1\rangle)$.
\end{proof}

\begin{lemma}[Kronecker coordinates]\label{lem:kron}
Theorem~\ref{thm:base}\textup{(i), (ii)} holds.
\end{lemma}
\begin{proof}
\emph{Ergodicity.} A $T$-invariant function on $Y_S$ is invariant under $T$ and $S$, hence
constant by (E). Likewise for $Y_T$ and $Y_R$.

\emph{Eigenfunctions.} Let $\psi$ be an eigenfunction of one of the $V$-systems $Y_S$, $Y_T$,
$Y_R$. Then $|\psi|$ is invariant under the direction $D$ which fixes $\psi$ and under the action of
$V$ on $Y_D$. These generate $G$, so $|\psi|$ is constant by (E), and we normalise $|\psi|=1$.

\emph{Eigenvalues of $Y_S$.} Let $\psi\in L^\infty(Y_S)$ with $|\psi|=1$ and $\psi\circ T_g=e(\lambda(g))\,\psi$
for $g\in V$, where $\lambda\in\widehat V$. As $S$ fixes $\psi$, also $\psi\circ R_g=e(\lambda(g))\,\psi$. Hence
$\Delta_{R_g}\psi$ is constant, and $\psi$ is measurable with respect to
$\Isom_R(X|Y_T)=Z_{T,R}(X)=Y_R\vee Y_T$ by (K1), (K5) and (Z). By Lemma~\ref{lem:relind}, $Y_R$ and $Y_T$
are independent ($Y_T\wedge\cI(R)\subseteq\cI(G)$ is trivial), so $Y_R\vee Y_T$ is the product of the
$G$-systems $Y_R$ and $Y_T$, on which $T_gS_h$ acts through the actions of $V$ by $g+h$ on $Y_R$
and by $h$ on $Y_T$. Apply Lemma~\ref{lem:tensor} to the unitary representations of $G$ on
$L^2(Y_R)$ and on $L^2(Y_T)$ defined by these actions. The eigenvector $\psi$, whose character is
$(g,h)\mapsto\lambda(g)$, lies in the closed span of the products $\psi_1\otimes\psi_2$ of eigenfunctions
$\psi_1$ of $Y_R$ and $\psi_2$ of $Y_T$, with eigenvalues $\lambda_1$ and $\lambda_2$. The character of such a
product is $(g,h)\mapsto\lambda_1(g+h)+\lambda_2(h)$, and it equals $(g,h)\mapsto\lambda(g)$ if and only if
$\lambda_1=\lambda$ and $\lambda_2=-\lambda$. As eigenvectors with different characters are orthogonal and
$\psi\neq0$, such products exist: $\lambda$ is an eigenvalue of $Y_R$ and of $Y_T$. Thus the group of
eigenvalues of $Y_S$ is contained in those of $Y_R$ and of $Y_T$.

\emph{Symmetry.} The same argument applies to the other two invariant factors. An
eigenfunction of $Y_T$ with eigenvalue $\lambda$ satisfies $\psi\circ R_g=e(-\lambda(g))\,\psi$, so it is
measurable with respect to $\Isom_R(X|Y_S)=Y_S\vee Y_R$, on which $T_gS_h$ acts by $g$ on $Y_S$ and by
$g+h$ on $Y_R$. The characters of the products are $(g,h)\mapsto\lambda_1(g)+\lambda_2(g+h)$, and so $-\lambda$
is an eigenvalue of $Y_S$ and $\lambda$ one of $Y_R$. An eigenfunction of $Y_R$ with eigenvalue $\lambda$
satisfies $\psi\circ S_h=e(\lambda(h))\,\psi$, so it is measurable with respect to
$\Isom_S(X|Y_T)=Y_S\vee Y_T$, on which $T_gS_h$ acts by $g$ on $Y_S$ and by $h$ on $Y_T$. Hence $\lambda$ is an
eigenvalue of $Y_S$ and of $Y_T$. Thus the three eigenvalue groups coincide; call the common
group $\Lambda$. It is countable, as $L^2(\mu)$ is separable.

\emph{Coordinates.} By the Halmos--von Neumann theorem for actions of countable abelian groups
\cite{Ma64,HvN42} there are equivariant maps $x,y$ from $Y_S$ and $Y_T$ onto the rotation of $A$ by
$\iota$ which generate the Kronecker factors of $Y_S$ and $Y_T$. Put $s:=x+y$. Then
$s(T_gS_hw)=s(w)+\iota(g+h)$. Thus $s$ is $R$-invariant, that is, $Y_R$-measurable, and
$s\circ T_g=s+\iota(g)$. Hence $e(\langle\lambda,s\rangle)$ is an eigenfunction of $Y_R$ with eigenvalue
$\lambda$, for every $\lambda\in\Lambda$. As the eigenvalues of the ergodic system $Y_R$ are simple and
form the group $\Lambda$, these functions span the eigenfunctions of $Y_R$, and $\sigma(s)$ is the
Kronecker factor of $Y_R$. As $s\circ T_g=s+\iota(g)$ and $T_g$ preserves the measure, the law of $s$ is
invariant under the dense subgroup $\iota(V)$, so it is the Haar measure of $A$.
\end{proof}

Let $m_S,m_T,m_R$ be the measures of $Y_S,Y_T,Y_R$, and $m_R=\int m_R^t\,dm_A(t)$ the
disintegration over $s$. As $Y_S\to\sigma(x)$ is an extension of ergodic systems, almost all its
fibre measures are isomorphic: the isomorphism type of the fibre measure over $t\in A$, which is
determined by the masses of its atoms, is a Borel function of $t$, invariant under the rotations by
$\iota(V)$. A measurable choice of isomorphisms of the fibre measures with a fixed space (Rokhlin;
see \cite[Theorem~3.18]{Gl03}) gives $Y_S\cong A\times F_S$ with a product measure $m_A\otimes\nu_S$ and
$x$ the first coordinate, and likewise $Y_T\cong A\times F_T$, $Y_R\cong A\times F_R$. We fix such
\emph{Rokhlin coordinates}, in which $V$ acts by skew products over the rotation of $A$:
\[ a=(x,f_S),\qquad b=(y,f_T),\qquad r=(s,f_R) . \]

\begin{lemma}[The structure of $Y$]\label{lem:strY}
\begin{enumerate}[label=\textup{(\alph*)}]
\item $Y_S$ and $Y_T$ are independent, and $Y_R$ is relatively independent of $Y_S\vee Y_T$
over $\sigma(s)$. Thus the points $z=(a,b,r)$ of $Y$ have the law
$m_Y(da,db,dr)=m_S(da)\,m_T(db)\,m_R^{x(a)+y(b)}(dr)$, and
$z\mapsto(x,y,f_S,f_T,f_R)$ is an isomorphism of $Y$ onto $A^2\times F_S\times F_T\times F_R$ with the
product measure, in which $s=x+y$.
\item $T_g(a,b,r)=(ga,b,gr)$, $S_h(a,b,r)=(a,hb,hr)$ and $R_g(a,b,r)=(ga,(-g)b,r)$.
\item $\cI_Y(D)=Y_D$ for each direction $D$.
\end{enumerate}
\end{lemma}
\begin{proof}
(a) $Y_S$ and $Y_T$ are independent by Lemma~\ref{lem:relind}, since $Y_T\wedge\cI(S)\subseteq\cI(G)$ is
trivial. $R$ acts on $Y_S\vee Y_T\cong Y_S\times Y_T$ by $g\times(-g)$, and the invariant $\sigma$-algebra
of this action is $\sigma(x+y)$ by Lemma~\ref{lem:prod} (with the Kronecker maps $x$ and $-y$). By
Lemma~\ref{lem:relind}, $Y_R$ is relatively independent of $Y_S\vee Y_T$ over
$(Y_S\vee Y_T)\wedge\cI(R)=\sigma(x+y)=\sigma(s)$. (b) is the definition of the actions on the invariant
factors, and (c) holds because $Y_D\subseteq Y$: $\cI_Y(D)=Y\wedge\cI_X(D)=Y_D$.
\end{proof}

\begin{proof}[Proof of Theorem~\ref{thm:base}]
(i) and (ii) are Lemma~\ref{lem:kron}, and (iii) is Lemma~\ref{lem:strY}(a).
\end{proof}

\section{The simplices of the fibres of \texorpdfstring{$Y\to Y_S$}{Y -> Y\_S}}\label{sec:simp}

From now on $X$ is a system as in \S\ref{sec:results}, and (E) and (Z) hold. Let $m_Y=\int\mu_a\,dm_S(a)$ be the disintegration of the measure of $Y$ over $Y_S$. For $n\ge0$ let
\begin{gather*}
X_n:=\bigl\{\bz=(z_0,\dots,z_n)\in Y^{n+1}:\ z_0,\dots,z_n\text{ have the same }Y_S\text{-coordinate}\bigr\},\\
\mu_n:=\int\mu_a^{\otimes(n+1)}\,dm_S(a),
\end{gather*}
the $(n+1)$-fold relatively independent self-joining of $Y$ over $Y_S$, with the diagonal
action of $G$. Thus $X_0=Y$. Its points are the \emph{$n$-simplices} of the fibres. We write
$z_i=(a,b_i,r_i)$ and
\[ x:=x(a),\qquad y_i:=y(b_i),\qquad s_i:=s(r_i)=x+y_i . \]
For $0\le i\le n+1$ the map $\partial_i\colon X_{n+1}\to X_n$ which omits $z_i$ is a factor map of
$G$-systems. Let
\[ \fB_n:=\sigma(b_0,\dots,b_n),\qquad\fR_n:=\sigma(r_0,\dots,r_n),\qquad
\fU_n:=\sigma(y_i-y_0:\ 1\le i\le n), \]
$\sigma$-algebras on $X_n$. Note that $\fU_0$ is trivial, and that $y_i-y_0=s_i-s_0$.

Below, the systems $X_n$ are used only for $n\le4$: the obstruction of \S\ref{sec:obst} is a
class in degree three, and the cocycle identity of a cochain of degree three is an identity on
$X_4$. Part~(d) of the following lemma is used only for $n\le2$. The proofs are the same
for all $n$.

\begin{lemma}[The simplices]\label{lem:simp}
Let $n\ge0$.
\begin{enumerate}[label=\textup{(\alph*)}]
\item In Rokhlin coordinates, $\bz\mapsto(x,f_S;(y_i,f_T^i,f_R^i)_{0\le i\le n})$ is an isomorphism
of $(X_n,\mu_n)$ onto $A\times F_S\times(A\times F_T\times F_R)^{n+1}$ with the product measure. In
particular $(b_0,\dots,b_n)$ has the law $m_T^{\otimes(n+1)}$ and $(r_0,\dots,r_n)$ has the law
$m_R^{\otimes(n+1)}$. Moreover $\bz\mapsto(a,r_0,\dots,r_n,f_T^0,\dots,f_T^n)$ is an isomorphism of $X_n$
onto $(Y_S\times Y_R^{n+1})\times F_T^{n+1}$ with the product measure, which carries $T_g$ to
$(g\times g\times\dots\times g)\times\mathrm{id}$; and $\bz\mapsto(a,b_0,\dots,b_n,f_R^0,\dots,f_R^n)$ is an
isomorphism onto $(Y_S\times Y_T^{n+1})\times F_R^{n+1}$ which carries $R_g$ to
$(g\times(-g)\times\dots\times(-g))\times\mathrm{id}$.
\item $\cI_{X_n}(T)=\fB_n$ and $\cI_{X_n}(R)=\fR_n$.
\item $\fB_n\wedge\fR_n=\cI_{X_n}(G)=\fU_n$.
\item \textup{(Exact solutions.)} If $F\in L^0(X_n)$ and $\Delta_{T_g}F$ is $\fR_n$-measurable for
every $g\in V$, then $F\in L^0(\fB_n)+L^0(\fR_n)$.
\end{enumerate}
\end{lemma}
\begin{proof}
(a) By Lemma~\ref{lem:strY}(a), under $\mu_a$ the pair $(b,r)$ has the law
$m_T(db)\,m_R^{x(a)+y(b)}(dr)$; in Rokhlin coordinates, $(y,f_T,f_R)$ has the law
$m_A\otimes\nu_T\otimes\nu_R$ and $r=(x(a)+y,f_R)$. This gives the first isomorphism. The maps
$(x,y_0,\dots,y_n)\mapsto(x,x+y_0,\dots,x+y_n)$ and $(x,y_0,\dots,y_n)\mapsto(y_0,\dots,y_n)$ carry Haar
measure to Haar measure. This gives the laws of $(r_i)_i$ and of $(b_i)_i$ and the other two
isomorphisms, and the actions are those of Lemma~\ref{lem:strY}(b), applied to each $z_i$.

(b) By (a) and Lemma~\ref{lem:meas}, $\cI_{X_n}(T)$ is generated by the coordinates
$f_T^i$ and by the invariant $\sigma$-algebra of the product $Y_S\times Y_R^{n+1}$, which is
generated by $s_i-x=y_i$, $0\le i\le n$, by Lemma~\ref{lem:prod}; and
$\sigma(y_i,f_T^i:i\le n)=\fB_n$. Likewise $\cI_{X_n}(R)$ is generated by the $f_R^i$ and by the
invariant $\sigma$-algebra of $Y_S\times Y_T^{n+1}$ under $g\times(-g)\times\dots\times(-g)$. The Kronecker maps
of the factors are $x$ and $-y_i$, so by Lemma~\ref{lem:prod} this $\sigma$-algebra is generated
by $x+y_i=s_i$, and $\sigma(s_i,f_R^i:i\le n)=\fR_n$.

(c) By (b), a function which is measurable with respect to $\fB_n$ and to $\fR_n$ is
invariant under $T$ and $R$, hence under $G$; conversely $y_i-y_0=s_i-s_0$ is measurable with
respect to both. A $G$-invariant function is a function of $(b_0,\dots,b_n)$ which is invariant
under the diagonal action of $S$ on $Y_T^{n+1}$, and by (a) and Lemma~\ref{lem:prod} the
invariant $\sigma$-algebra of this action is generated by $y_i-y_0$, $1\le i\le n$.

(d) Fix a Borel version of $F$. Let
\[ \widetilde X_n:=(Y_S\times F_T^{n+1})\times(Y_S\times F_T^{n+1})\times Y_R^{n+1}\ni(a,\bff_T;\,a',\bff'_T;\,\br) , \]
with the product measure, and let $T_g$ act by $g$ on $a$, on $a'$ and on each $r_i$, and
trivially on $\bff_T,\bff'_T$. By (a) the maps $p,p'\colon\widetilde X_n\to X_n$, given by
$p:=(a,\br,\bff_T)$ and $p':=(a',\br,\bff'_T)$ in the coordinates $(a,r_0,\dots,r_n,f_T^0,\dots,f_T^n)$
of the second isomorphism of (a), are measure preserving and commute with $T$. As $p$ and $p'$ have the same $\fR_n$-coordinates
$\br$, the function $\Phi:=F\circ p-F\circ p'$ satisfies
$\Delta_{T_g}\Phi=(\Delta_{T_g}F)\circ p-(\Delta_{T_g}F)\circ p'=0$: it is $T$-invariant. By
Lemma~\ref{lem:prod}, applied to the product $Y_S\times Y_S\times Y_R^{n+1}$, and
Lemma~\ref{lem:meas}, $\Phi$ is a function of $(x'-x,\ s_0-x,\dots,s_n-x,\ \bff_T,\bff'_T)$, where
$x=x(a)$, $x'=x(a')$, $s_i=s(r_i)$. Put
\[ y_0:=s_0-x,\qquad y_0':=s_0-x',\qquad u_i:=s_i-s_0\ (1\le i\le n),\qquad\bu:=(u_1,\dots,u_n). \]
Then $(x,x',s_0,\dots,s_n)\mapsto(y_0,y_0',s_0,\bu)$ is an automorphism of $A^{n+3}$, the coordinates
\[ (y_0,f_S,\bff_T)\,;\quad(y_0',f_S',\bff'_T)\,;\quad(s_0,\bu,\bff_R) \]
of $\widetilde X_n$ are independent, and $x'-x=y_0-y_0'$, $s_i-x=y_0+u_i$. Thus
$\Phi=\widehat\Phi(y_0,y_0',\bu,\bff_T,\bff'_T)$ almost everywhere. By Fubini's theorem there is a
value $(y_*,f_S^*,\bff_T^*)$ of the second group of coordinates such that
\[ F\bigl(p(\tilde z)\bigr)=F\bigl((s_0-y_*,f_S^*),\,\br,\,\bff_T^*\bigr)+\widehat\Phi(y_0,y_*,\bu,\bff_T,\bff_T^*) \]
for almost every value of the first and third groups, where $\tilde z\in\widetilde X_n$ is the point
with these coordinates. The first term on the right is a
measurable function of $\br=(s_0,s_0+\bu,\bff_R)$, and the second is a measurable function of
$(y_0,\bu,\bff_T)$, that is, of $(b_0,\dots,b_n)$; and $p(\tilde z)$ is a point of $X_n$ with these
coordinates $\br$ and $(b_i)_i$, whose law is $\mu_n$.
\end{proof}

Part (d) is the analogue, on the simplices, of Lemma~\ref{lem:pairexact} for the pair $(T,R)$.
Its proof is a doubling argument of the kind used in the proof of
\cite[Theorem~6.6]{Zi02}, \cite[Theorem~3.6]{Zi07}. By (c), $X_n$ is not ergodic for $n\ge1$ unless $A$ is trivial.

\emph{The complexes.} For $n\ge0$ and $F\in L^0(X_n)$ let
\[ \delta F:=\sum_{i=0}^{n+1}(-1)^i\,F\circ\partial_i\ \in L^0(X_{n+1}),\quad\text{i.e.}\quad
(\delta F)(z_0,\dots,z_{n+1})=\sum_{i=0}^{n+1}(-1)^iF(z_0,\dots,\widehat{z_i},\dots,z_{n+1}) . \]
Then $\delta\delta=0$, and $\delta$ commutes with the diagonal action of $G$. Let
\[ C_T^n:=L^0(\fB_n),\qquad C_R^n:=L^0(\fR_n),\qquad K^n:=L^0(\fU_n)=C_T^n\cap C_R^n,\qquad C^n:=C_T^n+C_R^n\subseteq L^0(X_n) \]
(Lemma~\ref{lem:simp}(c)). The map $\delta$ takes each of these groups for $n$ into the corresponding group
for $n+1$. In this notation, Lemma~\ref{lem:simp}(d) says that $F\in C^n$ if $\Delta_{T_g}F\in C_R^n$ for
all $g\in V$. For $\varphi\colon V\to L^0(Y)$ and $\bz=(z_0,z_1)\in X_1$ let
$\dS\varphi(g;\bz):=\varphi(g;z_1)-\varphi(g;z_0)$ be the difference of $\varphi(g;\cdot)$ along the pair $\bz$. Hence
$\dS\varphi(g;\cdot)=\delta(\varphi(g;\cdot))$, and $\delta(\dS\varphi(g;\cdot))=0$ on $X_2$.

The complexes $C_T^\bullet$ and $C_R^\bullet$ are the complexes of the functions on the powers of $Y_T$
and of $Y_R$ (Lemma~\ref{lem:simp}(a)). The following lemma, used in Propositions~\ref{prop:pair}
and~\ref{prop:integrate},
says that a cochain whose alternating sum over faces vanishes is the alternating sum of a cochain
with one variable less, obtained by fixing one variable at a base point.

\begin{lemma}[Base points]\label{lem:basepoint}
Let $(P,\pi)$ and $(Q,\kappa)$ be standard probability spaces, let $n\ge0$, and let
$F\colon P\times Q^{n+1}\to\T$ be measurable with
\[ \sum_{i=0}^{n+1}(-1)^iF(p,q_0,\dots,\widehat{q_i},\dots,q_{n+1})=0 \]
for almost every $(p,q_0,\dots,q_{n+1})$, with respect to $\pi\otimes\kappa^{\otimes(n+2)}$. Then, for
$\kappa$-almost every $q_*\in Q$, the map $F'(p,q_0,\dots,q_{n-1}):=F(p,q_*,q_0,\dots,q_{n-1})$ satisfies
\[ F(p,q_0,\dots,q_n)=\sum_{i=0}^n(-1)^iF'(p,q_0,\dots,\widehat{q_i},\dots,q_n) \]
for almost every $(p,q_0,\dots,q_n)$. For $n=0$ this says that $F(p,q_0)=F(p,q_*)$ does not depend
on $q_0$, and for $n=1$ that $F(p,q_0,q_1)=m(p,q_1)-m(p,q_0)$ with $m(p,q):=F(p,q_*,q)$.
\end{lemma}
\begin{proof}
By Fubini's theorem, the following holds for almost every $q_*\in Q$: for almost every
$(p,q_0,\dots,q_n)$ the hypothesis holds at the point $(p,q_*,q_0,\dots,q_n)$, where it reads
\[ F(p,q_0,\dots,q_n)-\sum_{i=0}^n(-1)^iF(p,q_*,q_0,\dots,\widehat{q_i},\dots,q_n)=0 . \qedhere \]
\end{proof}

\section{The pair equation}\label{sec:pair}

In this section we prove part~(i) of Theorem~\ref{thm:obst}: the type equation for the direction
$T$ is equivalent to the pair equation (Proposition~\ref{prop:pair}). The proof is a doubling
argument, in the coordinates of Lemma~\ref{lem:simp}(a): the function $\Psi$ of the type equation
is turned into a $T$-invariant function on a further product, whose invariant functions are
known by Lemma~\ref{lem:prod}, and the identities which result are solved by fixing one of the
variables at a generic value (Lemma~\ref{lem:basepoint}).

By Lemma~\ref{lem:strY}(c), $\mu^{[1]}_S(Y)=m_Y\times_{Y_S}m_Y=\mu_1$, and by Lemma~\ref{lem:simp}(b)
the $\sigma$-algebra of the $R^\Delta$-invariant sets of $(X_1,\mu_1)$ is $\fR_1$. Hence, by
Definition~\ref{def:cubes},
\begin{equation}\label{eq:Tcube}
C_T(Y)=\bigl(Y^{[2]},\mu^{[2]}_{S,R}(Y)\bigr)=X_1\times_{\fR_1}X_1 ,
\end{equation}
where the point $(\bz,\bz')$ with $\bz=(z_0,z_1)$, $\bz'=(z_0',z_1')$ has the vertices
$z_{00}=z_0$, $z_{10}=z_1$, $z_{01}=z_0'$, $z_{11}=z_1'$: two $S$-edges with the same
$Y_R$-coordinates $(r_0,r_1)$. For $\varphi\colon V\to L^0(Y)$, with $\dS\varphi$ as in \S\ref{sec:simp},
\begin{equation}\label{eq:boxd}
\square_T\varphi(g;(\bz,\bz'))=\dS\varphi(g;\bz')-\dS\varphi(g;\bz)\qquad\text{on }C_T(Y) .
\end{equation}

\begin{proposition}[Pair equation]\label{prop:pair}
Theorem~\ref{thm:obst}\textup{(i)} holds: $\varphi\in\cT(Y)$ if and only if there are
$m\in L^0(X_1)$ and $\sigma\colon V\to L^0(\fR_1)$ with
$\dS\varphi(g;\cdot)=\sigma(g;\cdot)+\Delta_{T_g}m$ for all $g\in V$.
\end{proposition}
\begin{proof}
If $\dS\varphi(g;\cdot)=\sigma(g;\cdot)+\Delta_{T_g}m$, then by \eqref{eq:boxd}, as
$\sigma(g;\bz')=\sigma(g;\bz)$ on $X_1\times_{\fR_1}X_1$, $\square_T\varphi$ is the coboundary of
$(\bz,\bz')\mapsto m(\bz')-m(\bz)$.

Conversely let $\square_T\varphi(g;\cdot)=\Delta_{T_g}\Psi$ with $\Psi\in L^0(C_T(Y))$. We work with Borel
versions of the functions which occur. For $k\ge1$ let
$X_1^{(k)}$ be the $k$-fold relatively independent self-joining of $X_1$ over $\fR_1$, with
points $(\bz^0,\dots,\bz^{k-1})$. Hence $X_1^{(2)}=C_T(Y)$.

\emph{Step 1: the structure of $X_1^{(k)}$.} By Lemma~\ref{lem:simp}(a), in the coordinates
$\varrho:=(r_0,r_1)$ and $\xi:=(a,f_T^0,f_T^1)$ the system $X_1$ is the product of $Y_R\times Y_R$ and
of $\Xi:=Y_S\times F_T\times F_T$, with the product measure, and $\fR_1=\sigma(\varrho)$. Hence
$X_1^{(k)}\cong(Y_R\times Y_R)\times\Xi^k$ with the product measure, with points
$(\varrho;\xi^0,\dots,\xi^{k-1})$; and $T_g$ acts by $g$ on $r_0$, $r_1$ and on the coordinates
$a^j$ of $\xi^j$, and trivially on the coordinates $f_T^{i,j}$. By Lemma~\ref{lem:prod} for the
product $Y_R\times Y_R\times Y_S^k$ and Lemma~\ref{lem:meas}, the $T$-invariant $\sigma$-algebra of
$X_1^{(k)}$ is generated by
\[ u:=s_1-s_0\qquad\text{and}\qquad\eta^j:=(s_0-x^j,\ f_T^{0,j},\ f_T^{1,j})\quad(0\le j<k), \]
where $x^j=x(a^j)$; note that $s_0-x^j=y(b_0^j)$. The map
$(s_0,s_1,x^0,\dots,x^{k-1})\mapsto(u,s_0-x^0,\dots,s_0-x^{k-1})$ is a surjective homomorphism
$A^{k+2}\to A^{k+1}$. Hence $u,\eta^0,\dots,\eta^{k-1}$ are independent, $u$ is Haar distributed on
$A$, and the $\eta^j$ have the same law $m_A\otimes\nu_T\otimes\nu_T$.

\emph{Step 2: a $T$-invariant $2$-cocycle.} On $X_1^{(3)}$ let
\[ \kappa(\bz,\bz',\bz''):=\Psi(\bz,\bz')+\Psi(\bz',\bz'')-\Psi(\bz,\bz'') . \]
The three projections $X_1^{(3)}\to X_1^{(2)}$ are factor maps, and by \eqref{eq:boxd}
$\Delta_{T_g}\kappa=[\dS\varphi(g;\bz')-\dS\varphi(g;\bz)]+[\dS\varphi(g;\bz'')-\dS\varphi(g;\bz')]-[\dS\varphi(g;\bz'')-\dS\varphi(g;\bz)]=0$.
Thus $\kappa$ is $T$-invariant, and by Step~1, $\kappa=\tilde\kappa(u;\eta,\eta',\eta'')$. On $X_1^{(4)}$ we have
identically
$\kappa(\bz',\bz'',\bz''')-\kappa(\bz,\bz'',\bz''')+\kappa(\bz,\bz',\bz''')-\kappa(\bz,\bz',\bz'')=0$. Hence by Step~1 for
$k=4$,
\[ \tilde\kappa(u;\eta',\eta'',\eta''')-\tilde\kappa(u;\eta,\eta'',\eta''')+\tilde\kappa(u;\eta,\eta',\eta''')-\tilde\kappa(u;\eta,\eta',\eta'')=0 \]
for almost every $(u,\eta,\eta',\eta'',\eta''')$ with respect to the product measure. By
Lemma~\ref{lem:basepoint}, with $n=2$, $u$ in the role of $p$ and the $\eta$'s in that of the $q$'s,
there is a measurable $\tilde\beta$ with
\[ \tilde\kappa(u;\eta,\eta',\eta'')=\tilde\beta(u;\eta,\eta')+\tilde\beta(u;\eta',\eta'')-\tilde\beta(u;\eta,\eta'') . \]
Let $\beta(\bz,\bz'):=\tilde\beta(u;\eta(\bz),\eta(\bz'))$, a $T$-invariant function on $X_1^{(2)}$, and
$\Psi':=\Psi-\beta$. Then $\Delta_{T_g}\Psi'=\Delta_{T_g}\Psi$, and
\begin{equation}\label{eq:addPsi}
\Psi'(\bz,\bz')+\Psi'(\bz',\bz'')=\Psi'(\bz,\bz'')\qquad\text{almost everywhere on }X_1^{(3)} .
\end{equation}

\emph{Step 3: integration.} In the coordinates of Step~1, \eqref{eq:addPsi} holds for almost
every $(\varrho;\xi,\xi',\xi'')$. By Lemma~\ref{lem:basepoint}, with $n=1$, $\varrho$ in the role of $p$
and the $\xi$'s in that of the $q$'s, there is a measurable function $m(\varrho,\xi)$ on
$X_1=(Y_R\times Y_R)\times\Xi$ with $\Psi'(\varrho;\xi,\xi')=m(\varrho,\xi')-m(\varrho,\xi)$ almost everywhere;
that is, $\Psi'(\bz,\bz')=m(\bz')-m(\bz)$ almost everywhere on $X_1^{(2)}$. Therefore, by
\eqref{eq:boxd},
\[ \dS\varphi(g;\bz')-\dS\varphi(g;\bz)=\Delta_{T_g}\Psi'(\bz,\bz')=\Delta_{T_g}m(\bz')-\Delta_{T_g}m(\bz) . \]
So $\sigma(g;\cdot):=\dS\varphi(g;\cdot)-\Delta_{T_g}m$ takes the same value at $\bz$ and at $\bz'$,
almost everywhere on $X_1\times_{\fR_1}X_1$. Hence it is $\fR_1$-measurable by
Lemma~\ref{lem:diag}.
\end{proof}

The pair equation says that, on the pairs of points of one fibre of $Y\to Y_S$, the difference
$\varphi(g;z_1)-\varphi(g;z_0)$ of the $T$-part is cohomologous, under $T$, to a function
$\sigma(g;r_0,r_1)$ of the $Y_R$-coordinates. Only the type equation for the direction $T$ is used.

\section{The Kronecker factor}\label{sec:descent}

In this section we describe the Kronecker factor $A^2$ and its type equation, and we decompose the
function $\delta m$ of the pair equation (Lemma~\ref{lem:decomp}).

\subsection{The system \texorpdfstring{$A^2$}{A x A}}\label{ssec:kronsys}
\begin{lemma}[The Kronecker base]\label{lem:A2}
Let $V$ be a countable abelian group, $\Lambda\le\widehat V$ a countable subgroup,
$A:=\widehat\Lambda$, and $\iota\colon V\to A$ the dual homomorphism. The rotation
$T_gS_h(x,y):=(x+\iota g,y+\iota h)$ of $G$ on $A^2$, with Haar measure, satisfies \textup{(E)} and
\textup{(Z)}. Its invariant factors are $Y_S=\sigma(x)$, $Y_T=\sigma(y)$, $Y_R=\sigma(x+y)$, so that
$Y=A^2$; and its group of eigenvalues and its Kronecker maps are $\Lambda$ and $x$, $y$, $x+y$.
\end{lemma}
\begin{proof}
$\iota(V)$ is dense in $A$, as a character $\lambda\in\Lambda$ of $A$ which vanishes on $\iota(V)$ is
zero. Hence a character $(\lambda_1,\lambda_2)\in\Lambda^2$ of $A^2$ is invariant under all $T_g$, under all
$S_h$, or under all $R_g=T_gS_{-g}$, if and only if $\lambda_1=0$, $\lambda_2=0$, or $\lambda_1=\lambda_2$. This
gives the ergodicity and the invariant factors. (Z) holds because any two of $x$, $y$, $x+y$
generate the $\sigma$-algebra of $A^2$. The rotation of $V$ on $A$ by $\iota$ has the group of
eigenvalues $\Lambda$.
\end{proof}

For a system $X$ as in \S\ref{sec:results}, the Kronecker maps $(x,y)\colon X\to A^2$ generate the
Kronecker factor of the $G$-system $X$, which explains the name. Indeed, let $\psi$ be an
eigenfunction of $G$ on $X$. By (E), $|\psi|$ is constant, and we normalise $|\psi|=1$. As
$\Delta_{T_g}\psi$ is constant, $\psi$ is measurable with respect to $\Isom_T(X|Y_S)=Z_{T,S}(X)=Y_S\vee Y_T$, by
(K1), (K5) and (Z). As $Y_S$ and $Y_T$ are independent (Lemma~\ref{lem:strY}(a)), Lemma~\ref{lem:tensor}
shows that $\psi$ lies in the closed span of the products of eigenfunctions of $Y_S$ and of $Y_T$,
which are functions of $x$ and of $y$ (Lemma~\ref{lem:kron}).

For this system $Y=A^2$, and
\[ T_g(x,y)=(x+\iota g,\,y),\qquad S_h(x,y)=(x,\,y+\iota h),\qquad R_g(x,y)=(x+\iota g,\,y-\iota g) . \]
The $Y_S$-, $Y_T$- and $Y_R$-coordinates of $(x,y)$ are $x$, $y$ and $x+y$, and all measures are Haar
measures. Its $n$-simplices are the tuples $(x;y_0,\dots,y_n)$ of the points $(x,y_0),\dots,(x,y_n)$ of
one fibre of $Y\to Y_S$, that is, the points of $A\times A^{n+1}$. The map $T_g$ adds $\iota g$ to $x$ and to every
$s_i:=x+y_i$, and fixes the $y_i$. Here $C_T^n$, $C_R^n$ and $K^n$ consist of the
functions of $(y_0,\dots,y_n)$, of $(s_0,\dots,s_n)$ and of the differences $v_i:=y_i-y_{i-1}=s_i-s_{i-1}$,
$1\le i\le n$. By \eqref{eq:Tcube}, the cube $C_T(A^2)$ consists of the pairs of pairs $(x;y_0,y_1)$ and
$(x';y_0',y_1')$ with $x'+y_i'=x+y_i$, with the Haar measure of this group, as the relatively
independent square of the Haar measure of a compact group over the $\sigma$-algebra of a quotient
group is the Haar measure of the fibre product. Writing $x'=x+u$, $y_0=y$ and $y_1=y+u'$, these are
the parallelograms
\[ z_{00}=(x,y),\qquad z_{10}=(x,y+u'),\qquad z_{01}=(x+u,y-u),\qquad z_{11}=(x+u,y-u+u'), \]
with $(x,y,u,u')$ Haar distributed on $A^4$, on which $T_g$ acts by $x\mapsto x+\iota g$. Thus, by
Definition~\ref{def:T}, a map $\varphi\colon V\to L^0(A^2)$ belongs to $\cT(A^2)$ if and only if there is a
measurable $\Psi\colon A^4\to\T$ with
\begin{equation}\label{eq:typekron}
\begin{split}
&\varphi(g;x,y)-\varphi(g;x,y+u')-\varphi(g;x+u,y-u)+\varphi(g;x+u,y-u+u')\\
&\qquad=\Psi(x+\iota g,y,u,u')-\Psi(x,y,u,u')
\end{split}
\end{equation}
for all $g\in V$ and almost every $(x,y,u,u')\in A^4$. This is the \emph{Kronecker type equation}. As
$X_1=A\times A^2$ and $\fR_1=\sigma(s_0,s_1)$, Proposition~\ref{prop:pair} for this system reads as
follows.

\begin{corollary}[The pair equation for $A\times A$]\label{cor:kronpair}
A map $\varphi\colon V\to L^0(A^2)$ belongs to $\cT(A^2)$ if and only if there are measurable functions
$m\colon A\times A^2\to\T$ and $\sigma(g;\cdot)\colon A^2\to\T$, $g\in V$, with
\begin{equation}\label{eq:PEkron}
\varphi(g;x,y_1)-\varphi(g;x,y_0)=\sigma(g;x+y_0,x+y_1)+m(x+\iota g;y_0,y_1)-m(x;y_0,y_1)
\end{equation}
for all $g\in V$ and almost every $(x,y_0,y_1)\in A^3$.
\end{corollary}

\subsection{The decomposition of \texorpdfstring{$\delta m$}{delta m}}\label{ssec:descent}
Let $\varphi\in\cT(Y)$. By Proposition~\ref{prop:pair} there is a pair $(m,\sigma)$ with
$m\in L^0(X_1)$, $\sigma\colon V\to L^0(\fR_1)$ and
\begin{equation}\label{eq:PE2}
\dS\varphi(g;\cdot)=\sigma(g;\cdot)+\Delta_{T_g}m\qquad(g\in V).
\end{equation}
Let $c:=\delta m\in L^0(X_2)$, that is, $c(z_0,z_1,z_2)=m(z_1,z_2)-m(z_0,z_2)+m(z_0,z_1)$.

\begin{lemma}\label{lem:decomp}
$\Delta_{T_g}c=-\delta(\sigma(g;\cdot))\in C_R^2$ for all $g\in V$. Hence $c\in C^2$, that is, $c=c_T+c_R$
with $c_T\in C_T^2$ and $c_R\in C_R^2$.
\end{lemma}
\begin{proof}
The faces commute with $T$. Hence by \eqref{eq:PE2},
$\Delta_{T_g}c=\delta(\Delta_{T_g}m)=\delta(\dS\varphi(g;\cdot))-\delta(\sigma(g;\cdot))=-\delta(\sigma(g;\cdot))$, which
is $\fR_2$-measurable. By Lemma~\ref{lem:simp}(d), $c\in C_T^2+C_R^2$.
\end{proof}

For $Y=A^2$, \eqref{eq:PE2} is \eqref{eq:PEkron}, and $c_T$ and $c_R$ are functions of $(y_0,y_1,y_2)$ and
of $(s_0,s_1,s_2)$.
\section{The obstruction class and the inverse theorem}\label{sec:obst}

In this section we define the class $\ob(\varphi)\in\Hm^3(A,\T)$ of a map $\varphi\in\cT(Y)$
(Definition~\ref{def:ob}), and we show that it is the obstruction to solving the type equation in the
form \eqref{eq:exactT} (Proposition~\ref{prop:integrate}). This is part~(ii) of
Theorem~\ref{thm:obst}. The inverse theorem,
Theorem~\ref{thm:inverse}, follows in \S\ref{ssec:proofinverse}. As in
\S\S\ref{sec:simp}--\ref{sec:descent}, $V$ is an arbitrary countable abelian group and (E) and (Z)
hold.

\subsection{Measurable cohomology of \texorpdfstring{$A$}{A}}\label{ssec:Hm}
For a compact metrizable abelian group $A$ and the trivial $A$-module $\T$, Moore's measurable
cohomology groups $\Hm^n(A,\T)$ \cite{Mo76} are the cohomology groups of the complex of the
groups $L^0(A^n,\T)$ of the measurable maps $A^n\to\T$ modulo Haar null sets, $n\ge0$, with the
differential
\begin{multline}\label{eq:deltaA}
(\delta_Ak)(v_1,\dots,v_{n+1}):=k(v_2,\dots,v_{n+1})+\sum_{i=1}^n(-1)^ik(v_1,\dots,v_i+v_{i+1},\dots,v_{n+1})\\
+(-1)^{n+1}k(v_1,\dots,v_n) .
\end{multline}
By \cite[Part~III, Theorem~5]{Mo76}, they coincide with the groups defined by everywhere defined
Borel cochains. A \emph{measurable $n$-cocycle} is an element $k\in L^0(A^n,\T)$ with $\delta_Ak=0$.
The group which matters below is $\Hm^3(A,\T)$. A class of $\Hm^3(A,\T)$ is represented by a measurable
map $k\colon A^3\to\T$ with
\[ k(v_2,v_3,v_4)-k(v_1+v_2,v_3,v_4)+k(v_1,v_2+v_3,v_4)-k(v_1,v_2,v_3+v_4)+k(v_1,v_2,v_3)=0 \]
for almost every $(v_1,\dots,v_4)\in A^4$, and the class vanishes if and only if there is a
measurable map $q\colon A^2\to\T$ with
\[ k(v_1,v_2,v_3)=q(v_2,v_3)-q(v_1+v_2,v_3)+q(v_1,v_2+v_3)-q(v_1,v_2) \]
for almost every $(v_1,v_2,v_3)\in A^3$.

\subsection{The class \texorpdfstring{$\ob(\varphi)$}{o(phi)}}\label{ssec:classob}
The complex $K^\bullet$ of \S\ref{sec:simp} is the complex of the measurable cochains of $A$:

\begin{lemma}\label{lem:Kcomplex}
On $X_n$ let $v_i:=y_i-y_{i-1}$, $1\le i\le n$. Then $(v_1,\dots,v_n)$ is Haar distributed on $A^n$
and generates $\fU_n$, and $k\mapsto k(v_1,\dots,v_n)$ is an isomorphism of the complex
$(L^0(A^\bullet,\T),\delta_A)$ onto $(K^\bullet,\delta)$. Consequently $H^n(K^\bullet,\delta)=\Hm^n(A,\T)$.
\end{lemma}
\begin{proof}
By Lemma~\ref{lem:simp}(a), $(y_0,\dots,y_n)$ is Haar distributed on $A^{n+1}$. The face
$\partial_0$ replaces $(v_1,\dots,v_{n+1})$ by $(v_2,\dots,v_{n+1})$, the face $\partial_i$, $1\le i\le n$,
by $(v_1,\dots,v_i+v_{i+1},\dots,v_{n+1})$, and $\partial_{n+1}$ by $(v_1,\dots,v_n)$.
\end{proof}

Let $\varphi\in\cT(Y)$, let $(m,\sigma)$ be a solution of the pair equation \eqref{eq:PE2}, and let
$c=\delta m=c_T+c_R$ be as in Lemma~\ref{lem:decomp}.

\begin{lemma}\label{lem:class}
\begin{enumerate}[label=\textup{(\alph*)}]
\item $\Omega:=\delta c_T=-\delta c_R$ lies in $K^3$, and $\delta\Omega=0$.
\item The class of $\Omega$ in $H^3(K^\bullet,\delta)=\Hm^3(A,\T)$ does not depend on the choice of
$(m,\sigma)$ and of the decomposition $c=c_T+c_R$.
\end{enumerate}
\end{lemma}
\begin{proof}
(a) $\delta c=\delta\delta m=0$, so $\delta c_T=-\delta c_R\in C_T^3\cap C_R^3=K^3$. (b) If $c=c_T'+c_R'$ is another
decomposition, then $q:=c_T-c_T'=c_R'-c_R\in K^2$ and $\delta c_T-\delta c_T'=\delta q$. If $(m',\sigma')$ is another
pair satisfying \eqref{eq:PE2}, then $n:=m'-m$ satisfies
$\Delta_{T_g}n=\sigma(g;\cdot)-\sigma'(g;\cdot)\in C_R^1$ for all $g$, so $n=n_T+n_R$ with $n_T\in C_T^1$,
$n_R\in C_R^1$ by Lemma~\ref{lem:simp}(d). Then
$\delta m'=(c_T+\delta n_T)+(c_R+\delta n_R)$ is a decomposition of $c'=\delta m'$, and
$\delta(c_T+\delta n_T)=\Omega$.
\end{proof}

\begin{definition}\label{def:ob}
For $\varphi\in\cT(Y)$, $\ob(\varphi)\in\Hm^3(A,\T)$ is the class of the measurable $3$-cocycle
which corresponds to $\Omega$ under the isomorphism of Lemma~\ref{lem:Kcomplex}.
\end{definition}

The class is compatible with the pull-back along $\pi=(x,y)\colon Y\to A^2$, which is a factor map of
$G$-systems by Theorem~\ref{thm:base}(ii) and Lemma~\ref{lem:strY}(a). The map
$(z_0,\dots,z_n)\mapsto(\pi z_0,\dots,\pi z_n)$ sends $\bz\in X_n$ to the simplex $(x;y_0,\dots,y_n)$ of $A^2$
(\S\ref{ssec:kronsys}). By Lemma~\ref{lem:simp}(a) it is a factor map of $G$-systems which commutes
with the faces. Thus composition with it, $F\mapsto F\circ\pi$, commutes with $\delta$ and with $G$. It maps
the groups $C_T^n$, $C_R^n$ and $K^n$ of $A^2$ into those of $Y$, and it is the identity in the
coordinates $v_i$ of Lemma~\ref{lem:Kcomplex}. Let $\varphi_0\in\cT(A^2)$, and let $(m_0,\sigma_0)$ be a
solution of \eqref{eq:PEkron} for $\varphi_0$ (Corollary~\ref{cor:kronpair}). As
$\dS(\varphi_0(g;\cdot)\circ\pi)=(\dS\varphi_0(g;\cdot))\circ\pi$, $(m_0\circ\pi,\sigma_0\circ\pi)$ solves \eqref{eq:PE2} for
$\varphi_0\circ\pi$, since $\sigma_0(g;\cdot)\circ\pi$ is a function of $(s_0,s_1)$. Moreover, a decomposition $\delta m_0=c_T+c_R$ as in
Lemma~\ref{lem:decomp} pulls back to one of $\delta(m_0\circ\pi)$, and $\Omega$ pulls back to the same function of
the differences. Thus
\begin{equation}\label{eq:pullob}
\varphi_0\circ\pi\in\cT(Y)\quad\text{and}\quad\ob(\varphi_0\circ\pi)=\ob(\varphi_0)\qquad(\varphi_0\in\cT(A^2)) .
\end{equation}

\subsection{The class is the obstruction}\label{ssec:kronclass}
The class is the obstruction to solving the type equation in the form \eqref{eq:exactT}.

\begin{proposition}[Integration along the fibres of $Y\to Y_S$]\label{prop:integrate}
The map $\ob\colon\cT(Y)\to\Hm^3(A,\T)$ is a homomorphism, and for $\varphi\in\cT(Y)$ the following
are equivalent:
\begin{enumerate}[label=\textup{(\alph*)}]
\item $\ob(\varphi)=0$;
\item there are $\theta\in L^0(Y)$, $\nu_S\colon V\to L^0(Y_S)$ and $\nu_R\colon V\to L^0(Y_R)$ with
$\varphi(g;z)=\Delta_{T_g}\theta(z)+\nu_S(g;a)+\nu_R(g;r)$ for all $g\in V$.
\end{enumerate}
\end{proposition}

The proof shows that the class is the obstruction to bringing the function $m$ of the pair equation
\eqref{eq:PE2} to the form $\theta(z_1)-\theta(z_0)$ by subtracting a function of $(b_0,b_1)$ and a
function of $(r_0,r_1)$. If this is possible, then (b) holds with this $\theta$.

\begin{proof}
If $(m,\sigma)$ and $(m',\sigma')$ satisfy \eqref{eq:PE2} for $\varphi$ and $\varphi'$, then
$(m+m',\sigma+\sigma')$ satisfies it for $\varphi+\varphi'$, and the classes add. Hence $\ob$ is a
homomorphism.

(b)$\Rightarrow$(a). Let $\dS\theta(\bz):=\theta(z_1)-\theta(z_0)$ on $X_1$. The term $\nu_S(g;a)$ cancels in
$\dS\varphi$, so \eqref{eq:PE2} holds with $m:=\dS\theta$ and
$\sigma(g;\bz):=\nu_R(g;r_1)-\nu_R(g;r_0)$. Then $c=\delta(\dS\theta)=\delta\delta\theta=0$, and $\Omega=0$.

(a)$\Rightarrow$(b). Let $\ob(\varphi)=0$, let $(m,\sigma)$ be a solution of \eqref{eq:PE2}, and let
$c=\delta m=c_T+c_R$ be as in Lemma~\ref{lem:decomp}. We fix Borel versions of the functions which
occur. By Lemmas~\ref{lem:class} and~\ref{lem:Kcomplex},
$\delta c_T=k(v_1,v_2,v_3)$ for a measurable $3$-cocycle $k$ of $A$ whose class is $\ob(\varphi)$. As
$\ob(\varphi)=0$, $k=\delta_Aq$ with $q\in L^0(A^2,\T)$. Let $\tilde q:=q(v_1,v_2)\in K^2$. By
Lemma~\ref{lem:Kcomplex}, $\delta\tilde q=k(v_1,v_2,v_3)=\delta c_T=-\delta c_R$. Thus $c_T-\tilde q\in C_T^2$ and
$c_R+\tilde q\in C_R^2$ are annihilated by $\delta$. As $C_T^\bullet$ and $C_R^\bullet$ are the complexes of the
functions on the powers of $Y_T$ and of $Y_R$ (Lemma~\ref{lem:simp}(a)), Lemma~\ref{lem:basepoint},
with $n=2$, $P$ a point and $Q=Y_T$, resp.\ $Q=Y_R$, gives $r_T\in C_T^1$ and $r_R\in C_R^1$ with
\[ c_T-\tilde q=\delta r_T,\qquad c_R+\tilde q=\delta r_R . \]
So $m':=m-r_T-r_R$ satisfies $\delta m'=c-\delta r_T-\delta r_R=0$. In the coordinates $(a;\zeta_0,\zeta_1)$
of Lemma~\ref{lem:simp}(a), with $\zeta_i:=(y_i,f_T^i,f_R^i)$, the measure of $X_1$ is the product of the law
of $a$ and of two copies of the law of $\zeta_0$, and the pairs $(a,\zeta)$ are the points of $Y$. Hence
Lemma~\ref{lem:basepoint}, with $n=1$, $a$ in the role of $p$ and the $\zeta_i$ in that of the $q_i$, gives
$\theta\in L^0(Y)$ with $m'=\dS\theta$. Substitute $m=\dS\theta+r_T+r_R$ in \eqref{eq:PE2}. As $r_T$ is
invariant under $T$ (Lemma~\ref{lem:simp}(b)), the map $\psi(g;\cdot):=\varphi(g;\cdot)-\Delta_{T_g}\theta$
satisfies
\[ \dS\psi(g;\cdot)=\sigma(g;\cdot)+\Delta_{T_g}r_R\in C_R^1\qquad(g\in V). \]
As $\delta(\dS\psi(g;\cdot))=0$, Lemma~\ref{lem:basepoint}, with $n=1$, $P$ a point and $Q=Y_R$, gives, with
one base point for all $g$, functions $\nu_R(g;\cdot)\in L^0(Y_R)$ such that $\dS\psi(g;\cdot)$ is the
difference of $\nu_R(g;r)$ along the pair. Thus $\psi(g;\cdot)-\nu_R(g;r)$ takes the same value at the two
points of almost every pair, and by Lemma~\ref{lem:diag}, as $\mu_1=m_Y\times_{Y_S}m_Y$, it is a function
$\nu_S(g;a)$ of $a$. This is (b).
\end{proof}

\subsection{Proof of Theorem~\ref{thm:obst}\textup{(i), (ii)}}\label{ssec:qh}
Part~(i) is Proposition~\ref{prop:pair}, and part~(ii) is Definition~\ref{def:ob} and
Proposition~\ref{prop:integrate}. Part~(iii) is proved in \S\ref{ssec:explicit}, after
Lemma~\ref{lem:explicit}.

\subsection{The inverse theorem: proof of Theorem~\ref{thm:inverse}}\label{ssec:proofinverse}
By Theorem~\ref{thm:exact}, the inverse theorem with exact functions is a statement on the $T$-parts of the
vertical characters $\chi\circ\rho$, and Theorem~\ref{thm:obst} decides it. The proof uses only
Theorem~\ref{thm:obst}(ii) and the results of Part~I. In particular, it does not use the normal
forms of \S\S\ref{sec:normal}--\ref{sec:Z}.

\begin{proof}[Proof of Theorem~\ref{thm:inverse}]
For each pair $(D,D')$ of directions, $D$ and $D'$ generate $G$, which acts ergodically on $X$ by
(E), and $X$ is $(D,D')$-QR by (Z). Thus, by Lemma~\ref{lem:pairexact} applied to $X$,
$P_{D,D'}(X)$ consists of the products of a $Y_D$-measurable and a $Y_{D'}$-measurable function of
modulus one, and $L^2(Z_{D,D'}(X))$ is spanned by $P_{D,D'}(X)$. A function on $Y$ belongs to
$P_{S,R}(Y)$ if and only if it belongs to $P_{S,R}(X)$. Hence $P_{S,R}(Y)$ consists of the products of a
$Y_S$-measurable and a $Y_R$-measurable function of modulus one.

(i) Let $\chi\in\widehat U$. By Theorem~\ref{thm:exact}(iii) for the frame $(T,S,R)$, with $i$ the index of
the direction $T$, there is a $Y$-measurable $\varphi\colon X\to S^1$ with
$\varphi\,e(\chi(u))\in P_{T,S,R}(X)$ if and only if there is $n\in L^0(Y)$ with
$e(\chi(\rho(T_g;\cdot))-\Delta_{T_g}n)\in P_{S,R}(Y)$ for all $g\in V$. By the description of
$P_{S,R}(Y)$, this condition says that \eqref{eq:exactT} holds for $\varphi=\chi\circ\rho(T_\cdot;\cdot)$,
with $\theta=n$ and suitable $\nu_S,\nu_R$. By Theorem~\ref{thm:obst}(ii) this is the case if and only
if $\ob(\chi\circ\rho)=0$.

(ii) As $L^2(Z_{D,D'}(X))$ is spanned by $P_{D,D'}(X)$ for each pair of directions,
Theorem~\ref{thm:exact}(iv) applies to the frame $(T,S,R)$, with $W=Y$; and by (i) its condition (b) says that
$\ob(\chi\circ\rho)=0$ for every $\chi\in\widehat U$. Thus (a) and (b) are equivalent. Suppose (b),
and let $\chi\in\widehat U$. By Theorem~\ref{thm:obst}(ii) there are $\theta_\chi\in L^0(Y)$, $\nu_S$,
$\nu_R$ with $\chi(\rho(T_g;z))=\Delta_{T_g}\theta_\chi(z)+\nu_S(g;a)+\nu_R(g;r)$. For
$F_\chi:=e(\chi(u)-\theta_\chi(z))$ on $Z_{T,S,R}(X)\cong Y\times_\rho U$ we get
\[ \Delta_{T_g}F_\chi=e\bigl(\nu_S(g;a)\bigr)\,e\bigl(\nu_R(g;r)\bigr)\qquad(g\in V), \]
a product of an $S$-invariant and an $R$-invariant function of modulus one. Hence
$\Delta_{R_k}\Delta_{S_h}\Delta_{T_g}F_\chi=1$ for all $g,h,k$: $F_\chi$ is exact. As $e(-\theta_\chi)$ is a
$Y$-measurable function of modulus one, $L^2(Y)F_\chi=L^2(Y)e(\chi(u))$, and
$L^2(Z_{T,S,R}(X))=\bigoplus_\chi L^2(Y)F_\chi$ by Theorem~\ref{thm:exact}(i).

Let $\tn{F}_{T,S,R}>0$. Then $\E(F\mid Z_{T,S,R}(X))\ne0$ by (C3), so there are $\chi$ and
$\varphi\in L^2(Y)$ with $\langle F,\varphi F_\chi\rangle\ne0$. Finite linear combinations of products
$b_1b_2b_3$ with $b_1\in L^\infty(Y_S)$, $b_2\in L^\infty(Y_T)$, $b_3\in L^\infty(Y_R)$ are dense in $L^2(Y)$, and
every bounded function is a linear combination of four functions of modulus one which are
measurable with respect to the same $\sigma$-algebra (a real function $g$ with $|g|\le1$ is
$\frac12(v+\ov v)$ with $v:=g+i(1-g^2)^{1/2}$). Hence $\langle F,b_1b_2b_3F_\chi\rangle\ne0$ for some $b_i$ of
modulus one, and $\Psi:=b_1b_2b_3F_\chi$ is exact by Lemma~\ref{lem:one}, as
$b_1\in P_S(X)$, $b_2\in P_T(X)$, $b_3\in P_R(X)$. Thus in (a) the function $\Psi$ can be taken of the
required form.

(iii) An exact function $\Psi$ is $Z_{T,S,R}(X)$-measurable (Lemma~\ref{lem:one}). Thus
$\int F\,\ov\Psi\,d\mu\ne0$ implies $\E(F\mid Z_{T,S,R}(X))\ne0$, and $\tn{F}_{T,S,R}>0$ by (C3).
\end{proof}
\section{Restriction to the orbits of \texorpdfstring{$S$}{S}, and the vanishing of the obstruction}\label{sec:Fp}

In this section we prove Theorem~\ref{thm:descent} and Theorem~\ref{thm:split}. Every class is the
class of an explicit solution of the type equation, on $A^2$ as well as on $Y$
(Lemma~\ref{lem:explicit}), and this gives the descent (\S\ref{ssec:explicit}). For a strict cocycle
$k$ this solution is $k(\iota g,x,y)$, and the classes lifted from finite quotients, which are the ones
needed below, have strict representatives. The cocycle identity then restricts the class. As in \S\ref{sec:obst}, (E) and (Z) hold. In
\S\S\ref{ssec:explicit}--\ref{ssec:restrict}, $V$ is an arbitrary countable abelian group. The assumption that $V$ is a
vector space over $\Fp$ is used only in \S\ref{ssec:proofsplit}.

Let $f$ be a cocycle of $G$ on $Y$ with $\varphi:=f(T_\cdot;\cdot)\in\cT(Y)$. The class $\ob(\varphi)$ was
defined in \S\ref{sec:obst} in terms of the $T$-part $\varphi$ of $f$ alone. To show that it vanishes,
we use that $f$ is a cocycle of $G$, through its $S$-part.

We use the following terminology. As in Appendix~\ref{app:coh}, a \emph{strict} $n$-cochain of $A$
is an everywhere defined Borel map $A^n\to\T$. A \emph{strict $3$-cocycle} of $A$ is a strict
$3$-cochain $k$ which satisfies the cocycle identity
\begin{equation}\label{eq:cocid}
k(t_2,t_3,t_4)-k(t_1+t_2,t_3,t_4)+k(t_1,t_2+t_3,t_4)-k(t_1,t_2,t_3+t_4)+k(t_1,t_2,t_3)=0
\end{equation}
at every point $(t_1,t_2,t_3,t_4)$ of $A^4$. A strict cocycle can be evaluated on null sets of
$A^3$, such as $\iota(V)^3$ when $A$ is infinite, whereas a measurable cocycle, which is defined only up
to null sets, cannot. Let $O\le A$ be an open subgroup, so that $A/O$ is a finite group, and write
$\bar v$ for the image of $v\in A$ in $A/O$. A $3$-cocycle of $A$ is \emph{lifted from $A/O$} if it
is of the form
\[ \kappa_O(v_1,v_2,v_3):=\kappa(\bar v_1,\bar v_2,\bar v_3) \]
for a $3$-cocycle $\kappa$ of the finite group $A/O$, and a class of $\Hm^3(A,\T)$ is lifted from
$A/O$ if it is the class of such a cocycle, that is, if it lies in the image of the inflation
map $H^3(A/O,\T)\to\Hm^3(A,\T)$. A cocycle which is lifted from a finite quotient is strict.

The proof of Theorem~\ref{thm:split} has two parts.
\begin{enumerate}[label=\textup{(\arabic*)},leftmargin=2.2em]
\item For every countable abelian group $V$ the following holds: if $\ob(\varphi)$ is the class of a
strict $3$-cocycle $k$ of $A$, then the pull-back $(h,h',h'')\mapsto k(\iota h,\iota h',\iota h'')$ of $k$ to
$V$ is a coboundary (Corollary~\ref{cor:restrict}).
\item If $V$ is a vector space over $\Fp$, then every class of $\Hm^3(A,\T)$ is lifted from a
finite quotient $A/O$. This is a theorem of Austin and Moore (Fact~\ref{fact:AM}), and it is the
only result on measurable cohomology which the proof uses. Moreover a cocycle of $A/O$ whose
pull-back to $V$ is a coboundary is itself a coboundary, because the map $V\to A/O$ has a right
inverse which is a homomorphism. Thus $\ob(\varphi)=0$ (\S\ref{ssec:proofsplit}).
\end{enumerate}
For $V=\Z$ part~(2) fails, and the obstruction need not vanish (Proposition~\ref{prop:heis}(d)).

Part~(1) is a computation with an explicit representative of the class. Subtracting a coboundary
from $f$ does not change $\ob(\varphi)$, and after a suitable subtraction the $T$-part of $f$ is
\[ f(T_g;z)=\nu_S(g;a)+\nu_R(g;r)+k(\iota g,x,y)\qquad(g\in V), \]
with $\nu_S(g;\cdot)$ and $\nu_R(g;\cdot)$ measurable with respect to $Y_S$ and $Y_R$
(Lemma~\ref{lem:explicit}): the obstruction appears as an explicit term. As the orbits of $S$ lie
in the fibres of $Y\to Y_S$, the compatibility condition \eqref{eq:compat} then determines the
$S$-part of $f$ up to functions of the $Y_T$- and of the $Y_R$-coordinates. By the cocycle identity
of $k$ it is $-k(x,y,\iota h)$ up to such functions. Finally the cocycle identity of the $S$-part,
which relates its values at $S_h$, $S_{h'}$ and $S_{h+h'}$, expresses $k(\iota h,\iota h',\iota h'')$ as
the coboundary of a $2$-cochain of $V$ (Proposition~\ref{prop:restrict}). The computation evaluates
$k$ at points with one or more coordinates in $\iota(V)$. This is why $k$ has to be strict.

\subsection{Explicit representatives}\label{ssec:explicit}
For a strict cocycle $k$ the pair equation of the map $(g,z)\mapsto k(\iota g,x,y)$ can be solved
explicitly, and the class of this map is the
class of $k$. For a measurable cocycle $k$ the same holds for the map
$(g,z)\mapsto k(w+\iota g,x,y)-k(w,x,y)$, for almost every $w\in A$. As in \S\ref{sec:simp}, $x=x(a)$, $y=y(b)$ and $s=s(r)=x+y$ for $z=(a,b,r)\in Y$.
On a simplex, $x$, $y_i$ and $s_i$ are the coordinates of \S\ref{sec:simp}, and $T_g$ translates $x$
and the $s_i$ by $\iota g$ and fixes the $y_i$.

\begin{lemma}[Explicit representatives]\label{lem:explicit}
In \textup{(a)} and \textup{(b)} let $k$ be a strict $3$-cocycle of $A$, and put
$\varphi_k(g;z):=k(\iota g,x,y)$ for $g\in V$ and
$z\in Y$.
\begin{enumerate}[label=\textup{(\alph*)}]
\item The pair equation \eqref{eq:PE2} holds for $\varphi_k$ with
\[ m_k(\bz):=-k(x,\,y_0,\,y_1-y_0),\qquad\sigma_k(g;\bz):=k(\iota g,\,s_0,\,s_1-s_0) ; \]
so $\varphi_k\in\cT(Y)$, and $\ob(\varphi_k)$ is the class of $k$.
\item If $\varphi\in\cT(Y)$ and $\ob(\varphi)$ is the class of $k$, then there are $\theta\in L^0(Y)$,
$\nu_S\colon V\to L^0(Y_S)$ and $\nu_R\colon V\to L^0(Y_R)$ with
\[ \varphi(g;z)=\theta(T_gz)-\theta(z)+\nu_S(g;a)+\nu_R(g;r)+k(\iota g,x,y)\qquad(g\in V). \]
\item Let $k$ be a measurable $3$-cocycle of $A$, with a fixed Borel version. For almost every
$w\in A$ the map
\[ \varphi_{k,w}(g;z):=k(w+\iota g,x,y)-k(w,x,y)\qquad(g\in V,\ z\in Y) \]
belongs to $\cT(Y)$, and $\ob(\varphi_{k,w})$ is the class of $k$.
\end{enumerate}
\end{lemma}
\begin{proof}
In (a) and (b) we use the identity \eqref{eq:cocid} at three points. As $k$ is strict, it holds at
every point.

(a) At the point $(\iota g,x,y_0,y_1-y_0)$ it reads, as $x+y_0=s_0$ and $y_1-y_0=s_1-s_0$,
\[ k(x,y_0,y_1-y_0)-k(x+\iota g,y_0,y_1-y_0)+k(\iota g,s_0,s_1-s_0)-k(\iota g,x,y_1)+k(\iota g,x,y_0)=0 . \]
As $T_g$ translates $x$ by $\iota g$ and fixes $y_0$ and $y_1$, this says that
$\dS\varphi_k(g;\cdot)=\sigma_k(g;\cdot)+\Delta_{T_g}m_k$. Moreover $m_k\in L^0(X_1)$ and
$\sigma_k(g;\cdot)\in L^0(\fR_1)$. Thus \eqref{eq:PE2} holds, and $\varphi_k\in\cT(Y)$ by
Proposition~\ref{prop:pair}. On $X_2$, with $v_1=y_1-y_0$ and $v_2=y_2-y_1$,
\[ c:=\delta m_k=-k(x,y_1,v_2)+k(x,y_0,v_1+v_2)-k(x,y_0,v_1)=k(y_0,v_1,v_2)-k(s_0,v_1,v_2), \]
by \eqref{eq:cocid} at $(x,y_0,v_1,v_2)$. As $v_i=s_i-s_{i-1}$, this is a decomposition $c=c_T+c_R$
with $c_T:=k(y_0,v_1,v_2)\in C_T^2$ and $c_R:=-k(s_0,v_1,v_2)\in C_R^2$. On $X_3$,
\[ \delta c_T=k(y_1,v_2,v_3)-k(y_0,v_1+v_2,v_3)+k(y_0,v_1,v_2+v_3)-k(y_0,v_1,v_2)=k(v_1,v_2,v_3), \]
by \eqref{eq:cocid} at $(y_0,v_1,v_2,v_3)$. Thus $\Omega=k(v_1,v_2,v_3)$, and $\ob(\varphi_k)$ is the class of
$k$ by Definition~\ref{def:ob} and Lemma~\ref{lem:class}(b).

(b) By (a), $\varphi-\varphi_k\in\cT(Y)$, as $\cT(Y)$ is a group, and $\ob(\varphi-\varphi_k)=0$, as $\ob$ is a
homomorphism (Proposition~\ref{prop:integrate}). So Proposition~\ref{prop:integrate} gives $\theta$,
$\nu_S$ and $\nu_R$.

(c) The identity \eqref{eq:cocid} holds at almost every point of $A^4$, and for each $g\in V$ the map
\[ (w,x,y_0,y_1)\mapsto(w+\iota g,\,x,\,y_0,\,y_1-y_0) \]
preserves the Haar measure of $A^4$. As $V$ is
countable, for almost every $w\in A$ the identity holds at these points for all $g\in V$ and almost
every $(x,y_0,y_1)\in A^3$. Fix such a $w$. At these points the identity is the one displayed in (a),
with $w+\iota g$ in place of $\iota g$. On $X_1$ the point $(x,y_0,y_1)$ is Haar distributed on
$A^3$ (Lemma~\ref{lem:simp}(a)). Subtracting the identity for $g=0$ from the identity for $g$, we get
that \eqref{eq:PE2} holds for $\varphi_{k,w}$ with
\[ m(\bz):=-k(w+x,\,y_0,\,y_1-y_0),\qquad\sigma(g;\bz):=k(w+\iota g,\,s_0,\,s_1-s_0)-k(w,\,s_0,\,s_1-s_0) . \]
Thus $\varphi_{k,w}\in\cT(Y)$ by Proposition~\ref{prop:pair}. The rest is as in (a), with $w+x$ and
$w+s_0$ in place of $x$ and $s_0$. Here \eqref{eq:cocid} is used at $(w+x,y_0,v_1,v_2)$ and at
$(y_0,v_1,v_2,v_3)$, which are Haar distributed on $A^4$. Thus $c_T=k(y_0,v_1,v_2)$,
$c_R=-k(w+s_0,v_1,v_2)$ and $\Omega=k(v_1,v_2,v_3)$.
\end{proof}

For the quasi-homomorphisms this gives part~(iii) of Theorem~\ref{thm:obst}.

\begin{proof}[Proof of Theorem~\ref{thm:obst}\textup{(iii)}]
Let $C\in\QH(A;\Lambda)$. The cocycle $\Omega_C$ is strict, and by the definition of $\lambda_C$,
\[ \varphi_C(g;z)=\Omega_C(\iota g,x,y)-\langle C(x),g\rangle+\langle C(s),g\rangle . \]
The last two terms are a function of $a$ and a function of $r$. Hence $\varphi_C$ differs from the
map $\varphi_k$ of Lemma~\ref{lem:explicit}, for $k=\Omega_C$, by an element of $\cT_0(Y)$. Thus
$\varphi_C\in\cT(Y)$ and $\ob(\varphi_C)=\ob_C$, by Lemma~\ref{lem:explicit}(a) and
Proposition~\ref{prop:integrate}. If $C$ is
admissible, then $\sigma^C$ is a cocycle of $G$ on $Y$ (\S\ref{ssec:cocycles}) whose $T$-part is
$\varphi_C$. Hence $\sigma^C\in\Typ_T(Y)$ by Definition~\ref{def:T}, and
$\ob(\sigma^C)=\ob(\varphi_C)=\ob_C$.
\end{proof}

Part~(c) of Lemma~\ref{lem:explicit} gives the descent to the Kronecker factor.

\begin{proof}[Proof of Theorem~\ref{thm:descent}]
(i) Let $\varphi\in\cT(Y)$, and let $k$ be a measurable $3$-cocycle of $A$ which represents $\ob(\varphi)$,
with a fixed Borel version. Let $w\in A$ be as in Lemma~\ref{lem:explicit}(c), for the system $A^2$
and for $Y$, and put
\[ \varphi_0(g;x,y):=k(w+\iota g,x,y)-k(w,x,y)\qquad(g\in V). \]
Then $\varphi_0\in\cT(A^2)$, and $\varphi_0\circ\pi$, which is the map $\varphi_{k,w}$ of $Y$, belongs to
$\cT(Y)$ and has the class of $k$. As $\ob$ is a
homomorphism, $\ob(\varphi-\varphi_0\circ\pi)=0$, and Proposition~\ref{prop:integrate} gives $\theta$, $\nu_S$
and $\nu_R$.

(ii) By \eqref{eq:pullob}, the pull-back maps $\cT(A^2)$ into $\cT(Y)$ and preserves $\ob$. By
Proposition~\ref{prop:integrate}, applied to $Y$ and to the system $A^2$ (Lemma~\ref{lem:A2}),
$\cT_0(Y)$ and $\cT_0(A^2)$ are the kernels of $\ob$. Hence $\varphi_0\circ\pi\in\cT_0(Y)$ if and only if
$\varphi_0\in\cT_0(A^2)$, and the pull-back induces an injective homomorphism
$\cT(A^2)/\cT_0(A^2)\to\cT(Y)/\cT_0(Y)$, which is onto by part~(i). If $\varphi-\varphi_0\circ\pi\in\cT_0(Y)$, then
$\ob(\varphi)=\ob(\varphi_0\circ\pi)=\ob(\varphi_0)$. Finally, $\ob$ induces injective homomorphisms of the two
quotients into $\Hm^3(A,\T)$, and they are onto by Lemma~\ref{lem:explicit}(c).
\end{proof}

\subsection{The \texorpdfstring{$S$}{S}-part, and the restriction to \texorpdfstring{$V$}{V}}\label{ssec:restrict}
Recall that $T_g$ fixes $b$ and maps $a$ to $ga$ and $r$ to $gr$, and that $S_h$ fixes $a$ and maps
$b$ to $hb$ and $r$ to $hr$. Hence $T_g$ translates $x$ and $s$ by $\iota g$ and fixes $y$, and $S_h$
translates $y$ and $s$ by $\iota h$ and fixes $x$.

\begin{proposition}[The $S$-part]\label{prop:restrict}
Let $k$ be a strict $3$-cocycle of $A$, and let $f$ be a cocycle of $G$ on $Y$ such that
\begin{equation}\label{eq:Tk}
f(T_g;z)=\nu_S(g;a)+\nu_R(g;r)+k(\iota g,x,y)\qquad(g\in V)
\end{equation}
for some maps $\nu_S\colon V\to L^0(Y_S)$ and $\nu_R\colon V\to L^0(Y_R)$. Then there are maps
$\eta_T\colon V\to L^0(Y_T)$, $\eta_R\colon V\to L^0(Y_R)$ and $c_1\colon V\times V\to\T$ such that for all
$h,h',h''\in V$
\begin{enumerate}[label=\textup{(\roman*)}]
\item $f(S_h;z)=\eta_T(h;b)+\eta_R(h;r)-k(x,y,\iota h)$ for almost every $z=(a,b,r)\in Y$;
\item $\delta_V\eta_R(h,h';r)=c_1(h,h')+k(s,\iota h,\iota h')$ for almost every $r\in Y_R$, and
$\delta_V\eta_T(h,h';b)=-c_1(h,h')-k(y,\iota h,\iota h')$ for almost every $b\in Y_T$;
\item $k(\iota h,\iota h',\iota h'')=-\bigl(c_1(h',h'')-c_1(h+h',h'')+c_1(h,h'+h'')-c_1(h,h')\bigr)$.
\end{enumerate}
\end{proposition}
\begin{proof}
(i) Let $\psi_h(z):=f(S_h;z)+k(x,y,\iota h)$. By \eqref{eq:compat} and \eqref{eq:Tk}, as $S_h$
fixes $a$,
\[ \psi_h(T_gz)-\psi_h(z)=\nu_R(g;hr)-\nu_R(g;r)+k(\iota g,x,y+\iota h)-k(\iota g,x,y)
+k(x+\iota g,y,\iota h)-k(x,y,\iota h) , \]
and by \eqref{eq:cocid} at $(\iota g,x,y,\iota h)$ the four terms in $k$ add up to $k(\iota g,s,\iota h)$.
Thus $\Delta_{T_g}\psi_h$ is $Y_R$-measurable for every $g\in V$, and by Lemma~\ref{lem:simp}(d) for
$n=0$ there are measurable functions $\eta_T(h;\cdot)$ on $Y_T$ and $\eta_R(h;\cdot)$ on $Y_R$ with
$\psi_h(z)=\eta_T(h;b)+\eta_R(h;r)$.

(ii) Insert (i) into the cocycle identity $f(S_{h+h'};z)=f(S_h;z)+f(S_{h'};S_hz)$. By \eqref{eq:cocid}
at $(x,y,\iota h,\iota h')$,
\[ k(x,y,\iota h)+k(x,y+\iota h,\iota h')-k(x,y,\iota h+\iota h')=k(s,\iota h,\iota h')-k(y,\iota h,\iota h') , \]
so
\[ \bigl[\delta_V\eta_T(h,h';b)+k(y,\iota h,\iota h')\bigr]+\bigl[\delta_V\eta_R(h,h';r)-k(s,\iota h,\iota h')\bigr]=0 \]
almost everywhere on $Y$. The first bracket is a function of $b$ and the second a function of $r$.
In the Rokhlin coordinates, $b=(y,f_T)$ and $r=(x+y,f_R)$, and by Lemma~\ref{lem:strY}(a) the
coordinates $x$, $y$, $f_T$, $f_R$ are independent, with $x$ and $y$ Haar distributed on $A$. As
$(x,y)\mapsto(y,x+y)$ preserves the Haar measure of $A^2$, $b$ and $r$ are independent. Thus both
brackets are constant. This is (ii), with $c_1(h,h')$ the value of the second bracket.

(iii) Expanding $\delta_V$, and using $(h+h')r=h'(hr)$, one finds
\[ \delta_V\eta_R(h',h'';hr)-\delta_V\eta_R(h+h',h'';r)+\delta_V\eta_R(h,h'+h'';r)-\delta_V\eta_R(h,h';r)=0 . \]
Insert (ii). As $hr$ has the coordinate $s+\iota h$, the terms in $k$ add up to
\[ k(s+\iota h,\iota h',\iota h'')-k(s,\iota h+\iota h',\iota h'')+k(s,\iota h,\iota h'+\iota h'')-k(s,\iota h,\iota h')
=k(\iota h,\iota h',\iota h''), \]
by \eqref{eq:cocid} at $(s,\iota h,\iota h',\iota h'')$. This gives (iii).
\end{proof}

\begin{corollary}[Restriction to $V$]\label{cor:restrict}
Let $f\in\Typ_T(Y)$, and suppose that $\ob(f)$ is the class of a strict $3$-cocycle $k$ of $A$.
Then the pull-back of $k$ to $V$ is a coboundary: there is $\zeta\colon V\times V\to\T$ with
\[ k(\iota h,\iota h',\iota h'')=\zeta(h',h'')-\zeta(h+h',h'')+\zeta(h,h'+h'')-\zeta(h,h')\qquad(h,h',h''\in V). \]
\end{corollary}
\begin{proof}
By Lemma~\ref{lem:explicit}(b) there are $\theta$, $\nu_S$ and $\nu_R$ with
$f(T_g;z)=\Delta_{T_g}\theta(z)+\nu_S(g;a)+\nu_R(g;r)+k(\iota g,x,y)$ for all $g\in V$. The cocycle
$f-\partial\theta$ of $G$ satisfies \eqref{eq:Tk}, and Proposition~\ref{prop:restrict}(iii) gives the
claim with $\zeta:=-c_1$.
\end{proof}

\subsection{The obstruction vanishes: proof of Theorem~\ref{thm:split}}\label{ssec:proofsplit}
Corollary~\ref{cor:restrict} holds for every countable abelian group $V$. If $V$ is a vector space
over $\Fp$, two further facts show that no information is lost in the pull-back to $V$: $A$ is
profinite, so that every class of $\Hm^3(A,\T)$ is lifted from a finite quotient of $A$
(Fact~\ref{fact:AM}), and the surjections of $V$ onto the finite quotients of $A$ have right inverses
which are homomorphisms. The first of them is the only result on measurable cohomology which is
used in the proof of Theorem~\ref{thm:split}.

\begin{fact}[Austin and Moore {\cite[Theorem~B]{AM13}}]\label{fact:AM}
Let $A$ be a compact metrizable abelian group which is profinite, and let $k$ be a measurable
$3$-cocycle of $A$. Then there are an open subgroup $O\le A$, a $3$-cocycle $\kappa$ of the finite
group $A/O$ and $q\in L^0(A^2,\T)$ with
\[ k(v_1,v_2,v_3)=\kappa(\bar v_1,\bar v_2,\bar v_3)+(\delta_Aq)(v_1,v_2,v_3)\qquad\text{for almost every }(v_1,v_2,v_3)\in A^3 , \]
where $\bar v$ is the image of $v$ in $A/O$. In other words, every class of $\Hm^3(A,\T)$ is
lifted from a finite quotient of $A$.
\end{fact}
By the continuity theorem of Austin and Moore, $\Hm^n(A,\T)$ is the direct limit of the cohomology
groups $H^n(A/O,\T)$ of the finite quotients of $A$ under the inflation maps (see
Appendix~\ref{app:coh}). The fact is the surjectivity of the map from the direct limit, for
$n=3$. The theorem is stated for inverse sequences. It applies here because the countable torsion
group $\Lambda$ is the union of an increasing sequence of finite subgroups $\Lambda_n$, so that the
open subgroups $O_n:=\Lambda_n^\perp$ form a decreasing sequence which is cofinal among all open
subgroups of $A$, and $A$ is the inverse limit of the sequence of the groups $A/O_n$. If $A$ is finite,
there is nothing to prove.

\begin{proof}[Proof of Theorem~\ref{thm:split}]
Let $f\in\Typ_T(Y)$ and $\varphi:=f(T_\cdot;\cdot)$.

\emph{Step 1: continuity.} As $V$ is a vector space over $\Fp$, so is $\Lambda\le\widehat V$. In
particular the countable group $\Lambda$ is the union of its finite subgroups. Thus
$A=\widehat\Lambda$ is a profinite group, the inverse limit of the finite groups $A/O$, where $O$
runs through the open subgroups of $A$, that is, through the annihilators $O=(\Lambda')^\perp$ of
the finite subgroups $\Lambda'\le\Lambda$, and $A/O=\widehat{\Lambda'}$. By Fact~\ref{fact:AM}, applied to
a measurable $3$-cocycle of $A$ which represents $\ob(\varphi)$, the class $\ob(\varphi)$ is the class
of the cocycle $\kappa_O$ lifted from a $3$-cocycle $\kappa$ of $\bar A:=A/O$, for an open subgroup
$O\le A$.

\emph{Step 2: splitting.} The homomorphism $V\to\bar A=\widehat{\Lambda'}$, $h\mapsto\bar h:=\ov{\iota h}$, is
onto, because no non-zero element of $\Lambda'$ vanishes on its image; and as it is a linear map of
vector spaces over $\Fp$, it has a right inverse $J\colon\bar A\to V$ which is linear, hence a
homomorphism.

\emph{Step 3: the pull-back.} The cocycle $\kappa_O$ is strict, and
$\kappa_O(\iota h,\iota h',\iota h'')=\kappa(\bar h,\bar h',\bar h'')$. By Corollary~\ref{cor:restrict}, applied
to $k=\kappa_O$, there is $\zeta\colon V\times V\to\T$ with
\[ \kappa(\bar h,\bar h',\bar h'')=\zeta(h',h'')-\zeta(h+h',h'')+\zeta(h,h'+h'')-\zeta(h,h')\qquad(h,h',h''\in V). \]
For $h=J(t)$, $h'=J(t')$, $h''=J(t'')$ this says that $\kappa=\delta_{\bar A}\beta$ for
$\beta(t,t'):=\zeta(J(t),J(t'))$. Then $\kappa_O=\delta_A\beta_O$ with
$\beta_O(v_1,v_2):=\beta(\bar v_1,\bar v_2)$, and $\ob(\varphi)=0$. The statements of
Theorem~\ref{thm:inverse}(ii) hold because $\chi\circ\rho\in\Typ_T(Y)$ for every $\chi\in\widehat U$.
\end{proof}
\section{From the \texorpdfstring{$T$}{T}-part to the normal form}\label{sec:normal}

By Theorem~\ref{thm:obst}, if $\ob(f)=0$ then, after subtracting a coboundary, the $T$-part of
$f\in\Typ_T(Y)$ is a sum of a function of $a$ and a function of $r$. The rest of the normal form is a consequence
of the cocycle identities and of (Z). In this section (E) and (Z) hold. The statements are
formulated for a countable abelian group $V$, because the proofs are the same for all $V$, with
two exceptions: Theorem~\ref{thm:Fp} and Proposition~\ref{prop:normone}(ii), the normal form and
the exact functions over $\Fp$, which are proved in \S\S\ref{ssec:proofFp} and~\ref{ssec:exact}.
The results for $V=\Z$ are proved in \S\ref{sec:Z}.

\subsection{Two lemmas}
\begin{lemma}[Eigenfunctions of $T$]\label{lem:eigen}
Let $\psi\in L^0(Y)$ and $\lambda\in\widehat V$ with $\psi\circ T_g-\psi=\lambda(g)$ for all $g\in V$. Then
$\lambda\in\Lambda$, and $\psi=\langle\lambda,x\rangle+\eta$ with $\eta\in L^0(Y_T)$.
\end{lemma}
\begin{proof}
$\Delta_{T_g}e(\psi)$ is constant for every $g$. Hence by (K1), (K5) and (Z), $e(\psi)$ is measurable with
respect to $\Isom_T(X|Y_S)=Z_{S,T}(X)=Y_S\vee Y_T$. By Lemma~\ref{lem:strY}, $Y_S\vee Y_T$ is the
product $Y_S\times Y_T$, on which $T_g$ acts by $g\times\mathrm{id}$. For almost every $b$ the function
$a\mapsto e(\psi(a,b))$ is an eigenfunction of the ergodic $V$-system $Y_S$ with eigenvalue
$\lambda$. Hence $\lambda\in\Lambda$. Then $\psi-\langle\lambda,x\rangle$ is a $T$-invariant function on
$Y_S\times Y_T$, hence a function of $b$, by Lemma~\ref{lem:meas}.
\end{proof}

The second lemma collects the facts on $2$-cocycles and bicharacters of $V$ which we need.
They are standard.

\begin{lemma}[$2$-cocycles and bicharacters]\label{lem:halves}
Let $c$ be a $2$-cocycle of $V$ with values in the trivial module $\T$.
\begin{enumerate}[label=\textup{(\alph*)}]
\item $\Alt(c)$ is an alternating bicharacter of $V$, that is, it is additive in each
variable and $\Alt(c)(g,g)=0$ for all $g$.
\item If $N$ is a bicharacter of $V$ with $\Alt(N)=\Alt(c)$, then there is
$\vartheta\colon V\to\T$ with $c=N+\delta_V\vartheta$. In particular, $c$ is a coboundary if
$\Alt(c)=0$.
\item If $V$ is cyclic, then every alternating bicharacter of $V$ vanishes.
\item Let $V$ be a vector space over $\Fp$ and $\omega\colon V\times V\to\Fp$ an alternating bilinear
form. Then there is a bilinear form $N$ with $\Alt(N)=\omega$ such that all the linear forms
$N(h,\cdot)$ and $N(\cdot,g)$ belong to $\{\omega(h',\cdot):h'\in V\}$. For odd $p$ one can take
$N=\frac12\omega$.
\end{enumerate}
\end{lemma}
\begin{proof}
(a) Let $\omega:=\Alt(c)$. The cocycle identities of $c$ at $(g,g',h)$ and at $(h,g,g')$, minus the
one at $(g,h,g')$, give $\omega(g,h)+\omega(g',h)-\omega(g+g',h)=0$. Thus $\omega$ is additive in the first
variable, and in the second because $\omega(g,h)=-\omega(h,g)$; and $\omega(g,g)=0$ by the definition.

(b) A bicharacter is a $2$-cocycle, so $c':=c-N$ is a $2$-cocycle with $\Alt(c')=0$, that is, a
symmetric one. Hence $V\times\T$, with the operation $(g,t)+(g',t'):=(g+g',\,t+t'+c'(g,g'))$, is an
abelian group, an extension of $V$ by $\T$. As $\T$ is divisible, the extension splits, and a
homomorphic section $g\mapsto(g,-\vartheta(g))$ gives $c'=\delta_V\vartheta$.

(c) If $g_0$ generates $V$, then $\omega(mg_0,ng_0)=mn\,\omega(g_0,g_0)=0$ for all integers $m,n$.

(d) If $p$ is odd, $N:=\frac12\omega$ satisfies $N(g,h)-N(h,g)=\omega(g,h)$, and
$N(h,\cdot)=\omega(\frac12h,\cdot)$, $N(\cdot,g)=\omega(-\frac12g,\cdot)$. In general, $\omega$ induces a
non-degenerate alternating form on $V/V_0$, where $V_0:=\{g:\omega(g,\cdot)=0\}$, and the inductive
construction used in finite dimension gives a symplectic basis $(e_k,f_k)_k$ of this space of
countable dimension: $\omega(e_k,f_l)=\delta_{kl}$ and $\omega(e_k,e_l)=\omega(f_k,f_l)=0$. With
representatives $e_k,f_k\in V$, put $N(g,h):=\sum_k\omega(g,f_k)\,\omega(e_k,h)$, a finite sum. As $g\equiv\sum_k\bigl(\omega(g,f_k)\,e_k-\omega(g,e_k)\,f_k\bigr)$ modulo $V_0$, we have
$N(g,h)-N(h,g)=\omega(g,h)$; and $N(g,\cdot)=\omega(g',\cdot)$ with $g':=\sum_k\omega(g,f_k)e_k$,
$N(\cdot,h)=\omega(h',\cdot)$ with $h':=-\sum_k\omega(e_k,h)f_k$.
\end{proof}

In (d) we identify $\Fp$ with the subgroup $\frac1p\Z/\Z$ of $\T$. Then the bicharacters of a
vector space over $\Fp$ are its bilinear forms, and $N\in\bil$ whenever $\omega\in\bil_a$.

\subsection{Twisted triples}\label{ssec:twisted}
Let $c_0$ be a $2$-cocycle of $V$ such that $\lambda_h:=\Alt(c_0)(h,\cdot)$ belongs to $\Lambda$ for
every $h\in V$. By Lemma~\ref{lem:halves}(a), $\Alt(c_0)$ is an alternating bicharacter. A
\emph{twisted triple with multiplier $c_0$} consists of maps $\nu_S\colon V\to L^0(Y_S)$,
$\eta_T\colon V\to L^0(Y_T)$, $\nu_R\colon V\to L^0(Y_R)$ with
\[ \delta_V\nu_S=-c_0,\qquad\delta_V\eta_T=-c_0,\qquad\delta_V\nu_R=c_0 , \]
and its \emph{twisted sum} is the pair
\begin{equation}\label{eq:tw}
\tau(\nu_S,\eta_T,\nu_R):=\bigl(\nu_S(g;a)+\nu_R(g;r),\ \ \eta_T(h;b)+\nu_R(h;r)+\langle\lambda_h,x\rangle\bigr),
\end{equation}
the two entries being the values at $T_g$ and at $S_h$ (\S\ref{ssec:cocycles}). For $c_0=0$ it
is the sum $q_S^*\nu_S+q_T^*\eta_T+q_R^*\nu_R$ of lifted cocycles. The maps $\nu_S,\eta_T,\nu_R$ are
cocycles of the $V$-systems $Y_S,Y_T,Y_R$ up to the constants $\mp c_0(g,g')$, \emph{twisted cocycles} for short. In other words,
they are cocycles of a central extension of $V$ by $\T$, and the term $\langle\lambda_h,x\rangle$ accounts
for the commutators in this extension.

\subsection{The \texorpdfstring{$S$}{S}-part}
\begin{proposition}[The $S$-part]\label{prop:Spart}
Let $f$ be a cocycle of $G$
on $Y$ such that
\begin{equation}\label{eq:Tform}
f(T_g;z)=\nu_S(g;a)+\nu_R(g;r)\qquad(g\in V)
\end{equation}
for some maps $\nu_S\colon V\to L^0(Y_S)$ and $\nu_R\colon V\to L^0(Y_R)$. Then:
\begin{enumerate}[label=\textup{(\roman*)}]
\item There is a $2$-cocycle $c_0$ of $V$ with $\delta_V\nu_S=-c_0$ and $\delta_V\nu_R=c_0$.
\item For every $h\in V$ the character $\lambda_h:=\Alt(c_0)(h,\cdot)$ of $V$ belongs to
$\Lambda$, and there is a map $\eta_T\colon V\to L^0(Y_T)$ with
\begin{equation}\label{eq:Sform}
f(S_h;z)=\nu_R(h;r)+\eta_T(h;b)+\langle\lambda_h,x\rangle\qquad(h\in V).
\end{equation}
\item $(\nu_S,\eta_T,\nu_R)$ is a twisted triple with multiplier $c_0$, and $f$
is its twisted sum \eqref{eq:tw}.
\end{enumerate}
\end{proposition}
\begin{proof}
(i) The cocycle identity $f(T_{g+g'};z)=f(T_g;z)+f(T_{g'};T_gz)$ and \eqref{eq:Tform} give
$\delta_V\nu_S(g,g';a)+\delta_V\nu_R(g,g';r)=0$ almost everywhere on $Y$. As $a$ and $r$ are independent (Lemma~\ref{lem:simp}(a) for
$n=0$), both terms are constant: $\delta_V\nu_R(g,g';\cdot)=c_0(g,g')=-\delta_V\nu_S(g,g';\cdot)$. The defect
of any map $\nu\colon V\to L^0(Y_R)$ satisfies
\[ \delta_V\nu(g',g'')\circ g-\delta_V\nu(g+g',g'')+\delta_V\nu(g,g'+g'')-\delta_V\nu(g,g')=0 ; \]
so $c_0$ is a $2$-cocycle of $V$.

(ii) Let $\psi_h(z):=f(S_h;z)-\nu_R(h;r)$. By \eqref{eq:compat} and \eqref{eq:Tform}, as $S_h$
fixes $a$ and maps $r$ to $hr$,
\[ \psi_h(T_gz)-\psi_h(z)=\bigl[\nu_R(g;hr)-\nu_R(g;r)\bigr]-\bigl[\nu_R(h;gr)-\nu_R(h;r)\bigr] . \]
By (i), $\nu_R(h;r)+\nu_R(g;hr)-\nu_R(h+g;r)=c_0(h,g)$ and
$\nu_R(g;r)+\nu_R(h;gr)-\nu_R(g+h;r)=c_0(g,h)$; subtracting, the difference of the two brackets
is $\Alt(c_0)(h,g)=\lambda_h(g)$.
By Lemma~\ref{lem:halves}(a), $\lambda_h$ is a character of $V$. By Lemma~\ref{lem:eigen},
$\lambda_h\in\Lambda$ and $\psi_h=\langle\lambda_h,x\rangle+\eta_T(h;\cdot)$ with $\eta_T(h;\cdot)\in L^0(Y_T)$. This is
\eqref{eq:Sform}.

(iii) By (ii), $c_0$ and the characters $\lambda_h$ are as in
\S\ref{ssec:twisted}, and $h\mapsto\lambda_h$ is additive. The
cocycle identity $f(S_{h+h'};z)=f(S_h;z)+f(S_{h'};S_hz)$ and \eqref{eq:Sform} give
\[ \delta_V\nu_R(h,h';r)+\delta_V\eta_T(h,h';b)+\langle\lambda_h+\lambda_{h'}-\lambda_{h+h'},x\rangle=0, \]
because $S$ fixes $x$. Hence $\delta_V\eta_T=-c_0$. By \eqref{eq:Tform} and \eqref{eq:Sform}, $f$ is the
pair \eqref{eq:tw}.
\end{proof}

\begin{corollary}\label{cor:assembly}
Let $(\nu_S,\eta_T,\nu_R)$ be a twisted triple with multiplier $c_0$, and $\omega:=\Alt(c_0)$.
Then $\omega\in\bil_a$. If $\omega$ has a half $N\in\bil$, and $\vartheta\colon V\to\T$ is such that
$c_0=N+\delta_V\vartheta$ \textup{(}Lemma~\ref{lem:halves}\textup{(b))}, then
\begin{gather*}
\alpha_S(g;a):=\nu_S(g;a)+\vartheta(g)+N(x,g),\qquad
\alpha_T(h;b):=\eta_T(h;b)+\vartheta(h)+N(y,h),\\
\alpha_R(g;r):=\nu_R(g;r)-\vartheta(g)-N(s,g)
\end{gather*}
are cocycles of the $V$-systems $Y_S,Y_T,Y_R$, and
\[ \tau(\nu_S,\eta_T,\nu_R)=q_S^*\alpha_S+q_T^*\alpha_T+q_R^*\alpha_R+\omega_N . \]
The identity holds exactly, not only up to a coboundary. A half $N\in\bil$ exists if $V$ is a
vector space over $\Fp$, and if $V$ is cyclic \textup{(}then $\omega=0$ and
$N=0$\textup{)}.
\end{corollary}
\begin{proof}
By the definition of a twisted triple, $\omega(h,\cdot)=\lambda_h\in\Lambda$, and
$\omega(\cdot,g)=-\lambda_g\in\Lambda$; with Lemma~\ref{lem:halves}(a), $\omega\in\bil_a$. Let $N\in\bil$ be
a half of $\omega$. Here $N(t,g)=\langle N(\cdot,g),t\rangle$ for $t\in A$ (\S\ref{ssec:cocycles}). The map
$(g;a)\mapsto N(x(a),g)$ has the defect $N(x,g)+N(x+\iota g,g')-N(x,g+g')=N(g,g')$, and likewise for
$y$ on $Y_T$ and $s$ on $Y_R$. Hence the defects of $\alpha_S,\alpha_T,\alpha_R$ are
$-c_0+\delta_V\vartheta+N=0$, $-c_0+\delta_V\vartheta+N=0$ and $c_0-\delta_V\vartheta-N=0$: they are cocycles of the
$V$-systems $Y_S,Y_T,Y_R$. By \eqref{eq:tw}, the pair
$\tau(\nu_S,\eta_T,\nu_R)-q_S^*\alpha_S-q_T^*\alpha_T-q_R^*\alpha_R$ has the $T$-part
\[ -\vartheta(g)-N(x,g)+\vartheta(g)+N(s,g)=N(y,g) \]
and the $S$-part
\[ \langle\lambda_h,x\rangle-\vartheta(h)-N(y,h)+\vartheta(h)+N(s,h)=\langle\lambda_h,x\rangle+N(x,h)=N(h,x) , \]
since $s=x+y$ and $\lambda_h=\omega(h,\cdot)=N(h,\cdot)-N(\cdot,h)$ in $\Lambda$. This is the pair $\omega_N$.
If $V$ is a vector space over $\Fp$, the form $N$ of Lemma~\ref{lem:halves}(d) is a half of
$\omega$ whose characters $N(h,\cdot)$, $N(\cdot,g)$ are of the form $\omega(h',\cdot)$, hence lie in
$\Lambda$. Hence $N\in\bil$. If $V$ is cyclic, $\omega=0$ by Lemma~\ref{lem:halves}(c).
\end{proof}

\begin{proposition}[Twisted sums]\label{thm:general}
Let $V$ be a countable abelian group, and assume \textup{(E)} and \textup{(Z)}.
\begin{enumerate}[label=\textup{(\roman*)}]
\item The twisted sum \eqref{eq:tw} of a twisted triple is a cocycle $\sigma$ of $G$ on $Y$ with
$\square_T\sigma=0$. Hence $\sigma\in\Typ_T(Y)$ and $\ob(\sigma)=0$.
\item Let $f\in\Typ_T(Y)$. Then $\ob(f)=0$ if and only if $f$ is cohomologous to the twisted
sum of a twisted triple.
\end{enumerate}
\end{proposition}
\begin{proof}
(i) Let $(\nu_S,\eta_T,\nu_R)$ be a twisted triple with multiplier $c_0$, and let $(\varphi,\psi)$ be its
twisted sum; recall that $\lambda_h=\Alt(c_0)(h,\cdot)$. As $T_g$ acts on the coordinates $a$ and $r$
by $g$,
\[ \varphi(g;z)+\varphi(g';T_gz)-\varphi(g+g';z)=\delta_V\nu_S(g,g';a)+\delta_V\nu_R(g,g';r)=-c_0(g,g')+c_0(g,g')=0 . \]
As $S_h$ acts on $b$ and $r$ by $h$ and fixes $x$, and as $h\mapsto\lambda_h$ is additive
(Lemma~\ref{lem:halves}(a)),
\[ \psi(h;z)+\psi(h';S_hz)-\psi(h+h';z)=\delta_V\eta_T(h,h';b)+\delta_V\nu_R(h,h';r)=0 . \]
Finally, $S_h$ fixes $a$, and $T_g$ fixes $b$ and translates $x$ by $\iota g$. Hence
\begin{align*}
\varphi(g;S_hz)-\varphi(g;z)&=\nu_R(g;hr)-\nu_R(g;r),\\
\psi(h;T_gz)-\psi(h;z)&=\nu_R(h;gr)-\nu_R(h;r)+\lambda_h(g),
\end{align*}
and the difference of the right sides is $\delta_V\nu_R(h,g)-\delta_V\nu_R(g,h)-\lambda_h(g)=\Alt(c_0)(h,g)-\lambda_h(g)=0$.
Thus \eqref{eq:compat} holds, and the pair is a cocycle $\sigma$ of $G$. Its $T$-part is the sum
of an $S$-invariant and of an $R$-invariant function. Hence
$e(\sigma(T_g;\cdot))\in P_{S,R}(Y)$ for every $g$, $\square_T\sigma=0$ by Lemma~\ref{lem:exact}, and
$\ob(\sigma)=0$ by Proposition~\ref{prop:integrate}.

(ii) If $f=\sigma+\partial F$ with $\sigma$ a twisted sum and $F\in L^0(Y)$, then the $T$-part of $f$
is of the form \eqref{eq:exactT}, and $\ob(f)=0$ by Proposition~\ref{prop:integrate}. Conversely,
let $\ob(f)=0$. By Proposition~\ref{prop:integrate} there are $\theta$, $\nu_S$, $\nu_R$ with
\eqref{eq:exactT}. The cocycle $f-\partial\theta$ satisfies \eqref{eq:Tform}, and by
Proposition~\ref{prop:Spart}(iii) it is the twisted sum of a twisted triple.
\end{proof}

\subsection{The normal form over \texorpdfstring{$\Fp$}{Fp}: proof of Theorem~\ref{thm:Fp}}\label{ssec:proofFp}
\begin{proof}[Proof of Theorem~\ref{thm:Fp}]
By Theorem~\ref{thm:split}, $\ob(f)=0$. By Proposition~\ref{thm:general}(ii), $f$ is cohomologous
to the twisted sum of a twisted triple, with a multiplier $c_0$; and by
Corollary~\ref{cor:assembly}, $\omega=\Alt(c_0)\in\bil_a$, and the twisted sum is equal to
$q_S^*\alpha_S+q_T^*\alpha_T+q_R^*\alpha_R+\omega_N$ for every half $N\in\bil$ of $\omega$. Such $N$ exist, with
the properties stated in the theorem, by Lemma~\ref{lem:halves}(d).
\end{proof}

\subsection{Exact functions}\label{ssec:exact}
The inverse theorem (\S\ref{ssec:proofinverse}) uses only the exactness of the $T$-part of the
vertical characters, that is, Theorem~\ref{thm:obst}. The normal form identifies the exact
functions themselves.

\begin{proof}[Proof of Proposition~\ref{prop:normone}(i),(ii)]
(i) Suppose that $\Psi\circ T_g=e(\nu_S(g;a)+\nu_R(g;r))\,\Psi$ for all $g$. Then $\Delta_{T_g}\Psi$ is the
product of an $S$-invariant and an $R$-invariant function of modulus one, so
$\Delta_{R_k}\Delta_{S_h}\Delta_{T_g}\Psi=1$ for all $g,h,k\in V$, and $\Psi$ is exact. Conversely let $\Psi$
be exact. By Theorem~\ref{thm:ext}, $\Psi=e(\chi(u)+n)$ with $\chi\in\widehat U$ and
$n\in L^0(Y)$. Thus $\Psi\circ\gamma=e(\sigma(\gamma;\cdot))\,\Psi$ for $\gamma\in G$, with the cocycle
$\sigma:=\chi\circ\rho+\partial n$ of $G$ on $Y$. For every $g$ the function
$\Delta_{T_g}\Psi=e(\sigma(T_g;\cdot))$ lies in $P_{S,R}(X)$. By Lemma~\ref{lem:pairexact}, applied to $X$
and the pair $(S,R)$ (by (Z), $X$ is $(S,R)$-QR), it is the product of a $Y_S$-measurable and a $Y_R$-measurable function
of modulus one, that is, $\sigma(T_g;z)=\nu_S(g;a)+\nu_R(g;r)$ for suitable $\nu_S$, $\nu_R$.

(ii) If \eqref{eq:12} holds, then
$\Psi\circ T_g=e\bigl([\alpha_S(g;a)-B(x,g)]+[\alpha_R(g;r)+B(s,g)]\bigr)\Psi$, because $y=s-x$ and
$B(\cdot,g)$ is a character of $A$. Hence $\Psi$ is exact by (i). Conversely let $\Psi$ be exact, and
let $\sigma$, $\nu_S$, $\nu_R$ be as in the proof of (i). The cocycle $\sigma$ satisfies
\eqref{eq:Tform}. Hence by Proposition~\ref{prop:Spart}(iii) it is the twisted sum
$\tau(\nu_S,\eta_T,\nu_R)$ of a twisted triple. As $V$ is a vector space over $\Fp$,
Corollary~\ref{cor:assembly} gives $\sigma=q_S^*\alpha_S+q_T^*\alpha_T+q_R^*\alpha_R+\omega_N$ with $N\in\bil$;
and $\Psi\circ\gamma=e(\sigma(\gamma;\cdot))\Psi$ for $\gamma=T_g$ and $\gamma=S_h$ is \eqref{eq:12}, with
$B=N$.
\end{proof}

\begin{proposition}[Converse]\label{prop:converse}
Let $V$ be a countable abelian group, and assume \textup{(E)} and \textup{(Z)}.
\begin{enumerate}[label=\textup{(\roman*)}]
\item Let $\alpha_S,\alpha_T,\alpha_R$ be cocycles of the $V$-systems $Y_S,Y_T,Y_R$ and $B\in\bil$. Then
the cocycle $\sigma:=q_S^*\alpha_S+q_T^*\alpha_T+q_R^*\alpha_R+\omega_B$ satisfies $\square_T\sigma=0$. Hence
$\sigma\in\Typ_T(Y)$, $\sigma$ is exact for the frame $(T,S,R)$, and $\ob(\sigma)=0$.
\item Every $f\in\Typ_T(Y)$ with $\ob(f)=0$ is cohomologous to an exact cocycle, and is of
type $(T,S,R)$. In particular, for vector spaces over $\Fp$ the type equation for the
direction $T$ implies those for $S$ and $R$ \textup{(}Theorem~\ref{thm:split}\textup{)}.
\item If $U'$ is a compact metrizable abelian group and $\sigma'\colon G\times Y\to U'$ a cocycle such
that $\chi\circ\sigma'\in\Typ_T(Y)$ for every $\chi\in\widehat{U'}$, then the system $Y\times_{\sigma'}U'$ is of
order $(T,S,R)$, that is, it coincides with its box factor $Z_{T,S,R}$.
\end{enumerate}
\end{proposition}
\begin{proof}
(i) The $T$-part of $\sigma$ is $[\alpha_S(g;a)-B(x,g)]+[\alpha_R(g;r)+B(s,g)]$, since $y=s-x$ and
$B(\cdot,g)$ is a character of $A$. Hence $e(\sigma(T_g;\cdot))\in P_{S,R}(Y)$, and Lemma~\ref{lem:exact}
and Proposition~\ref{prop:integrate} apply. (ii) By Proposition~\ref{thm:general}(i),(ii), $f$ is
cohomologous to a cocycle $\sigma$ with $\square_T\sigma=0$, which is exact by Lemma~\ref{lem:exact}; and
the sum of an exact cocycle and of a coboundary is of type $(T,S,R)$, by the same lemma.
(iii) Let $X':=Y\times_{\sigma'}U'$. By (C3), $Z_{T,S,R}(X')$ contains the three invariant factors of
$X'$, which contain those of $Y$. These are $Y_S,Y_T,Y_R$ by Lemma~\ref{lem:strY}(c), and they
generate $Y$. Thus $Y\subseteq Z_{T,S,R}(X')$, and Proposition~\ref{prop:type}(b) applies, with $i$ the
index of the direction $T$.
\end{proof}
\section{The case \texorpdfstring{$V=\Z$}{V=Z}}\label{sec:Z}

In this section $V=\Z$, and (E) and (Z) hold. As in \S\ref{ssec:cocycles} we identify $\widehat\Z$
with $\T$, so that $\Lambda\le\T$, and we put
\[ \gamma:=\iota(1)\in A . \]
Thus $\iota(g)=g\gamma$, and $\langle\lambda,g\gamma\rangle=g\lambda$ for $\lambda\in\Lambda$ and $g\in\Z$. A
quasi-homomorphism $C\in\QH(A;\Lambda)$ is admissible if and only if $C(\gamma)\in\Lambda$. The obstruction
class need not vanish (\S\ref{sec:heis}).

As $G=\Z^2$, a cocycle $f$ of $G$ on $Y$ is determined by the two functions $P:=f(T_1;\cdot)$ and
$Q:=f(S_1;\cdot)$, and a pair $(P,Q)$ of measurable functions on $Y$ arises in this way if and only if
\begin{equation}\label{eq:Z2}
P(S_1z)-P(z)=Q(T_1z)-Q(z) ,
\end{equation}
the case $g=h=1$ of \eqref{eq:compat}: the cocycle is given by the sums of $P$ and of $Q$ along the
orbits, and \eqref{eq:compat} for all $g,h$ follows by induction. Likewise a cocycle of one of the
$\Z$-systems $Y_S,Y_T,Y_R$ is determined by its value at $1$, which is an arbitrary measurable
function. Thus a sum $q_S^*\alpha_S+q_T^*\alpha_T+q_R^*\alpha_R$ of lifted cocycles takes the values
$\alpha_S(1;a)+\alpha_R(1;r)$ at $T_1$ and $\alpha_T(1;b)+\alpha_R(1;r)$ at $S_1$, where $\alpha_S(1;\cdot)$,
$\alpha_T(1;\cdot)$, $\alpha_R(1;\cdot)$ are arbitrary measurable functions on $Y_S$, $Y_T$, $Y_R$.

We first describe the cocycles $f\in\Typ_T(Y)$ in terms of an arbitrary strict cocycle $k$ which
represents $\ob(f)$, without quasi-homomorphisms
(\S\S\ref{ssec:slant}--\ref{ssec:normalk}): $f$ is cohomologous to a sum of lifted cocycles and
a cocycle of the Kronecker system $A^2$ built from $k$, and the classes $\ob(f)$ form the kernel
of a homomorphism $\operatorname{adm}\colon\Hm^3(A,\T)\to\T/\Lambda$. Then we show that every class of
$\Hm^3(A,\T)$ is the class $\ob_C$ of a sum $C$ of the explicit quasi-homomorphisms $E_{\mu,c}$
(\S\ref{ssec:qhZ}), and we prove Theorem~\ref{thm:Z}, Proposition~\ref{prop:normone}(iii) and
Corollary~\ref{cor:classesZ} (\S\ref{ssec:proofsZ}).

\subsection{The slant, and the admissibility class}\label{ssec:slant}
Strict cochains are as in Appendix~\ref{app:coh}. For a strict $3$-cochain $k$ of $A$ and $t\in A$ we
call
\[ k_t(u,v):=k(t,u,v)-k(u,t,v)+k(u,v,t)\qquad(u,v\in A) \]
the \emph{slant} of $k$ by $t$, and for a strict $2$-cochain $q$ we put $q_t(u):=q(t,u)-q(u,t)$.

\begin{lemma}[The slant]\label{lem:slant}
Let $t\in A$.
\begin{enumerate}[label=\textup{(\alph*)}]
\item For every strict $3$-cochain $k$ and all $u,v,w\in A$,
\[ \delta_A(k_t)(u,v,w)=-(\delta_Ak)(t,u,v,w)+(\delta_Ak)(u,t,v,w)-(\delta_Ak)(u,v,t,w)+(\delta_Ak)(u,v,w,t) . \]
So $k_t$ is a strict $2$-cocycle if $k$ is a strict $3$-cocycle. Moreover $k_t(s,t)=k(t,s,t)$ for
all $s\in A$.
\item For every strict $2$-cochain $q$, $(\delta_Aq)_t=-\delta_A(q_t)$, and $q_t(t)=0$.
\item $\Hm^2(A,\T)=0$; more precisely, every strict $2$-cocycle of $A$ is the coboundary of a
strict $1$-cochain. \textup{(}Here $A$ is monothetic, as $\Z\gamma$ is dense in $A$; for other compact
groups, such as $(\Z/2\Z)^2$, the second cohomology need not vanish.\textup{)}
\item If $k$ is a strict $3$-cocycle of $A$, there is a strict $1$-cochain $p$ of $A$ with
$k_\gamma=\delta_Ap$; and for every such $p$
\begin{equation}\label{eq:diag}
k(\gamma,s,\gamma)=p(\gamma)-p(s+\gamma)+p(s)\qquad\text{for every }s\in A .
\end{equation}
\end{enumerate}
\end{lemma}
\begin{proof}
(a) On the right, the eight terms $k(u,v,w)$ (twice), $k(t+u,v,w)$ and $k(u+t,v,w)$,
$k(u,t+v,w)$ and $k(u,v+t,w)$, $k(u,v,t+w)$ and $k(u,v,w+t)$ cancel in pairs, and the remaining
twelve terms are those of $\delta_A(k_t)(u,v,w)$. Moreover $k_t(s,t)=k(t,s,t)-k(s,t,t)+k(s,t,t)$.

(b) Adding $(\delta_Aq)(t,u,v)=q(u,v)-q(t+u,v)+q(t,u+v)-q(t,u)$, $-(\delta_Aq)(u,t,v)$ and
$(\delta_Aq)(u,v,t)$, the terms $\pm q(u,v)$, $\pm q(t+u,v)$ and $\pm q(u,t+v)$ cancel, and what remains is
\[ q(t,u+v)-q(u+v,t)-\bigl(q(t,u)-q(u,t)\bigr)-\bigl(q(t,v)-q(v,t)\bigr)=-\delta_A(q_t)(u,v) . \]

(c) Let $\beta$ be a strict $2$-cocycle of $A$. Subtracting the constant $\beta(0,0)$, which is the
coboundary of a constant, we may assume $\beta(0,0)=0$; then $\beta(u,0)=\beta(0,u)=0$ for all $u$, by
the cocycle identity at $(u,0,0)$ and at $(0,0,u)$.

\emph{$\beta$ is symmetric.} The computation in the proof of Lemma~\ref{lem:halves}(a) holds at
every point, so $\Alt(\beta)(u,v):=\beta(u,v)-\beta(v,u)$ is an alternating bicharacter of $A$. It is
Borel, hence continuous in each variable, as a Borel homomorphism $A\to\T$ is continuous. For
$m,n\in\Z$, $\Alt(\beta)(m\gamma,n\gamma)=mn\,\Alt(\beta)(\gamma,\gamma)=0$. Thus, for each $m$, the continuous
character $\Alt(\beta)(m\gamma,\cdot)$ vanishes on the subgroup $\Z\gamma$, which is dense in $A$
(Lemma~\ref{lem:A2}), and hence everywhere; then, for each $v$, the character $\Alt(\beta)(\cdot,v)$
vanishes on $\Z\gamma$, and hence everywhere. Thus $\Alt(\beta)=0$.

\emph{$\beta$ is a coboundary.} By a theorem of Mackey \cite{Ma57}, in the form of
\cite[Part~III, Theorem~10]{Mo76}, there are a compact metrizable group $E'$ which contains $\T$ as a
closed central subgroup, with $E'/\T\cong A$, and a Borel section $\sigma\colon A\to E'$ of $E'\to A$
with $\sigma(u)\sigma(v)=\sigma(u+v)\,\beta(u,v)$ for all $u,v\in A$. As $\beta$ is symmetric, $\sigma(u)$ and
$\sigma(v)$ commute, so $E'=\sigma(A)\T$ is abelian. By Pontryagin duality, the identity character of
the closed subgroup $\T$ extends to a continuous character $\chi$ of $E'$. Applying $\chi$ gives
$\chi(\sigma(u))+\chi(\sigma(v))=\chi(\sigma(u+v))+\beta(u,v)$, that is, $\beta=\delta_A\rho$ for the Borel
function $\rho:=\chi\circ\sigma$. As every class of $\Hm^2(A,\T)$ has a strict representative
(Appendix~\ref{app:coh}), $\Hm^2(A,\T)=0$.

(d) By (a), $k_\gamma$ is a strict $2$-cocycle, and by (c) it is the coboundary of a strict
$1$-cochain $p$, at every point of $A^2$. At the point $(s,\gamma)$ this is \eqref{eq:diag}, since
$k_\gamma(s,\gamma)=k(\gamma,s,\gamma)$ by (a) and $(\delta_Ap)(s,\gamma)=p(\gamma)-p(s+\gamma)+p(s)$.
\end{proof}

\begin{lemma}[The admissibility class]\label{lem:admclass}
For $\xi\in\Hm^3(A,\T)$ let $k$ be a strict $3$-cocycle which represents $\xi$
\textup{(}Appendix~\ref{app:coh}\textup{)}, let $p$ be as in Lemma~\ref{lem:slant}(d), and put
\[ \operatorname{adm}(\xi):=p(\gamma)\bmod\Lambda\ \in\T/\Lambda . \]
\begin{enumerate}[label=\textup{(\alph*)}]
\item $\operatorname{adm}(\xi)$ does not depend on the choice of $k$ and $p$, and
$\operatorname{adm}\colon\Hm^3(A,\T)\to\T/\Lambda$ is a homomorphism.
\item For $C\in\QH(A;\Lambda)$ one can take $k=\Omega_C$ and $p=C$. Thus
$\operatorname{adm}(\ob_C)=C(\gamma)\bmod\Lambda$, and $C$ is admissible if and only if
$\operatorname{adm}(\ob_C)=0$.
\item If $A$ is finite, of order $n$, then $n\operatorname{adm}(\xi)$ is the invariant $I_\gamma(\xi)$ of
Lemma~\ref{lem:cyclic}.
\end{enumerate}
\end{lemma}
\begin{proof}
(a) Let $k'$ and $p'$ be other choices. By Appendix~\ref{app:coh}, $k'=k+\delta_Aq$ for a strict
$2$-cochain $q$, and by Lemma~\ref{lem:slant}(b), $k'_\gamma=k_\gamma-\delta_A(q_\gamma)=\delta_A(p-q_\gamma)$. Thus
$\chi:=p'-p+q_\gamma$ is a strict $1$-cocycle, that is, a Borel homomorphism $A\to\T$. Such a
homomorphism is continuous. Hence $\chi\in\Lambda$, and $p'(\gamma)-p(\gamma)=\langle\chi,\gamma\rangle-q_\gamma(\gamma)=\chi$
lies in $\Lambda$, as $q_\gamma(\gamma)=0$. The map is additive, as $k\mapsto k_\gamma$ is.

(b) $\Omega_C$ is a strict $3$-cocycle which represents $\ob_C$ (\S\ref{ssec:cocycles}). As $\lambda_C$
is symmetric and $\langle\lambda,\gamma\rangle=\lambda$ for $\lambda\in\Lambda$,
\[ (\Omega_C)_\gamma(u,v)=\langle\lambda_C(u,v),\gamma\rangle-\langle\lambda_C(\gamma,v),u\rangle+\langle\lambda_C(v,\gamma),u\rangle
=\lambda_C(u,v)=(\delta_AC)(u,v) . \]

(c) If $A$ is finite, then $A=\iota(\Z)$ is generated by $\gamma$, which has order $n$, and
$\Lambda=\frac1n\Z/\Z$, so that $n\operatorname{adm}(\xi)\in\T$ is defined. Summing \eqref{eq:diag} over
$s=i\gamma$, $0\le i<n$, the differences telescope, as $n\gamma=0$, and
$I_\gamma(\xi)=\sum_{i=0}^{n-1}k(\gamma,i\gamma,\gamma)=n\,p(\gamma)$.
\end{proof}

\subsection{The normal form in terms of a strict representative}\label{ssec:normalk}
Let $k$ be a strict $3$-cocycle of $A$ and $p$ a strict $1$-cochain with $k_\gamma=\delta_Ap$ and
$p(\gamma)\in\Lambda$. On the rotation $A^2$ of $G$ (Lemma~\ref{lem:A2}) let $\sigma_{k,p}$ be the pair
with the values
\begin{equation}\label{eq:sigmakp}
\sigma_{k,p}(T_1;x,y):=k(\gamma,x,y),\qquad
\sigma_{k,p}(S_1;x,y):=\langle p(\gamma),x\rangle-p(x+y)-k(x,y,\gamma)
\end{equation}
at $T_1$ and $S_1$, and write $\sigma_{k,p}$ also for its pull-back to $Y$ along the Kronecker maps
$(x,y)$.

\begin{proposition}[Normal form]\label{prop:normalk}
\begin{enumerate}[label=\textup{(\alph*)}]
\item $\sigma_{k,p}$ is a cocycle of $G$ on $A^2$, it belongs to $\Typ_T(A^2)$, and $\ob(\sigma_{k,p})$
is the class of $k$. The same holds on $Y$.
\item Let $k$ be a strict $3$-cocycle of $A$, let $p$ be as in Lemma~\ref{lem:slant}(d), and let $f$
be a cocycle of $G$ on $Y$ with
\[ f(T_1;z)=\nu_S(a)+\nu_R(r)+k(\gamma,x,y) \]
for some $\nu_S\in L^0(Y_S)$ and $\nu_R\in L^0(Y_R)$. Then $p(\gamma)\in\Lambda$, and there are
cocycles $\alpha_S,\alpha_T,\alpha_R$ of the $\Z$-systems $Y_S,Y_T,Y_R$ with
\[ f=q_S^*\alpha_S+q_T^*\alpha_T+q_R^*\alpha_R+\sigma_{k,p} . \]
\item Let $f\in\Typ_T(Y)$, let $k$ be a strict $3$-cocycle which represents $\ob(f)$, and let $p$ be as
in Lemma~\ref{lem:slant}(d). Then $p(\gamma)\in\Lambda$, so that $\operatorname{adm}(\ob(f))=0$, and
\[ f\sim q_S^*\alpha_S+q_T^*\alpha_T+q_R^*\alpha_R+\sigma_{k,p} \]
for some cocycles $\alpha_S,\alpha_T,\alpha_R$ of the $\Z$-systems $Y_S,Y_T,Y_R$.
\item The classes $\ob(f)$, $f\in\Typ_T(Y)$, form the subgroup $\ker(\operatorname{adm})$ of
$\Hm^3(A,\T)$. The same holds for the system $A^2$.
\end{enumerate}
\end{proposition}
\begin{proof}
(a) On $A^2$, $T_1$ maps $(x,y)$ to $(x+\gamma,y)$, and $S_1$ maps it to $(x,y+\gamma)$. By
\eqref{eq:cocid} at $(\gamma,x,y,\gamma)$,
\[ k(\gamma,x,y+\gamma)-k(\gamma,x,y)=k(x,y,\gamma)-k(x+\gamma,y,\gamma)+k(\gamma,x+y,\gamma) . \]
As $\langle p(\gamma),x+\gamma\rangle-\langle p(\gamma),x\rangle=p(\gamma)$, the difference of the two sides of
\eqref{eq:Z2} for the pair \eqref{eq:sigmakp} is $k(\gamma,x+y,\gamma)-p(\gamma)+p(x+y+\gamma)-p(x+y)$, which
vanishes by \eqref{eq:diag}. Thus $\sigma_{k,p}$ is a cocycle of $G$. Its $T$-part and the map
$\varphi_k(g;x,y)=k(g\gamma,x,y)$ of Lemma~\ref{lem:explicit} have the same value at $g=1$. By
\eqref{eq:cocid} at $(g'\gamma,g\gamma,x,y)$, the defect
\[ \varphi_k(g;x,y)+\varphi_k(g';x+g\gamma,y)-\varphi_k(g+g';x,y)=k(g'\gamma,g\gamma,x+y)-k(g'\gamma,g\gamma,x) \]
is a function of $x+y$ minus a function of $x$, and so is $\varphi_k(0;x,y)=k(0,0,x+y)-k(0,0,x)$, by
\eqref{eq:cocid} at $(0,0,x,y)$. The map $D(g):=\sigma_{k,p}(T_g;\cdot)-\varphi_k(g;\cdot)$ satisfies $D(1)=0$
and $D(g+g')=D(g)+D(g')\circ T_g+\bigl(\varphi_k(g;\cdot)+\varphi_k(g';T_g\,\cdot)-\varphi_k(g+g';\cdot)\bigr)$, as
$\sigma_{k,p}$ is a cocycle, and $T_g$ maps functions of $x$ and of $x+y$ to functions of $x$ and of $x+y$.
Thus, by induction on $|g|$, $D(g)$ is, for every $g\in\Z$, the sum of a function of $x$ and a function
of $x+y$. Such maps are of the form \eqref{eq:exactT}, so they belong to $\cT(A^2)$ and have the
class $0$ (the remark after Theorem~\ref{thm:obst}, and Theorem~\ref{thm:obst}(ii)). By
Lemma~\ref{lem:explicit}(a), $\varphi_k\in\cT(A^2)$ and its class is the class of $k$. Thus the $T$-part
of $\sigma_{k,p}$ belongs to $\cT(A^2)$, with the class of $k$. The same argument applies on $Y$,
where $x$ and $x+y$ are functions of $a$ and of $r$.

(b) Let $P:=f(T_1;\cdot)$ and $Q:=f(S_1;\cdot)$, and let
\[ \psi(z):=Q(z)+k(x,y,\gamma)-\nu_R(r)+p(s) . \]
$S_1$ fixes $a$, maps $y$ to $y+\gamma$ and $r$ to $1r$; $T_1$ fixes $b$, maps $x$ to $x+\gamma$ and $r$
to $1r$. Thus, by the identity in the proof of (a),
\[ P(S_1z)-P(z)=\nu_R(1r)-\nu_R(r)+k(x,y,\gamma)-k(x+\gamma,y,\gamma)+k(\gamma,s,\gamma) , \]
and \eqref{eq:Z2} and \eqref{eq:diag} give
\[ \psi(T_1z)-\psi(z)=k(\gamma,s,\gamma)+p(s+\gamma)-p(s)=p(\gamma) . \]
Hence $\psi(T_gz)-\psi(z)=g\,p(\gamma)$ for all $g\in\Z$, and by Lemma~\ref{lem:eigen},
$p(\gamma)\in\Lambda$ and $\psi=\langle p(\gamma),x\rangle+\eta$ with $\eta\in L^0(Y_T)$. Thus
\[ f(T_1;z)=\nu_S(a)+\nu_R(r)+k(\gamma,x,y),\qquad
f(S_1;z)=\eta(b)+\nu_R(r)+\langle p(\gamma),x\rangle-p(s)-k(x,y,\gamma) . \]
Let $\alpha_S,\alpha_T,\alpha_R$ be the cocycles with $\alpha_S(1;\cdot)=\nu_S$, $\alpha_T(1;\cdot)=\eta$ and
$\alpha_R(1;\cdot)=\nu_R$. The cocycle $q_S^*\alpha_S+q_T^*\alpha_T+q_R^*\alpha_R+\sigma_{k,p}$ of $G$ takes the
same values as $f$ at $T_1$ and at $S_1$. Hence it is $f$.

(c) By Lemma~\ref{lem:explicit}(b) there are $\theta$, $\nu_S$ and $\nu_R$ with
$f(T_g;\cdot)=\Delta_{T_g}\theta+\nu_S(g;\cdot)+\nu_R(g;\cdot)+k(g\gamma,x,y)$ for all $g$; apply (b) to the
cocycle $f-\partial\theta$, with the functions $\nu_S(1;\cdot)$ and $\nu_R(1;\cdot)$.

(d) By (c), $\ob(f)\in\ker(\operatorname{adm})$ for $f\in\Typ_T(Y)$. Conversely, let
$\xi\in\ker(\operatorname{adm})$, and let $k$ and $p$ be as in Lemma~\ref{lem:admclass}; then
$p(\gamma)\in\Lambda$, and by (a) the cocycles $\sigma_{k,p}$ of $Y$ and of $A^2$ belong to $\Typ_T(Y)$ and
to $\Typ_T(A^2)$ and have the class $\xi$. As $A^2$ satisfies (E) and (Z), with the same $\Lambda$ and
$A$ (Lemma~\ref{lem:A2}), (c) applies to $A^2$ as well.
\end{proof}

\subsection{Quasi-homomorphisms and their classes}\label{ssec:qhZ}
Every quasi-homomorphism $C\in\QH(A;\Lambda)$ gives the class $\ob_C=\ob(\varphi_C)$
(Theorem~\ref{thm:obst}(iii)), and by Lemma~\ref{lem:admclass}(b) and Proposition~\ref{prop:normalk}(d) this is
the class of an element of $\Typ_T(Y)$ only if $C$ is admissible. If $C$ takes its values in
$\Lambda$, then $\ob_C=0$: the function $q(v_1,v_2):=\langle C(v_2),v_1\rangle$ is defined, and
$\delta_Aq=-\Omega_C$. Thus the classes $\ob_C$ come from the maps $C$ which are homomorphisms modulo
$\Lambda$ without being $\Lambda$-valued. If moreover $C$ is admissible, the values of $C$ on the dense
subgroup $\iota(V)$ lie in $\Lambda$. In particular $\ob_C=0$ for admissible $C$ if $A$ is finite.

\begin{lemma}\label{lem:H3Z}
Let $\Lambda\le\T$ be a countable subgroup and $A=\widehat\Lambda$. For $\mu\in\Lambda$, $c\in\Lambda_\R$
and $\ell:=c\bmod1\in\Lambda$,
\[ \Omega_{E_{\mu,c}}(v_1,v_2,v_3)=\langle\ell,v_1\rangle\,n_\mu(v_2,v_3),\qquad
n_\mu(t,t'):=\{\langle\mu,t\rangle\}+\{\langle\mu,t'\rangle\}-\{\langle\mu,t+t'\rangle\}\in\{0,1\} ; \]
the map $C\mapsto\ob_C$ is additive; and every class in $\Hm^3(A,\T)$ is $\ob_C$ for some
$C=\sum_{j=1}^mE_{\mu_j,c_j}$ with $\mu_j\in\Lambda$, $c_j\in\Lambda_\R$.
\end{lemma}
\begin{proof}
The first two assertions are clear from the definitions, since $\lambda_{E_{\mu,c}}=n_\mu\cdot\ell$
and $\Omega_C$ is additive in $C$. The last assertion is proved in Appendix~\ref{app:coh}
(\S\ref{ssec:proofH3Z}), by reduction to the groups $\T^d\times\Z/N\Z$, using Austin's computation
of the cohomology of tori \cite[Proposition~A.3]{Au15b}.
\end{proof}
By Corollary~\ref{cor:Sym}, $\Hm^3(A,\T)\cong\operatorname{Sym}^2(\Lambda)$, with
$\ob_{E_{\mu,c}}$ corresponding to $\ell\mu$. When $A$ is a torus, this
description of $\Hm^3(A,\T)$ and the last assertion of the lemma are due to Austin
\cite[Proposition~A.3 and Corollary~A.4]{Au15b}: his representatives
$\sum_mn_{\tau_m}(v_1,v_2)\,\langle\chi_m,v_3\rangle$ differ from the sums
$\sum_m\langle\chi_m,v_1\rangle\,n_{\tau_m}(v_2,v_3)$ of cocycles of the form in the lemma by the coboundary of the
strict cochain $\sum_mn_{\tau_m}(v_1,v_2)\,\langle\chi_m,v_1+v_2\rangle$ (the cochain $Q$ of the proof of
Corollary~\ref{cor:Sym}, with $(\ell,\mu)=(\tau_m,\chi_m)$).

\begin{corollary}\label{cor:Oker}
The group $\mathcal O=\{\ob_C:\ C\in\QH(A;\Lambda)\ \text{admissible}\}$ of
Corollary~\ref{cor:classesZ} is the subgroup $\ker(\operatorname{adm})$ of $\Hm^3(A,\T)$, and it depends
only on $\Lambda$. A quasi-homomorphism $C$ is admissible if and only if $\ob_C\in\mathcal O$.
\end{corollary}
\begin{proof}
By Lemma~\ref{lem:admclass}(b), a class $\ob_C$ lies in $\ker(\operatorname{adm})$ if and only if $C$ is
admissible. As every class is of the form $\ob_C$ (Lemma~\ref{lem:H3Z}), $\ker(\operatorname{adm})=\mathcal O$,
and $C$ is admissible if and only if $\ob_C\in\mathcal O$. The group $A$, the element $\gamma=\iota(1)$
and the homomorphism $\operatorname{adm}$ depend only on $\Lambda$.
\end{proof}

Thus whether $C$ is admissible depends only on the class $\ob_C$, and $\mathcal O$ is a proper
subgroup of $\Hm^3(A,\T)$ as soon as some $C\in\QH(A;\Lambda)$ is not admissible. For finite $\Lambda$,
of order $n$, $\mathcal O=0$, and $I_\gamma(\ob_C)=n\,C(\gamma)$ by Lemma~\ref{lem:admclass}(b),(c).
Explicitly, $\Phi(\ell\mu)=\ob_{E_{\mu,\{\ell\}}}$ (Corollary~\ref{cor:Sym}), so Lemma~\ref{lem:admclass}(b) gives
$\operatorname{adm}(\Phi(\ell\mu))=\{\ell\}\{\mu\}\bmod\Lambda$ for $\ell,\mu\in\Lambda$, and
\[ \mathcal O=\Phi\Bigl(\Bigl\{\textstyle\sum_j\ell_j\mu_j:\ \sum_j\{\ell_j\}\{\mu_j\}\bmod1\in\Lambda\Bigr\}\Bigr) . \]
For instance, if $\Lambda=\Z\alpha$ with $\alpha=\tilde\alpha\bmod1$ for an irrational $\tilde\alpha\in(0,1)$, then
$\Hm^3(A,\T)\cong\Z$ is generated by $\Phi(\alpha\alpha)$, and $m\Phi(\alpha\alpha)\in\mathcal O$ if and only if
$m\tilde\alpha^2\in\Z\tilde\alpha+\Z$. Hence $\mathcal O=\Hm^3(A,\T)$ for $\tilde\alpha=(\sqrt5-1)/2$, $\mathcal O$ has
index $16$ for $\tilde\alpha=\sqrt5/4$, and $\mathcal O=0$ for transcendental $\tilde\alpha$.

\subsection{Proofs of Theorem~\ref{thm:Z}, Proposition~\ref{prop:normone}(iii) and Corollary~\ref{cor:classesZ}}\label{ssec:proofsZ}
\begin{proof}[Proof of Theorem~\ref{thm:Z}]
By Lemma~\ref{lem:H3Z} there is $C=\sum_jE_{\mu_j,c_j}\in\QH(A;\Lambda)$ with $\ob_C=\ob(f)$. By
Proposition~\ref{prop:normalk}(c), applied with $k=\Omega_C$ and $p=C$ (Lemma~\ref{lem:admclass}(b)),
$C(\gamma)\in\Lambda$, that is, $C$ is admissible, and
$f\sim q_S^*\alpha_S+q_T^*\alpha_T+q_R^*\alpha_R+\sigma_{\Omega_C,C}$ for some cocycles $\alpha_S,\alpha_T,\alpha_R$.
Now $\sigma_{\Omega_C,C}(T_1;\cdot)=\langle\lambda_C(x,y),\gamma\rangle=C(x)+C(y)-C(x+y)$, while
$\sigma^C(T_1;\cdot)=C(y)$; and, as $\mu_1(y)=C(\gamma)-\lambda_C(y,\gamma)$ (\S\ref{ssec:cocycles}),
\[ \sigma_{\Omega_C,C}(S_1;\cdot)=\langle C(\gamma),x\rangle-C(x+y)-\langle\lambda_C(y,\gamma),x\rangle
=\langle\mu_1(y),x\rangle-C(x+y)=\sigma^C(S_1;\cdot)-C(x+y) . \]
So $\sigma_{\Omega_C,C}=\sigma^C+q_S^*\beta_S+q_R^*\beta_R$ for the cocycles $\beta_S,\beta_R$ of $Y_S,Y_R$ with
$\beta_S(1;\cdot)=C(x)$ and $\beta_R(1;\cdot)=-C(x+y)$, and
$f\sim q_S^*(\alpha_S+\beta_S)+q_T^*\alpha_T+q_R^*(\alpha_R+\beta_R)+\sigma^C$. Moreover $\ob_C=\ob(f)$ by the
choice of $C$.

If $\ob(f)=0$, Proposition~\ref{prop:normalk}(c) with $k=0$ and $p=0$ gives $f\in\Lift(Y)$.
Conversely, if $f\in\Lift(Y)$, then $f(T_g;z)=\Delta_{T_g}F(z)+\alpha_S(g;a)+\alpha_R(g;r)$ for some
$F\in L^0(Y)$ and cocycles $\alpha_S,\alpha_R$, and $\ob(f)=0$ by Proposition~\ref{prop:integrate}.
\end{proof}

\begin{proof}[Proof of Proposition~\ref{prop:normone}(iii)]
If \eqref{eq:12} holds with $B=0$, then $\Psi\circ T_g=e(\alpha_S(g;a)+\alpha_R(g;r))\,\Psi$, and $\Psi$ is
exact by part~(i). Conversely, let $\Psi$ be exact, and let $\sigma$, $\nu_S$, $\nu_R$ be as in the proof of
part~(i) in \S\ref{ssec:exact}, so that $\Psi\circ T_g=e(\sigma(T_g;\cdot))\,\Psi$,
$\Psi\circ S_h=e(\sigma(S_h;\cdot))\,\Psi$ and $\sigma(T_1;z)=\nu_S(1;a)+\nu_R(1;r)$.
Proposition~\ref{prop:normalk}(b) with $k=0$ and $p=0$ gives
$\sigma=q_S^*\alpha_S+q_T^*\alpha_T+q_R^*\alpha_R$; at $T_g$ and $S_h$ this is \eqref{eq:12} with $B=0$.
\end{proof}

\begin{proof}[Proof of Corollary~\ref{cor:classesZ}]
By the remark after Theorem~\ref{thm:obst}, $\Lift(Y)\subseteq\Typ_T(Y)$. By
Proposition~\ref{prop:integrate}, $f\mapsto\ob(f)$ is a homomorphism on $\Typ_T(Y)$. By
Theorem~\ref{thm:Z} its kernel is $\Lift(Y)$, and by Proposition~\ref{prop:normalk}(d) and
Corollary~\ref{cor:Oker} its image is $\ker(\operatorname{adm})=\mathcal O$, which depends only on $\Lambda$.
By Lemma~\ref{lem:A2} the same holds for the system $A^2$, with the same group $\mathcal O$. By
Theorem~\ref{thm:descent}(ii), the pull-back $f'\circ\pi$ of a cocycle $f'\in\Typ_T(A^2)$ along
$\pi=(x,y)\colon Y\to A^2$ lies in $\Typ_T(Y)$, and $\ob(f'\circ\pi)=\ob(f')$; and lifted cocycles pull
back to lifted cocycles. Thus the pull-back induces a homomorphism
\[ \Typ_T(A^2)/\Lift(A^2)\to\Typ_T(Y)/\Lift(Y) \]
which commutes with the two isomorphisms onto $\mathcal O$. Hence it is an isomorphism.
\end{proof}
\begin{remark}\label{rem:Zroute}
Proposition~\ref{prop:normalk} uses neither quasi-homomorphisms nor Proposition~\ref{prop:Spart},
and of Appendix~\ref{app:coh} only the facts on strict cochains: it gives the normal form of
Theorem~\ref{thm:Z} with $\sigma^C$ replaced by $\sigma_{k,p}$, for any strict cocycle $k$ which
represents the class, and Corollary~\ref{cor:classesZ} with $\mathcal O$ replaced by
$\ker(\operatorname{adm})$. Lemma~\ref{lem:H3Z}, that is, the computation in Appendix~\ref{app:coh}, is
used only to make the cocycle explicit, as $\sigma^C$ with $C=\sum_jE_{\mu_j,c_j}$, and to identify
$\ker(\operatorname{adm})$ with $\mathcal O$.
\end{remark}
\section{An example for \texorpdfstring{$V=\Z$}{V=Z}: a Heisenberg nilsystem}\label{sec:heis}

For $V=\Z$ the obstruction class does not vanish in general, and the inverse theorem with
exact functions can fail. The simplest example is a nilsystem on the Heisenberg
nilmanifold, with two commuting translations, built on the golden ratio.

\subsection{The system}
Let $V=\Z$, so that $G=\Z^2$, and identify $\widehat\Z=\T$ as in \S\ref{ssec:cocycles}. Let
\[ \tilde\alpha:=\tfrac{\sqrt5-1}2,\qquad\alpha:=\tilde\alpha\bmod1\in\T,\qquad\Lambda:=\Z\alpha\le\T . \]
As $\alpha$ has infinite order, we can identify $A=\widehat\Lambda$ with $\T$ by
$\langle k\alpha,t\rangle:=kt$ for $k\in\Z$, $t\in\T$. Then $\iota(g)=g\alpha$. Let
\[ C:=E_{\alpha,-\tilde\alpha},\qquad\text{that is,}\qquad C(t)=-\tilde\alpha\,\{t\}\bmod1\qquad(t\in A=\T) . \]
Then $\lambda_C(t,t')=-n(t,t')\,\alpha$ with $n(t,t'):=\{t\}+\{t'\}-\{t+t'\}\in\{0,1\}$. Hence
$C\in\QH(A;\Lambda)$. As $\tilde\alpha^2=1-\tilde\alpha$, we have $C(\iota1)=-\tilde\alpha^2\bmod1=\alpha\in\Lambda$, and
$C$ is admissible. For $h\in\Z$ and $y\in\T$, $\{y+h\alpha\}=\{y\}+h\tilde\alpha-N_h(y)$ with the integer
$N_h(y):=\lfloor\{y\}+h\tilde\alpha\rfloor$. Hence
\[ \mu_h(y)=C(y+h\alpha)-C(y)=\bigl(-h\tilde\alpha^2+\tilde\alpha N_h(y)\bigr)\bmod1=\bigl(h+N_h(y)\bigr)\,\alpha , \]
and the cocycle $\sigma^C$ of the rotation of $G$ on $A^2=\T^2$ (Lemma~\ref{lem:A2}) is
\begin{equation}\label{eq:sigmaheis}
\sigma^C(T_g;x,y)=-g\,\tilde\alpha\,\{y\},\qquad\sigma^C(S_h;x,y)=\bigl(h+N_h(y)\bigr)\,x\qquad(g,h\in\Z) .
\end{equation}
Let $X:=A^2\times_{\sigma^C}\T=\T^3$, with Haar measure, and write $T:=T_1$, $S:=S_1$ and
$N(y):=N_1(y)=1_{\{\{y\}\ge1-\tilde\alpha\}}$. Thus
\[ T(x,y,u)=\bigl(x+\alpha,\ y,\ u-\tilde\alpha\{y\}\bigr),\qquad S(x,y,u)=\bigl(x,\ y+\alpha,\ u+(1+N(y))\,x\bigr) . \]
We call the $\sigma$-algebra of the functions of $(x,y)$ on $X$ the \emph{base}.

Let $\mathsf H$ be the Heisenberg group, that is, $\R^3$ with the product
$(x,y,u)(x',y',u')=(x+x',\,y+y',\,u+u'+xy')$. Then $\Z^3$ is a discrete cocompact subgroup, and
$[0,1)^3$ is a fundamental domain for the right action of $\Z^3$ on $\mathsf H$.

\begin{proposition}[A Heisenberg nilsystem]\label{prop:heis}
\begin{enumerate}[label=\textup{(\alph*)}]
\item After the change of coordinates $u\mapsto-u$, the maps $T$ and $S$ are the left
translations of the nilmanifold $\mathsf H/\Z^3$ by the elements $(\tilde\alpha,0,0)$ and
$(0,1+\tilde\alpha,0)$, written in the fundamental domain $[0,1)^3$.
\item The action of $G$ on $X$ is ergodic, and $Z_{T,S}(X)$, $Z_{S,R}(X)$ and $Z_{R,T}(X)$ are
equal to the base. Hence the invariant factors of $X$ are $Y_S=\sigma(x)$, $Y_T=\sigma(y)$ and
$Y_R=\sigma(x+y)$, $Y$ is the base, $X$ satisfies \textup{(E)} and \textup{(Z)}, and its group of
eigenvalues and its Kronecker group are $\Lambda$ and $A$.
\item $\tn{e(ku)}_{T,S,R}^8=2/3$ for every integer $k\ne0$, and $Z_{T,S,R}(X)=X$. Thus $X=Y\times_\rho U$,
with $U=\T$ and $\rho=\sigma^C$, is a presentation as in Theorem~\ref{thm:ext}.
\item $\ob(k\sigma^C)=\ob_{kC}\ne0$ for every integer $k\ne0$. Consequently every exact function of
$X$ is a function of $(x,y)$, and the functions $\varphi(x,y)\,e(ku)$ with $k\ne0$ and
$0\ne\varphi\in L^\infty(Y)$ have positive box seminorm and are orthogonal to all exact functions.
\end{enumerate}
\end{proposition}
\begin{proof}
(a) Let $(x,y,u)\in[0,1)^3$. In $\mathsf H$ we have
$(\tilde\alpha,0,0)(x,y,u)=(x+\tilde\alpha,\,y,\,u+\tilde\alpha y)$, and the right multiplication by
$(-\lfloor x+\tilde\alpha\rfloor,0,p)\in\Z^3$ with a suitable $p\in\Z$ brings this point to
$(\{x+\tilde\alpha\},\,y,\,\{u+\tilde\alpha y\})$. Likewise $(0,1+\tilde\alpha,0)(x,y,u)=(x,\,y+1+\tilde\alpha,\,u)$,
and the right multiplication by $(0,-m,p)$ with $m:=\lfloor y+1+\tilde\alpha\rfloor=1+N(y)$ brings this
point to $(x,\,\{y+\tilde\alpha\},\,\{u-(1+N(y))x\})$. These are the maps $T$ and $S$ after the change
of sign of $u$. The two elements commute modulo the lattice:
$(\tilde\alpha,0,0)(0,1+\tilde\alpha,0)=(0,1+\tilde\alpha,0)(\tilde\alpha,0,0)\cdot(0,0,\tilde\alpha(1+\tilde\alpha))$, and
$(0,0,\tilde\alpha(1+\tilde\alpha))=(0,0,1)$ is a central element of $\Z^3$.

(b) \emph{Step 1: ergodicity.} Let $f\in L^2(X)$ be $T$-invariant, and
$f=\sum_{k\in\Z}f_k(x,y)\,e(ku)$ its Fourier expansion in $u$. The invariance says that
$f_k(x+\alpha,y)=e(k\tilde\alpha\{y\})\,f_k(x,y)$. Thus for almost every $y$ the function
$f_k(\cdot,y)\in L^2(\T)$ is an eigenfunction of the rotation by $\alpha$, with the eigenvalue
$k\tilde\alpha\{y\}\bmod1$. The eigenvalues of this rotation are the elements of $\Lambda=\Z\alpha$, and
for $k\ne0$ the set of the $y$ with $k\tilde\alpha\{y\}\in\Z\tilde\alpha+\Z$ is countable. Thus $f_k=0$ for
$k\ne0$. Hence a $G$-invariant function is a function of $(x,y)$, and it is constant by
Lemma~\ref{lem:A2}.

\emph{Step 2: the seminorms of $E_k:=e(ku)$, $k\ne0$, along the pairs vanish.} For a function
$F$ on the base and a direction $D$, the conditional expectation $\E(F\mid\cI_X(D))$ is the
limit of F\o lner averages of the functions $F\circ d$, $d\in D$. Hence it is the conditional
expectation of $F$ on the $D$-invariant functions of the base, which are the functions of
$y$, of $x$ and of $x+y$ for $D=T,S,R$ (Lemma~\ref{lem:A2}). Under the Haar measure of $\T^2$
any two of $x$, $y$, $x+y$ are independent and uniformly distributed. By
\eqref{eq:sigmaheis},
\[ \Delta_{T_g}E_k=e\bigl(-kg\tilde\alpha\{y\}\bigr),\qquad\Delta_{S_h}E_k=e\bigl(k(h+N_h(y))\,x\bigr) . \]
The first function depends on $y$ only. Hence for $g\ne0$
\[ \bigl|\E(\Delta_{T_g}E_k\mid\cI(S))\bigr|=\bigl|\E(\Delta_{T_g}E_k\mid\cI(R))\bigr|
=\Bigl|\int_0^1e(-kg\tilde\alpha t)\,dt\Bigr|\le\frac1{\pi|kg|\tilde\alpha} . \]
Let $h\ge1$ and $m:=\lfloor h\tilde\alpha\rfloor$. Then $N_h(y)=m$ if $\{y\}<1-\{h\tilde\alpha\}$ and
$N_h(y)=m+1$ otherwise. Given $x+y=s$, the point $y$ is uniformly distributed and $x=s-y$.
Hence
\[ \E(\Delta_{S_h}E_k\mid\cI(R))=\sum_{j\in\{m,m+1\}}e\bigl(k(h+j)s\bigr)\int_{I_j}e\bigl(-k(h+j)t\bigr)\,dt, \]
where $I_m=[0,1-\{h\tilde\alpha\})$ and $I_{m+1}=[1-\{h\tilde\alpha\},1)$. Each of the two integrals has
modulus at most $1/(\pi|k|(h+j))\le1/(\pi|k|h)$. Hence
$|\E(\Delta_{S_h}E_k\mid\cI(R))|\le2/(\pi|k|h)$. Let $\Phi_n:=\{1,\dots,n\}$, a F\o lner sequence of
$\Z$. By \eqref{eq:recursion} for $d=2$,
\[ \tn{E_k}_{S,T}^4=\lim_n\E_{g\in\Phi_n}\bigl\|\E(\Delta_{T_g}E_k\mid\cI(S))\bigr\|_2^2
\le\lim_n\frac1n\sum_{g=1}^n\frac1{(\pi kg\tilde\alpha)^2}=0, \]
likewise $\tn{E_k}_{R,T}=0$, and
\[ \tn{E_k}_{R,S}^4=\lim_n\E_{h\in\Phi_n}\bigl\|\E(\Delta_{S_h}E_k\mid\cI(R))\bigr\|_2^2
\le\lim_n\frac1n\sum_{h=1}^n\frac4{(\pi kh)^2}=0 . \]

\emph{Step 3: the box factors of the pairs.} Let $(D,D')$ be one of the three pairs. By (C3),
$Z_{D,D'}(X)$ contains $\cI(D)\vee\cI(D')$, which contains the base, since any two of $x$, $y$,
$x+y$ generate it. As $X$ is an ergodic skew product over the base, (K2) shows that
$Z_{D,D'}(X)$ is the factor of the functions which are invariant under $u\mapsto u+l$, $l\in L$,
for a closed subgroup $L\le\T$. If $L\ne\T$, then $L$ is finite, of order $k\ge1$ say. The
function $E_k$ is invariant under the translations by $L$ and therefore
$Z_{D,D'}(X)$-measurable, and $\tn{E_k}_{D,D'}>0$ by (C3). This contradicts Step~2. Thus
$L=\T$, and $Z_{D,D'}(X)$ is the base. Then $\cI_X(D)\subseteq Z_{D,D'}(X)$ consists of the
$D$-invariant functions of the base. Hence the invariant factors are those of $A^2$, $Y$ is the
base, and (Z) holds because the base is generated by any two of them. The remaining
statements are contained in Lemma~\ref{lem:A2}.

(c) Let $k\ne0$. By \eqref{eq:recursion} for the frame $(T,S,R)$, whose last entry is $R$, and
then for the frame $(T,S)$, with the F\o lner sequences $\Phi_n=\{1,\dots,n\}$ of $\Z$,
\[ \tn{E_k}_{T,S,R}^8=\lim_n\E_{j\in\Phi_n}\tn{\Delta_{R_j}E_k}_{T,S}^4
=\lim_n\E_{j\in\Phi_n}\lim_m\E_{h\in\Phi_m}\bigl\|\E(\Delta_{S_h}\Delta_{R_j}E_k\mid\cI(T))\bigr\|_2^2 . \]
By the cocycle identity and \eqref{eq:sigmaheis}, $\Delta_{R_j}E_k=e(k\,\sigma^C(R_j;\cdot))$ with
\[ \sigma^C(R_j;x,y)=\sigma^C(T_j;x,y-j\alpha)+\sigma^C(S_{-j};x,y)=-j\tilde\alpha\{y-j\alpha\}+\bigl(N_{-j}(y)-j\bigr)\,x . \]
So $\Delta_{S_h}\Delta_{R_j}E_k$ is the product of a function of $y$ of modulus one and of
$e\bigl(k(N_{-j}(y+h\alpha)-N_{-j}(y))\,x\bigr)$. As in Step~2 of (b), the conditional expectation of a
function on the base given $\cI(T)$ is its integral over $x$. As $N_{-j}$ takes integer values,
\[ \bigl\|\E(\Delta_{S_h}\Delta_{R_j}E_k\mid\cI(T))\bigr\|_2^2=m_\T(D_{h,j}),\qquad
D_{h,j}:=\{y\in\T:\ N_{-j}(y+h\alpha)=N_{-j}(y)\} . \]
Let $c_j:=\{-j\tilde\alpha\}$. Then $N_{-j}(y)=\lfloor-j\tilde\alpha\rfloor+1_{I_j}(y)$, where
$I_j:=\{y:\ \{y\}\ge1-c_j\}$ is an arc of length $c_j$. Hence $\T\sm D_{h,j}=I_j\triangle(I_j-h\alpha)$, and
\[ m_\T(D_{h,j})=1-2c_j+2a_j(h\alpha),\qquad a_j(t):=m_\T\bigl(I_j\cap(I_j-t)\bigr) . \]
The function $a_j$ is continuous, with $\int_\T a_j\,dm_\T=c_j^2$, and $h\alpha$ is equidistributed in $\T$.
Hence the inner limit is $1-2c_j(1-c_j)$. As $c_j=\{-j\alpha\}$ is equidistributed in $[0,1)$,
\[ \tn{E_k}_{T,S,R}^8=1-2\int_0^1t(1-t)\,dt=\frac23 . \]
In particular $\tn{E_1}_{T,S,R}>0$. By (C3), $Z_{T,S,R}(X)$ contains $Z_{T,S}(X)$, which is the base
by (b). As in Step~3 of (b), (K2) shows that $Z_{T,S,R}(X)$ is the factor of the functions which
are invariant under $u\mapsto u+l$, $l\in L$, for a closed subgroup $L\le\T$. If $L\ne\{0\}$, then the
character $l\mapsto e(l)$ is not trivial on $L$, so $\E(E_1\mid Z_{T,S,R}(X))=E_1\int_Le(l)\,dm_L(l)=0$, and
$\tn{E_1}_{T,S,R}=0$ by (C3), a contradiction. Thus $L=\{0\}$ and $Z_{T,S,R}(X)=X$. As $Y$ is the base
by (b) and $X=Y\times_{\sigma^C}\T$ is ergodic, $(\T,\sigma^C)$ is a pair as in Theorem~\ref{thm:ext}.

(d) By Theorem~\ref{thm:obst}(iii), $\ob(k\sigma^C)=\ob_{kC}$, the class of the cocycle
\[ \Omega_{kC}(v_1,v_2,v_3)=\langle\lambda_{kC}(v_2,v_3),v_1\rangle=-k\,n(v_2,v_3)\,v_1 . \]
Let $q>|k|$ be an integer and $t_q:=1/q\in A$, an element of order $q$ (not to be confused with
$\gamma=\iota(1)=\alpha$ of \S\ref{sec:Z}). By Lemma~\ref{lem:cyclic}, $I_{t_q}$ is a homomorphism
$\Hm^3(A,\T)\to\T$, and
\[ I_{t_q}(\ob_{kC})=\sum_{i=0}^{q-1}\Omega_{kC}(t_q,it_q,t_q)=-\frac kq\sum_{i=0}^{q-1}n\bigl(\tfrac iq,\tfrac1q\bigr)
=-\frac kq\ne0, \]
because $n(i/q,1/q)=1$ only for $i=q-1$. Thus $\ob_{kC}\ne0$ for $k\ne0$. By
Theorem~\ref{thm:ext} every exact function of $X$ is of the form $\varphi(x,y)\,e(ku)$ with
$k\in\Z$, and by Theorem~\ref{thm:inverse}(i) such a function is exact only if
$\ob(k\sigma^C)=0$, that is, only if $k=0$. It follows that the exact functions are functions of $(x,y)$, and
they are orthogonal to the functions $\varphi(x,y)\,e(ku)$, $k\ne0$; a non-zero function of this
kind has positive box seminorm by (C3), since $Z_{T,S,R}(X)=X$.
\end{proof}

Thus, on the Heisenberg nilsystem $X$, the closed span of the exact functions is $L^2(Y)$, while
the box factor is all of $X$. The functions which are orthogonal to $L^2(Y)$ are not seen by
any exact function, although their box seminorm is positive. In the normal form of
Theorem~\ref{thm:Z}, the cocycle of $X$ is $\sigma^C$ itself. Hence, for $V=\Z$, the quasi-homomorphism term of that theorem can be the
cocycle of a Heisenberg nilsystem. Moreover the class $\ob_C$ generates $\Hm^3(A,\T)\cong\Z$
(Corollary~\ref{cor:Sym}: $\ob_C=-\Phi(\alpha\alpha)$, and $\operatorname{Sym}^2(\Z\alpha)$ is generated by
$\alpha\alpha$). Thus, by Corollary~\ref{cor:classesZ}, $\Typ_T(Y)/\Lift(Y)\cong\Z$ for this system, and is generated by
the class of $\sigma^C$.

\appendix
\section{Compact extensions: proofs of (K3)--(K5)}\label{app:compact}

We prove (K3)--(K5) of \S\ref{ssec:compact}. Here $\Gamma$ is a countable abelian group acting on $(X,\mu)$, not necessarily ergodically,
$\cZ$ is a factor of $X$ with disintegration $\mu=\int\mu_z\,dz$, and $H\le\Gamma$. The subgroup $H$
acts on $(X\times X,\mu\times_\cZ\mu)$ by $h^\Delta=h\times h$, and $P_H$ denotes the orthogonal
projection of $L^2(\mu\times_\cZ\mu)$ onto the $H^\Delta$-invariant functions. For
$K\in L^2(\mu\times_\cZ\mu)$ and $f\in L^\infty(\mu)$ let
\[ (K*f)(x):=\int K(x,x')\,f(x')\,d\mu_z(x')\qquad(x\text{ in the fibre of }z). \]
Then $K*f\in L^2(\mu)$ and $\langle K*f,g\rangle=\langle K,g\otimes\ov f\rangle$ for $g\in L^\infty(\mu)$, where
$(g\otimes\ov f)(x,x')=g(x)\ov{f(x')}$. For almost every $z$ the kernel $K$ defines a
Hilbert--Schmidt operator $K_z$ on $L^2(\mu_z)$, and $(K*f)|_z=K_z(f|_z)$,
$\langle K,L\rangle=\int\operatorname{tr}(K_zL_z^*)\,dz$.

\subsection{The criterion}
We use the description of the maximal compact extension by invariant Hilbert--Schmidt kernels.

\begin{theorem}[Furstenberg, Zimmer]\label{thm:FZ}
The closed linear span of the finite-rank $H$-invariant modules over $\cZ$ is $L^2$ of a factor
$\Isom_H(X|\cZ)\supseteq\cZ$ of $X$, and it is the closed linear span of the functions $K*f$, where
$K\in L^\infty(\mu\times_\cZ\mu)$ is $H^\Delta$-invariant and $f\in L^\infty(\mu)$.
\end{theorem}
See \cite{Fu77}, \cite[Chapter~6]{Fu81} and \cite{Zi76a,Zi76b} for ergodic actions,
\cite[\S2]{FK78} for the notion relative to a subgroup, which need not act ergodically,
\cite[Chapters~9, 10]{Gl03}, and \cite{Ja23} for arbitrary groups without assumptions of
ergodicity or countability. The proofs rest on two observations. The orthogonal projections onto
the fibres of a finite-rank $H$-invariant module form an $H^\Delta$-invariant kernel of finite
rank. Conversely, if $K$ is a bounded $H^\Delta$-invariant kernel, the ranges of the spectral
projections of the positive operators $K_zK_z^*$ for the intervals $[\delta,\infty)$, $\delta>0$, are
the fibres of finite-rank $H$-invariant modules, and the projections of $K*f$ onto these modules
converge to $K*f$ as $\delta\to0$. This uses the direct integral decomposition
$L^2(\mu)=\int^\oplus L^2(\mu_z)\,dz$ and the elementary theory of measurable fields of operators
\cite[Part~II, Chapters~1, 2]{Dix81}.

\begin{lemma}\label{lem:invproj}
Let $W_1\to\cZ\leftarrow W_2$ be factor maps of $H$-systems, $f\in L^\infty(W_1)$ with
$P_H(f\otimes\ov f)=0$ in $L^2(W_1\times_\cZ W_1)$, and $\psi\in L^\infty(W_2)$. Then the orthogonal projection
of $f\otimes\psi$ onto the $H$-invariant functions of $L^2(W_1\times_\cZ W_2)$ vanishes.
\end{lemma}
\begin{proof}
Let $(\Phi_n)$ be a F\o lner sequence of $H$. By the mean ergodic theorem the projection is the
limit of the averages $A_n:=\E_{h\in\Phi_n}(f\circ h)\otimes(\psi\circ h)$. By the definition of the relatively
independent joinings and the Cauchy--Schwarz inequality,
\begin{align*}
\|A_n\|_2^2&=\E_{h,h'\in\Phi_n}\int\E\bigl((f\circ h)\ov{(f\circ h')}\bigm|\cZ\bigr)\,\E\bigl((\psi\circ h)\ov{(\psi\circ h')}\bigm|\cZ\bigr)\\
&\le\|\psi\|_\infty^2\Bigl(\E_{h,h'\in\Phi_n}\bigl\|\E\bigl((f\circ h)\ov{(f\circ h')}\bigm|\cZ\bigr)\bigr\|_2^2\Bigr)^{1/2}\\
&=\|\psi\|_\infty^2\,\bigl\|\E_{h\in\Phi_n}(f\otimes\ov f)\circ h^\Delta\bigr\|_{L^2(W_1\times_\cZ W_1)},
\end{align*}
because $\|\E((f\circ h)\ov{(f\circ h')}\mid\cZ)\|_2^2=\langle(f\otimes\ov f)\circ h^\Delta,(f\otimes\ov f)\circ h'^\Delta\rangle$. The right side
converges to $\|\psi\|_\infty^2\,\|P_H(f\otimes\ov f)\|_2=0$.
\end{proof}

\begin{proposition}[The criterion]\label{prop:crit}
For $f\in L^\infty(\mu)$ and a F\o lner sequence $(\Phi_n)$ of $H$ the following are equivalent:
\textup{(a)} $\E(f\mid\Isom_H(X|\cZ))=0$; \textup{(b)} $P_H(f\otimes\ov f)=0$; \textup{(c)}
$\lim_n\E_{h\in\Phi_n}\|\E((f\circ h)\ov f\mid\cZ)\|_2^2=0$.
\end{proposition}
\begin{proof}
By the mean ergodic theorem,
$\|P_H(f\otimes\ov f)\|_2^2=\lim_n\E_{h\in\Phi_n}\langle(f\otimes\ov f)\circ h^\Delta,f\otimes\ov f\rangle
=\lim_n\E_{h\in\Phi_n}\|\E((f\circ h)\ov f\mid\cZ)\|_2^2$. Hence (b) and (c) are equivalent. If (a) holds, the
kernel $K:=P_H(f\otimes\ov f)$ is bounded and $H^\Delta$-invariant, so $K*f\in L^2(\Isom_H(X|\cZ))$ by
Theorem~\ref{thm:FZ}, and $0=\langle K*f,f\rangle=\langle K,f\otimes\ov f\rangle=\|P_H(f\otimes\ov f)\|_2^2$. If (b)
holds, then for every bounded $H^\Delta$-invariant $K$ and every $g\in L^\infty(\mu)$,
$\langle f,K*g\rangle=\ov{\langle K,f\otimes\ov g\rangle}=\ov{\langle K,P_H(f\otimes\ov g)\rangle}=0$ by Lemma~\ref{lem:invproj} for
$W_1=W_2=X$. Hence $f$ is orthogonal to $L^2(\Isom_H(X|\cZ))$ by Theorem~\ref{thm:FZ}.
\end{proof}

\subsection{Proofs of (K3), (K4), (K5)}
\begin{proof}[Proof of \textup{(K3)}]
(a) is Proposition~\ref{prop:crit}. (b) Let $\cA_1:=\Isom_H(W_1|\cZ)$ and let $\mathcal C$ be the
$\sigma$-algebra on $W_1\times_\cZ W_2$ generated by the $\cA_1$-measurable functions of $w_1$ and by the
functions of $w_2$. For $f\in L^\infty(W_1)$ write $f=\E(f\mid\cA_1)+f'$. For $\psi\in L^\infty(W_2)$ the function
$\E(f\mid\cA_1)\otimes\psi$ is $\mathcal C$-measurable, and $f'\otimes\psi$ is orthogonal to $L^2(\mathcal C)$: for
$a\in L^\infty(\cA_1)$, $b\in L^\infty(W_2)$ we have
$\langle f'\otimes\psi,a\otimes b\rangle=\int\E(f'\ov a\mid\cZ)\,\E(\psi\ov b\mid\cZ)=0$, as
$\E(f'\ov a\mid\cZ)=\E(\ov a\,\E(f'\mid\cA_1)\mid\cZ)=0$. Thus the orthogonal complement of $L^2(\mathcal C)$
is the closed span of the functions $f'\otimes\psi$ with $f'\in L^\infty(W_1)$, $\E(f'\mid\cA_1)=0$ and
$\psi\in L^\infty(W_2)$. If $F$ is $H$-invariant, then $\langle F,f'\otimes\psi\rangle$ is the inner product of $F$
with the projection of $f'\otimes\psi$ onto the invariant functions, which vanishes by
Proposition~\ref{prop:crit} and Lemma~\ref{lem:invproj}. Hence $F\in L^2(\mathcal C)$.
\end{proof}

\begin{proof}[Proof of \textup{(K4)}]
Let $X\to\cZ$ be $H_1$-compact and $H_2$-compact, and $P_i:=P_{H_i}$. The representations of $H_1$
and $H_2$ on $L^2(\mu\times_\cZ\mu)$ commute, so $P_1P_2=P_{H_1+H_2}$. Call
$K\in L^2(\mu\times_\cZ\mu)$ \emph{positive} if $K_z$ is a positive operator for almost every $z$.
Equivalently, $\langle K,g\otimes\ov g\rangle\ge0$ for all $g\in L^\infty(\mu)$. Indeed,
$\langle K,g\otimes\ov g\rangle=\langle K*g,g\rangle=\int\langle K_z(g|_z),g|_z\rangle\,dz$, so one direction is
clear. Conversely, replacing $g$ by $\varphi g$ with $\varphi\in L^\infty(\cZ)$ shows that
$\langle K_z(g|_z),g|_z\rangle\ge0$ for almost every $z$, for each $g$; apply this to the countably
many rational linear combinations $g$ of the indicator functions of a countable algebra of
Borel sets which generates the Borel $\sigma$-algebra of $X$. Their restrictions to each fibre
are dense in $L^2(\mu_z)$, and $K_z$ is bounded. Hence $K_z$ is positive for almost every $z$. The
positive kernels form a closed
convex cone which is invariant under $K\mapsto K\circ\gamma^\Delta$, hence under $P_1$ and $P_2$. It contains
the kernels $g\otimes\ov g$; and for positive $K,L$ we have
$\langle K,L\rangle=\int\operatorname{tr}(K_zL_z)\,dz\ge0$, with equality only if $K_zL_z=0$ for almost
every $z$.

Let $f\in L^\infty(\mu)$ with $\E(f\mid\Isom_{H_1+H_2}(X|\cZ))=0$. We show that $f=0$. By
Proposition~\ref{prop:crit}, $P_1P_2(f\otimes\ov f)=0$. The kernel $K:=P_2(f\otimes\ov f)$ is positive and
bounded, and $P_1K=0$. Let $\varphi\in L^\infty(\mu)$ and $g:=K*\varphi\in L^\infty(\mu)$. The kernel $L:=P_1(g\otimes\ov g)$ is
positive, and $\langle K,L\rangle=\langle P_1K,g\otimes\ov g\rangle=0$. Hence $K_zL_z=0$, and $L_zK_z=0$, for almost
every $z$. Therefore
\[ \|P_1(g\otimes\ov g)\|_2^2=\langle L,g\otimes\ov g\rangle=\int\langle L_zK_z\varphi_z,K_z\varphi_z\rangle\,dz=0 , \]
and $g=0$ by Proposition~\ref{prop:crit}, since $X\to\cZ$ is $H_1$-compact. Thus $K*\varphi=0$ for all
bounded $\varphi$, that is, $K=P_2(f\otimes\ov f)=0$; and $f=0$ by Proposition~\ref{prop:crit}, since
$X\to\cZ$ is $H_2$-compact.
\end{proof}
For finitely generated groups, (K4) is \cite[Proposition~2.3]{FK78}.

\begin{proof}[Proof of \textup{(K5)}]
The $\sigma$-algebra $\cI(H)$ is invariant under $\Gamma$. By \eqref{eq:recursion} for the frame
$(H,H')$ and a F\o lner sequence $(\Phi_n)$ of $H'$,
$\tn{f}_{H,H'}^4=\lim_n\E_{h\in\Phi_n}\|\E((f\circ h)\ov f\mid\cI(H))\|_2^2$ for $f\in L^\infty(\mu)$. By (C3)
and Proposition~\ref{prop:crit}, $\E(f\mid Z_{H,H'}(X))=0$ if and only if
$\E(f\mid\Isom_{H'}(X|\cI(H)))=0$. Hence the two factors coincide. The second equality follows by
(C1).
\end{proof}
\section{Measurable cohomology in degree three}\label{app:coh}

We collect the facts on Moore's measurable cohomology which are used in Part~II, and prove
the last assertion of Lemma~\ref{lem:H3Z}. As a consequence,
$\Hm^3(\widehat\Lambda,\T)\cong\operatorname{Sym}^2(\Lambda)$ (Corollary~\ref{cor:Sym}). Let $A$ be a compact metrizable abelian group, and
$\T$ the trivial $A$-module.

\subsection{Strict cochains}
A \emph{strict} $n$-cochain is an everywhere defined Borel map $A^n\to\T$. The strict cochains
form a complex with the differential $\delta_A$ of \S\ref{ssec:Hm}. This is the complex of Borel
cochains of Moore \cite[Part~III, \S4]{Mo76}, and its cocycles are the strict cocycles. The map
which assigns to a
strict cochain its class modulo null sets induces an isomorphism of the cohomology of this
complex onto $\Hm^n(A,\T)$ \cite[Part~III, Theorem~5]{Mo76}. Thus every class is represented by
a strict cocycle, and two strict cocycles which represent the same class differ by the
coboundary of a strict cochain. A continuous homomorphism $\phi\colon B\to A$ of compact
metrizable abelian groups induces homomorphisms $\phi^*\colon\Hm^n(A,\T)\to\Hm^n(B,\T)$, by
composition of strict cochains with $\phi^{\times n}$. The cochains $\Omega_C$ of
\S\ref{ssec:cocycles} are strict $3$-cocycles.

\emph{Totally ergodic actions.} In Part~II, for $V=\Z$, $\Lambda\le\T$ is the group of eigenvalues. The
exact sequences, the spectral sequence and the facts on cyclic groups recalled below are used only
in Lemma~\ref{lem:torus}, and Lemma~\ref{lem:torus} only in Step~1(d) of \S\ref{ssec:proofH3Z}, for
the finite cyclic factor $\Z/N\Z$ which comes from the torsion of $\Lambda$. If the action of
$\Z^2$ is totally ergodic, that is, if every subgroup of finite index acts ergodically, then
$\Lambda$ is torsion free: an element $\lambda\in\Lambda$ of order $N\ge2$ would give the non-constant
function $e(\langle\lambda,x\rangle)$, which is invariant under $T_N$ and $S_1$. Then $A$ is connected,
every finitely generated subgroup of $\Lambda$ is free, and $N=1$ in Step~1. The proof of
Lemma~\ref{lem:H3Z} then uses only the computation for tori, the continuity theorem and
Step~1(b), and the spectral sequence is not needed. The computations with the spectral sequence,
\eqref{eq:infl} and Lemma~\ref{lem:torus}, were carried out by Claude.

We use the following further results. In the first two, $G$ is a locally compact second
countable group, and a $G$-module is a Polish abelian group with a continuous action of $G$.
\emph{Exact sequences} \cite[Part~III, Proposition~21]{Mo76}: a short exact
sequence of $G$-modules gives the usual long exact sequence of measurable cohomology
groups. \emph{Spectral sequence} \cite[Part~III, Theorem~9]{Mo76}: if $K$ is a closed normal subgroup
of $G$ and $M$ is a $G$-module, the Hochschild--Serre
spectral sequence converges to $\Hm^*(G,M)$, with $E_2^{p,q}=\Hm^p(G/K,\Hm^q(K,M))$ for every $q$ for
which $\Hm^q(K,M)$ is Hausdorff. We use it only through the following consequence. Let $K$ be
finite and $M=\T$ with the trivial action. Then every $H^q(K,\T)$ is Hausdorff, as the groups of
cochains $K^q\to\T$ are compact, so that the groups of coboundaries are closed. Convergence means
that $\Hm^n(G,\T)$ has a chain of subgroups
$\Hm^n(G,\T)=\mathrm{Fil}^0\supseteq\mathrm{Fil}^1\supseteq\dots\supseteq\mathrm{Fil}^n\supseteq\mathrm{Fil}^{n+1}=0$
with $\mathrm{Fil}^p/\mathrm{Fil}^{p+1}\cong E_\infty^{p,n-p}$, where each $E_\infty^{p,q}$ is a quotient of a
subgroup of $E_2^{p,q}$. As every differential starting on the row $q=0$ vanishes, $E_\infty^{n,0}$ is even
a quotient of $E_2^{n,0}=\Hm^n(G/K,\T)$. Hence $\mathrm{Fil}^n$ is a quotient of $\Hm^n(G/K,\T)$, and
\begin{equation}\label{eq:infl}
\bigl|\Hm^n(G,\T)/\mathrm{Fil}^n\bigr|\le\prod_{q=1}^n\bigl|\Hm^{n-q}(G/K,H^q(K,\T))\bigr| .
\end{equation}
\emph{Continuity}
\cite[Theorem~B]{AM13}: if $(G_m)$ is an inverse sequence of compact groups with second countable
inverse limit $G$, and $M$ is a discrete abelian group or a finite dimensional torus, with trivial
action, then the inflation maps induce an isomorphism $\Hm^n(G,M)\cong\varinjlim_m\Hm^n(G_m,M)$. In
particular, for a profinite group $A$, $\Hm^n(A,\T)=\varinjlim_O H^n(A/O,\T)$, the limit over the open
subgroups under inflation: the countable torsion group $\widehat A$ is the union of an increasing
sequence of finite subgroups $\Lambda_m$, and the open subgroups $\Lambda_m^\perp$ form a decreasing
sequence which is cofinal among all open subgroups. \emph{Tori} \cite[Proposition~A.3]{Au15b}: $\Hm^q(\T^d,\T)\cong\Hm^{q+1}(\T^d,\Z)$
for $q\ge1$, and $\Hm^*(\T^d,\Z)$ is the symmetric algebra on $\widehat{\T^d}\cong\Z^d$, placed in degree
two. Hence $\Hm^1(\T^d,\T)\cong\Z^d$, $\Hm^2(\T^d,\T)=0$, and $\Hm^3(\T^d,\T)\cong\operatorname{Sym}^2(\Z^d)$ is free
abelian of rank $d(d+1)/2$. \emph{Cyclic groups} \cite[\S III.1]{Br82}: for a cyclic group $F$ of
order $N$, $H^1(F,\T)=\widehat F$, $H^2(F,\T)=0$ and $H^3(F,\T)\cong\Z/N\Z$.

\begin{lemma}[Restriction to the identity component]\label{lem:torus}
Let $d\ge0$, let $F$ be a cyclic group of order $N\ge1$, let $G:=\T^d\times F$, and let
$j\colon\T^d\to G$ be the inclusion $t\mapsto(t,0)$. Then the kernel of
$j^*\colon\Hm^3(G,\T)\to\Hm^3(\T^d,\T)$ is finite, of order at most $N^{d+1}$.
\end{lemma}
\begin{proof}
Let $p\colon G\to\T^d$ be the projection. As $p\circ j$ is the identity, so is $j^*p^*$. Hence
$\Hm^3(G,\T)=p^*\Hm^3(\T^d,\T)\oplus\ker j^*$, and $p^*\Hm^3(\T^d,\T)\cong\Hm^3(\T^d,\T)\cong\Z^r$ with
$r:=d(d+1)/2$. We apply the spectral sequence to the finite normal subgroup $K:=\{0\}\times F$ of $G$,
with $G/K$ identified with $\T^d$ by $p$. The group $G$ acts trivially on the groups
$H^q(K,\T)=H^q(F,\T)$, as it is abelian and acts trivially on $\T$. By the facts above, $H^1(F,\T)=\widehat F$, $H^2(F,\T)=0$
and $H^3(F,\T)\cong\Z/N\Z$. Moreover $\widehat F$ is the kernel of multiplication by $N$ on $\T$, so the
long exact sequence of $0\to\widehat F\to\T\xrightarrow{\,N\,}\T\to0$, together with
$\Hm^1(\T^d,\T)\cong\Z^d$ and $\Hm^2(\T^d,\T)=0$, gives $\Hm^2(\T^d,\widehat F)\cong\Z^d/N\Z^d$. Thus, by
\eqref{eq:infl} with $n=3$, the subgroup $\mathrm{Fil}^3$ of $\Hm^3(G,\T)$ has index at most
\[ \bigl|\Hm^2(\T^d,\widehat F)\bigr|\cdot\bigl|\Hm^1(\T^d,H^2(F,\T))\bigr|\cdot\bigl|H^3(F,\T)\bigr|
=N^d\cdot1\cdot N , \]
and it is a quotient of $\Hm^3(\T^d,\T)\cong\Z^r$. Hence $\Hm^3(G,\T)$ is finitely generated, of rank
at most $r$; as it contains $p^*\Hm^3(\T^d,\T)\cong\Z^r$, its rank is $r$. Thus $\mathrm{Fil}^3$, a quotient
of $\Z^r$ of rank $r$, is isomorphic to $\Z^r$ (the kernel of the quotient map is torsion free of rank
$0$, hence zero), so $\mathrm{Fil}^3$ is torsion free. The direct summand $\ker j^*$ has rank $0$, so it is
finite. Hence $\ker j^*\cap\mathrm{Fil}^3=0$, and $\ker j^*$ embeds in $\Hm^3(G,\T)/\mathrm{Fil}^3$. Thus
$|\ker j^*|\le N^{d+1}$.
\end{proof}

\subsection{Cyclic invariants}
For characters $\ell,\mu$ of $A$ let
\[ \omega_{\ell,\mu}(v_1,v_2,v_3):=\langle\ell,v_1\rangle\,n_\mu(v_2,v_3),\qquad
n_\mu(t,t'):=\{\langle\mu,t\rangle\}+\{\langle\mu,t'\rangle\}-\{\langle\mu,t+t'\rangle\}\in\{0,1\} , \]
Each $\omega_{\ell,\mu}$ is a strict $3$-cocycle of $A$, additive in $\ell$. For $A=\widehat\Lambda$ with $\Lambda\le\T$ these are
the cocycles $\Omega_{E_{\mu,c}}$ of Lemma~\ref{lem:H3Z}, with $\ell=c\bmod1$.

\begin{lemma}[Cyclic invariants]\label{lem:cyclic}
Let $\gamma\in A$ be an element of finite order $n$. For a strict $3$-cochain $\Omega$ put
$I_\gamma(\Omega):=\sum_{i=0}^{n-1}\Omega(\gamma,i\gamma,\gamma)$. Then $I_\gamma$ vanishes on the
coboundaries of strict $2$-cochains. Hence it induces a homomorphism
$I_\gamma\colon\Hm^3(A,\T)\to\T$, whose values lie in $\frac1n\Z/\Z$. For characters $\ell,\mu$ of
$A$, $I_\gamma([\omega_{\ell,\mu}])=b\,\langle\ell,\gamma\rangle$ with $b:=n\{\langle\mu,\gamma\rangle\}\in\{0,\dots,n-1\}$.
\end{lemma}
\begin{proof}
For a strict $2$-cochain $\beta$ the sum telescopes cyclically, as $n\gamma=0$:
\[ I_\gamma(\delta_A\beta)=\sum_{i=0}^{n-1}\bigl(\beta(i\gamma,\gamma)-\beta((i+1)\gamma,\gamma)+\beta(\gamma,(i+1)\gamma)-\beta(\gamma,i\gamma)\bigr)=0 . \]
So $I_\gamma$ is defined on $\Hm^3(A,\T)$. It factors through the restriction to the finite cyclic
group $\langle\gamma\rangle$, whose cohomology in positive degrees is annihilated by $n$. Hence
$n\,I_\gamma=0$. Finally $\omega_{\ell,\mu}(\gamma,i\gamma,\gamma)=\langle\ell,\gamma\rangle\,n_\mu(i\gamma,\gamma)$ and
$\{\langle\mu,i\gamma\rangle\}=\{ib/n\}$. Hence
$\sum_{i=0}^{n-1}n_\mu(i\gamma,\gamma)=\sum_{i=0}^{n-1}\bigl(\{ib/n\}+b/n-\{(i+1)b/n\}\bigr)=b$.
\end{proof}

\subsection{Proof of Lemma~\ref{lem:H3Z}}\label{ssec:proofH3Z}
Let $\Lambda\le\T$ be a countable subgroup and $A=\widehat\Lambda$. As $\Omega_{E_{\mu,c}}=\omega_{\ell,\mu}$ with
$\ell=c\bmod1$, as $C\mapsto\ob_C$ is additive and $\omega_{\ell,\mu}$ is additive in $\ell$, we have to
show that the classes $[\omega_{\ell,\mu}]$, $\ell,\mu\in\Lambda$, generate $\Hm^3(A,\T)$.

\emph{Step 1: $\Lambda$ finitely generated.} The torsion subgroup of $\Lambda$ is a finite subgroup
of $\T$, hence cyclic. Let $\psi$ be a generator, of order $N\ge1$, and choose
$\chi_1,\dots,\chi_d\in\Lambda$ with $\Lambda=\bigoplus_k\Z\chi_k\oplus\Z\psi$. We identify $A$ with
$G:=\T^d\times F$, $F:=\frac1N\Z/\Z$, by $t\mapsto((\langle\chi_k,t\rangle)_k,\langle\psi,t\rangle)$. Then the $\chi_k$ and
$\psi$ are the coordinate characters. Let $p,q$ be the projections of $G$ onto $\T^d$ and $F$,
and $j,i$ the inclusions of $\T^d$ and $F$. Characters of $\T^d$ and of $F$ are regarded as
characters of $G$ by $p$ and $q$, so that $\widehat F=\Z\psi$. Let $S\le\Hm^3(G,\T)$ be the subgroup
generated by the classes $[\omega_{\chi_k,\chi_l}]$, $k\le l$, and let
$M:=\{\sum_{k=1}^d[\omega_{\xi_k,\chi_k}]:\ \xi_1,\dots,\xi_d\in\widehat F\}$, a subgroup.

(a) \emph{The class $[\omega_{\psi,\psi}]$ lies in $\ker j^*$, it has order $N$, and $i^*$ is injective on
the subgroup which it generates.} As $\psi\circ j=0$, $\omega_{\psi,\psi}\circ j^{\times3}=0$. Moreover,
$N[\omega_{\psi,\psi}]=[\omega_{N\psi,\psi}]=0$, as $\omega_{\ell,\mu}$ is additive in $\ell$. Let $N\ge2$, and
$\gamma\in F$ with $\langle\psi,\gamma\rangle=\frac1N$. By Lemma~\ref{lem:cyclic} on $F$,
$I_\gamma(i^*[\omega_{\psi,\psi}])=\frac1N$. Hence $i^*[\omega_{\psi,\psi}]$ has order at least $N$, and as
$N[\omega_{\psi,\psi}]=0$ the assertion follows.

(b) \emph{$j^*S=\Hm^3(\T^d,\T)$.} Let $m\ge2$ and let $a_{kl}\in\Z$, $k\le l$, be such that
$\xi:=\sum_{k\le l}a_{kl}\,j^*[\omega_{\chi_k,\chi_l}]\in m\,\Hm^3(\T^d,\T)$. For $\gamma\in\T^d$ of order $m$,
$I_\gamma$ vanishes on $m\,\Hm^3(\T^d,\T)$. Let $e_k/m\in\T^d$ be the point with $k$-th coordinate
$\frac1m$ and the others $0$. By Lemma~\ref{lem:cyclic}, $I_\gamma(\xi)=a_{kk}/m$ for
$\gamma=e_k/m$, and $I_\gamma(\xi)=(a_{kk}+a_{kl}+a_{ll})/m$ for $\gamma=(e_k+e_l)/m$, $k<l$. Thus $m$ divides
every $a_{kl}$. As $m$ is arbitrary and $\Hm^3(\T^d,\T)\cong\Z^{d(d+1)/2}$ is torsion free
\cite[Proposition~A.3]{Au15b}, the $d(d+1)/2$ classes $j^*[\omega_{\chi_k,\chi_l}]$ are linearly independent and
span a subgroup with torsion free quotient. Such a subgroup of $\Z^r$ of rank $r$ is $\Z^r$.

(c) \emph{$|M|=N^d$.} Let $N\ge2$. For $f\in F$ and $1\le k\le d$ the element $\gamma:=(e_k/N,f)$ has order
$N$, and $N\{\langle\chi_m,\gamma\rangle\}=\delta_{mk}$. By Lemma~\ref{lem:cyclic},
$I_\gamma\bigl(\sum_m[\omega_{\xi_m,\chi_m}]\bigr)=\langle\xi_k,f\rangle$. Thus $(\xi_m)_m\mapsto\sum_m[\omega_{\xi_m,\chi_m}]$ is an
injective homomorphism of $\widehat F^d$ onto $M$.

(d) \emph{$\ker j^*=M\oplus\langle[\omega_{\psi,\psi}]\rangle$.} For $\xi\in\widehat F$ we have $\xi\circ j=0$, and
$\chi_m\circ i=0$. Hence $\omega_{\xi,\chi_m}\circ j^{\times3}=0$ and $\omega_{\xi,\chi_m}\circ i^{\times3}=0$, that is,
$M\subseteq\ker j^*\cap\ker i^*$. By (a), $[\omega_{\psi,\psi}]\in\ker j^*$ and $i^*$ is injective on
$\langle[\omega_{\psi,\psi}]\rangle$. Hence $M\cap\langle[\omega_{\psi,\psi}]\rangle=0$, and by (a) and (c) the subgroup
$M\oplus\langle[\omega_{\psi,\psi}]\rangle$ of $\ker j^*$ has order $N^{d+1}$. By Lemma~\ref{lem:torus}, it is
all of $\ker j^*$.

(e) \emph{Conclusion.} Let $\xi\in\Hm^3(G,\T)$. By (b) there is $s\in S$ with $j^*s=j^*\xi$, and by
(d), $\xi-s\in M\oplus\langle[\omega_{\psi,\psi}]\rangle$. Hence $\xi$ lies in the subgroup generated by the
classes $[\omega_{\ell,\mu}]$. Moreover, by (b), $j^*$ maps $S$ isomorphically onto $\Hm^3(\T^d,\T)$.
Hence $\Hm^3(G,\T)=S\oplus M\oplus\langle[\omega_{\psi,\psi}]\rangle$.

\emph{Step 2: general $\Lambda$.} Write $\Lambda$ as the union of an increasing sequence of
finitely generated subgroups $\Lambda_n$, and let $\pi_n\colon A\to A_n:=\widehat{\Lambda_n}$ be the
restriction maps. They are continuous surjections, and $A=\varprojlim A_n$. By the continuity
theorem, every $\xi\in\Hm^3(A,\T)$ is $\pi_n^*\xi_n$ for some $n$ and some $\xi_n\in\Hm^3(A_n,\T)$. By
Step~1, $\xi_n$ lies in the subgroup generated by the classes $[\omega_{\ell,\mu}]$ of $A_n$,
$\ell,\mu\in\Lambda_n$. Finally, $\pi_n^*$ maps $\omega_{\ell,\mu}$ on $A_n$ to $\omega_{\ell,\mu}$ on $A$, as
$\langle\lambda,\pi_n(t)\rangle=\langle\lambda,t\rangle$ for $\lambda\in\Lambda_n$. \qed

\subsection{The group \texorpdfstring{$\Hm^3(\widehat\Lambda,\T)$}{H3(A,T)}}\label{ssec:Sym}
For an abelian group $\Lambda$ let $\operatorname{Sym}^2(\Lambda)$ be the quotient of $\Lambda\otimes\Lambda$ by
the subgroup generated by the elements $\ell\otimes\mu-\mu\otimes\ell$, and write $\ell\mu$ for the image
of $\ell\otimes\mu$.

\begin{corollary}\label{cor:Sym}
Let $\Lambda\le\T$ be a countable subgroup and $A=\widehat\Lambda$. Then $\ell\mu\mapsto[\omega_{\ell,\mu}]$
defines an isomorphism $\Phi\colon\operatorname{Sym}^2(\Lambda)\to\Hm^3(A,\T)$. In particular
$\ob_{E_{\mu,c}}=\Phi(\ell\mu)$ for $\mu\in\Lambda$, $c\in\Lambda_\R$ and $\ell=c\bmod1$.
\end{corollary}
\begin{proof}
The class $[\omega_{\ell,\mu}]$ is additive in $\ell$, since $\omega_{\ell,\mu}$ is. It is additive in
$\mu$: for $\mu,\mu'\in\Lambda$ the function
$k:=\{\langle\mu,\cdot\rangle\}+\{\langle\mu',\cdot\rangle\}-\{\langle\mu+\mu',\cdot\rangle\}$ is integer valued,
$n_{\mu+\mu'}-n_\mu-n_{\mu'}=-\delta_Ak$, and
\[ \omega_{\ell,\mu+\mu'}-\omega_{\ell,\mu}-\omega_{\ell,\mu'}=\delta_A\beta_1,\qquad
\beta_1(v_1,v_2):=\langle\ell,v_1\rangle\,k(v_2) . \]
It is symmetric in $\ell$ and $\mu$: the real $2$-cochain
$P(v_1,v_2):=\{\langle\ell,v_1\rangle\}\{\langle\mu,v_2\rangle\}$ and the strict $2$-cochain
$Q(v_1,v_2):=n_\ell(v_1,v_2)\,\langle\mu,v_1+v_2\rangle$ satisfy
\begin{align*}
\delta_AP&=n_\ell(v_1,v_2)\,\{\langle\mu,v_3\rangle\}-\{\langle\ell,v_1\rangle\}\,n_\mu(v_2,v_3),\\
\delta_AQ&=n_\ell(v_1,v_2)\,\langle\mu,v_3\rangle-\langle\mu,v_1\rangle\,n_\ell(v_2,v_3),
\end{align*}
the second by the cocycle identity of the integer valued $2$-cocycle $n_\ell$. Reducing the first
identity modulo $1$ and subtracting it from the second gives
$\omega_{\ell,\mu}-\omega_{\mu,\ell}=\delta_A\beta_2$ with $\beta_2:=Q-(P\bmod1)$.
Thus $\Phi$ is a well defined homomorphism, and it is surjective by Lemma~\ref{lem:H3Z}.

Let $\Lambda$ be finitely generated. In the notation of Step~1 of \S\ref{ssec:proofH3Z},
$\Lambda\cong\Z^d\oplus\Z/N\Z$, so that
$\operatorname{Sym}^2(\Lambda)\cong\operatorname{Sym}^2(\Z^d)\oplus(\Z/N\Z)^d\oplus\Z/N\Z$. By (e) of Step~1,
$\Hm^3(A,\T)=S\oplus M\oplus\langle[\omega_{\psi,\psi}]\rangle$, with $S\cong\Z^{d(d+1)/2}$ by (b),
$M\cong(\Z/N\Z)^d$ by (c) and $\langle[\omega_{\psi,\psi}]\rangle\cong\Z/N\Z$ by (a), so $\Hm^3(A,\T)$ is isomorphic
to the same finitely generated abelian group. As a
surjective endomorphism of a finitely generated abelian group is injective, the surjection $\Phi$
between these two isomorphic groups is an isomorphism.

In general, let $\Lambda_n$ and $\pi_n$ be as in Step~2. Then
$\operatorname{Sym}^2(\Lambda)=\varinjlim_n\operatorname{Sym}^2(\Lambda_n)$, and
$\Hm^3(A,\T)=\varinjlim_n\Hm^3(A_n,\T)$ by the continuity theorem. The isomorphisms $\Phi$ for the
groups $\Lambda_n$ are compatible with the maps of the two direct systems, since $\pi_n^*$, and the
corresponding maps for the restrictions $A_m\to A_n$ ($m\ge n$), carry the cocycles
$\omega_{\ell,\mu}$ to the cocycles $\omega_{\ell,\mu}$ (Step~2). Thus their limit, which is $\Phi$, is an
isomorphism.
\end{proof}

\end{document}